\documentclass[11pt]{article}
\usepackage[margin=1.1in]{geometry}
\usepackage{amsmath,amssymb,amsthm,mathtools,enumitem}
\usepackage[T1]{fontenc}
\usepackage{lmodern,xcolor}
\usepackage[colorlinks=true,linkcolor=blue!60!black,citecolor=blue!60!black,urlcolor=blue!60!black]{hyperref}
\newtheorem{theorem}{Theorem}[section]
\newtheorem{lemma}[theorem]{Lemma}
\newtheorem{corollary}[theorem]{Corollary}
\newtheorem{claim}{Claim}
\newtheorem{mainthm}{Theorem}

\newtheorem{maincor}[mainthm]{Corollary}
\theoremstyle{definition}
\newtheorem{definition}[theorem]{Definition}
\theoremstyle{remark}

\let\oldup\uparrow
\renewcommand{\uparrow}{\mathord{\oldup}}

\newcommand{\z}{\mathbf{0}}
\newcommand{\CatSpec}{\operatorname{CatSpec}}
\newcommand{\CatSpecd}{\operatorname{CatSpec}_{\mathrm{dec}}}
\newcommand{\CatSpecb}{\operatorname{CatSpec}_{\approx}}
\newcommand{\dT}{\deg}
\newcommand{\Cat}{\mathsf{Cat}}
\newcommand{\Dec}{\mathsf{Dec}}
\newcommand{\Bi}{\mathsf{Bi}}
\newcommand{\NS}{\mathsf{NS}}
\newcommand{\NDR}{\mathsf{NDR}}
\newcommand{\pref}{\upharpoonright}
\newcommand{\concat}{\mathbin{{}^\frown}}
\newcommand{\emp}{\varnothing}
\newcommand{\pj}[1]{\uparrow[#1]}
\newcommand{\one}{\mathbf{1}}
\newcommand{\tp}{\operatorname{tp}}
\newcommand{\code}{\operatorname{code}}

\setlist{leftmargin=*}
\title{Degrees of categoricity that are not strong, and decidable and bi-embeddable categoricity spectra}

\author{Nikolay Bazhenov and Keng Meng Ng}

\date{}

\begin{document}
\maketitle
\begin{abstract}
The degree of categoricity of a computable structure is the least Turing degree that computes an isomorphism between any two of its computable copies, if such a degree exists. It is a strong degree of categoricity if a single pair of computable copies already requires it. We construct an infinite antichain of degrees of categoricity, strictly between $\z''$ and $\z^{(4)}$, none of which is a strong degree of categoricity of any computable structure. This answers the question of Fokina, Kalimullin and Miller whether every degree of categoricity is strong. For decidable copies we construct a superlow c.e.\ degree $\mathbf x$ and a superlow properly d.c.e.\ degree $\mathbf d>\mathbf x$ such that, for every decidable structure, $\mathbf d$ computes isomorphisms between all decidable copies if and only if $\mathbf x$ does. Hence no degree $\mathbf e\leq\mathbf d$ with $\mathbf e\not\leq\mathbf x$ is a degree of decidable categoricity, while each such $\mathbf e$ that is d.c.e., including $\mathbf d$, is a strong degree of categoricity. This answers the question of Bazhenov negatively. Similarly, no nonzero degree below a $1$-generic degree is a degree of decidable categoricity, and for each $k\geq2$ there is a superlow properly $k$-c.e.\ degree that is not one either; and two superlow properly d.c.e.\ degrees of categoricity that are not degrees of decidable categoricity can have a c.e.\ join. On the other hand, every degree of categoricity $\mathbf d\geq\z'''$ is a degree of decidable categoricity, and every degree $\mathbf d$ with $\z^{(m)}\leq\mathbf d\leq\z^{(m+1)}$ for some $m\geq3$ is a strong degree of decidable categoricity. Finally, we show that the bi-embeddable categoricity spectra are exactly the classes of degrees that, for some uniformly computable sequence of trees, compute a path through each tree of the sequence that has a path. Consequently every categoricity spectrum is a bi-embeddable categoricity spectrum, the two families agree above $\z''$, and the strong degrees of bi-embeddable categoricity are exactly the treeable degrees.
\end{abstract}

\section{Introduction}\label{sec:intro}

\subsection{Degrees of categoricity}\label{sec:intro-ns}

Let $\mathcal A$ be a computable structure. Its \emph{categoricity spectrum} $\CatSpec(\mathcal A)$ is the set of Turing degrees $\mathbf d$ such that for every computable structure $\mathcal B\cong\mathcal A$ there is a $\mathbf d$-computable isomorphism from $\mathcal A$ onto $\mathcal B$. If $\CatSpec(\mathcal A)$ has a least element, this element is the \emph{degree of categoricity} of $\mathcal A$. It is a \emph{strong} degree of categoricity of $\mathcal A$ if moreover there are computable copies $\mathcal A_0,\mathcal A_1$ of $\mathcal A$ such that every isomorphism from $\mathcal A_0$ onto $\mathcal A_1$ computes it. A degree is a \emph{(strong) degree of categoricity} if it is the (strong) degree of categoricity of some computable structure. These notions are due to Fokina, Kalimullin and Miller~\cite[Definitions~1.2 and~6.2]{fkm}, who showed that every degree d.c.e.\ in and above $\z^{(n)}$ is a strong degree of categoricity~\cite[Theorem~5.9 and the paragraph after Definition~6.2]{fkm}. Csima, Franklin and Shore~\cite{cfs} extended this through the hyperarithmetic hierarchy and showed that every degree of categoricity is hyperarithmetic. Csima, Deveau, Harrison-Trainor and Mahmoud~\cite[Theorem~1.3]{cdhm} showed that every degree c.e.\ in and above $\z^{(\lambda)}$, for a computable limit ordinal $\lambda$, is a strong degree of categoricity, and Csima and Ng~\cite[Theorem~1.2]{cn} showed that every $\Delta^0_2$ degree is a strong degree of categoricity. Csima and Rossegger~\cite{cr} called a degree \emph{treeable} if it is the least degree of a path through some computable tree $T\subseteq\omega^{<\omega}$. They showed that every strong degree of categoricity is treeable~\cite[Lemma~3]{cr}, and that a degree $\mathbf d\geq\z''$ is a strong degree of categoricity if and only if it is treeable~\cite[Corollary~4]{cr}.

Every degree of categoricity found before was also a strong degree of categoricity of some computable structure; see Turetsky~\cite[Section~1]{turetsky} and Lakerdas-Gayle~\cite[Section~2.2]{lg}. Whether this is always so is the question of Fokina, Kalimullin and Miller~\cite[paragraph after Definition~6.2]{fkm}, restated by Anderson and Csima~\cite[Section~7]{ac}: is there a degree of categoricity which is not strong? It was restated as open in~\cite{turetsky}, \cite[Section~1]{bfrs19} and \cite[Section~2.2]{lg}. For a single structure the two notions do differ: Bazhenov, Kalimullin and Yamaleev~\cite{bky} and, independently, Csima and Stephenson~\cite{cs} built computable structures whose degree of categoricity is not a strong degree of categoricity of that structure. Bazhenov, Kalimullin and Yamaleev present their example as solving the problem of Fokina, Kalimullin and Miller in the form for a single structure, which is how it is asked in~\cite[Section~7]{fkm}. Let $\NS$ denote the class of degrees of categoricity that are not strong degrees of categoricity of any computable structure.

\begin{mainthm}\label{thm:ns}
There is an infinite sequence $(\mathbf d_i)_{i\in\omega}$ of degrees of categoricity such that for all $i\neq j$:
\begin{enumerate}[label=\textup{(\roman*)}]
\item $\z''<\mathbf d_i<\z^{(4)}$ and $\mathbf d_i\mid\z'''$;
\item $\mathbf d_i\vee\mathbf d_j=\z^{(4)}$; in particular $\mathbf d_i$ and $\mathbf d_j$ are incomparable;
\item $\mathbf d_i$ is not treeable, so it is not a strong degree of categoricity of any computable structure.
\end{enumerate}
Thus $(\mathbf d_i)_{i\in\omega}$ is an infinite antichain in $\NS$. Since $\z^{(4)}$ is a strong degree of categoricity, $\NS$ is not closed under joins.
\end{mainthm}

Theorem~\ref{thm:ns} answers the question of Fokina, Kalimullin and Miller. It also answers Question~2 of Csima and Rossegger~\cite{cr}, which asks whether every degree of categoricity is treeable: no $\mathbf d_i$ is. By a result of Lakerdas-Gayle~\cite[Theorem~17]{lg}, which follows from work of Bazhenov, Kalimullin and Yamaleev, every computable structure whose degree of categoricity lies in $\NS$ has infinite spectral dimension and an infinite automorphism group, and has two computable copies such that the degrees computing an isomorphism between them do not form a finite union of cones. By that theorem, the structures we build for the $\mathbf d_i$ have these properties.

Two observations lead to Theorem~\ref{thm:ns}. First, a categoricity spectrum may ask for a path through each of infinitely many trees without asking for a uniform sequence of such paths. For a tree $T\subseteq\omega^{<\omega}$ let $\pj{T}$ be the set of degrees that compute a path through $T$, and for a degree $\mathbf a$ let $\uparrow\mathbf a$ be the cone above $\mathbf a$. Lemma~\ref{lem:pointed}, which rests on a variant of a computably categorical structure of Turetsky~\cite{turetsky} with the coding of $\emptyset''$ added by Csima and Rossegger~\cite{cr}, turns a uniformly computable sequence of trees $(T_n)$ into a computable structure $\mathcal A$ with
\[
\CatSpec(\mathcal A)=\uparrow\z''\cap\bigcap_{\{n:[T_n]\neq\emp\}}\pj{T_n}.
\]
Each computable copy of $\mathcal A$ needs paths through only finitely many of the trees $T_n$. Second, there are degrees $\mathbf d\geq\z''$ that are least among the degrees computing a path through each tree of such a sequence, but are not the least degree of a path through any single computable tree. We take $\mathbf d_i=\dT(\emptyset''\oplus z_i)$, where $z_i$ is the image of the computable function $\langle i\rangle\concat 0^\omega$ under two successive tree embeddings of the kind Harrington introduced and Gerdes~\cite{gerdes} presented (Lemma~\ref{lem:adjacent}). Paths through these trees are generic enough that the jump of a path joined with the base is computable from the path and the jump of the base (Lemma~\ref{lem:jumpid}), and, by a collision rule taken from Gerdes's construction of non-uniform moduli~\cite[Section~4.2]{gerdes}, any two distinct paths together with the base compute the jump of the base. Suppose a computable tree $U$ had least path degree $\mathbf d_i$. By genericity, the reduction that computes a path through $U$ from $\emptyset''\oplus z_i$ also computes one from $\emptyset''\oplus z_*$, where $z_*$ is the image, under the same two embeddings, of a computable function close enough to $\langle i\rangle\concat 0^\omega$. However, $\emptyset''\oplus z_i\oplus z_*$ computes $\emptyset^{(4)}$ while $\emptyset''\oplus z_*$ does not, so $\emptyset''\oplus z_*$ does not compute $\mathbf d_i$. On the other hand $z_i$ is a $\Pi^0_3(\emptyset'')$ singleton, and from such a description we read off a sequence of trees such that the degrees computing a path through each tree of the sequence are exactly the degrees above $\mathbf d_i$.

The structure behind Lemma~\ref{lem:pointed} combines Turetsky's construction with the strategies of Csima and Rossegger that code $\emptyset''$. We need its properties in the precise form listed in Section~\ref{sec:coding}, and also relative to an oracle (Lemma~\ref{lem:pointed-rel}). Several details of the construction enter the verification: the order of the outcomes of the strategies that code $\emptyset''$, the rules by which the relations $S_n$ are declared, and the choice of candidate elements in a computable copy. So Section~\ref{sec:coding-construction} gives the construction and its verification in full, following Turetsky's verification closely.

\subsection{Decidable categoricity}\label{sec:intro-ndr}

For a decidable structure $\mathcal A$, let $\CatSpecd(\mathcal A)$ be the set of degrees that compute an isomorphism from $\mathcal A$ onto each decidable copy of $\mathcal A$. Goncharov~\cite{gon11} calls this the autostability spectrum of $\mathcal A$ relative to strong constructivizations. Its least element, if it exists, is the \emph{degree of decidable categoricity} of $\mathcal A$. Goncharov~\cite{gon11} showed that every c.e.\ degree is a degree of decidable categoricity, indeed of a prime model; see also~\cite[Theorem~2.3]{cdhm}. Bazhenov~\cite{baz18} showed that every degree c.e.\ in and above $\z^{(\alpha)}$, for a computable successor ordinal $\alpha$, is a degree of decidable categoricity, and that the PA degrees form such a spectrum. Expanding a decidable structure by a predicate for each first-order formula shows that every degree of decidable categoricity is a degree of categoricity (Lemma~\ref{lem:morley}). Bazhenov asked whether the converse holds~\cite[Problem~24]{tianyuan}; the problem list records the conjecture that it holds above $\z^{(\alpha)}$ for sufficiently large computable $\alpha$, and asks what happens for d.c.e.\ degrees. Let $\NDR$ denote the class of degrees of categoricity that are not degrees of decidable categoricity.

\begin{mainthm}\label{thm:ndr}
There are superlow degrees $\mathbf x<\mathbf d$, with $\mathbf x$ c.e.\ and $\mathbf d$ properly d.c.e., such that for every decidable structure $\mathcal A$,
\[
\mathbf d\in\CatSpecd(\mathcal A)\quad\Longleftrightarrow\quad\mathbf x\in\CatSpecd(\mathcal A).
\]
Consequently no degree $\mathbf e\leq\mathbf d$ with $\mathbf e\not\leq\mathbf x$ is a degree of decidable categoricity. Each such $\mathbf e$ that is d.c.e.\ is a strong degree of categoricity, and so belongs to $\NDR$. In particular $\NDR$ contains $\mathbf d$ and an infinite antichain of superlow properly d.c.e.\ degrees.
\end{mainthm}

Theorem~\ref{thm:ndr} answers Bazhenov's question negatively, and does so already for properly d.c.e.\ degrees. That d.c.e.\ degrees are strong degrees of categoricity is due to Fokina, Kalimullin and Miller~\cite{fkm}; the exact references are given in Section~\ref{sec:proofB}. All degrees in Theorem~\ref{thm:ndr} lie below $\z'$. The degree $\mathbf x$ is the greatest c.e.\ degree below $\mathbf d$, so $\mathbf d$ is an isolated d.c.e.\ degree in the sense of Cooper and Yi~\cite{cy}. What the proof uses is a property of the pair that implies this: whenever $\mathbf d$ computes a selector for a uniformly co-c.e.\ sequence of sets, so does $\mathbf x$ (Lemma~\ref{lem:selectors}). Indeed, if $W$ is a c.e.\ set with $\dT(W)\leq\mathbf d$, the sets $\{s:W_s(n)=W(n)\}$ form a uniformly co-c.e.\ sequence for which $\mathbf d$ computes a selector, and every selector $g$ for it computes $W$, since $n\in W$ if and only if $n\in W_{g(n)}$; so $\mathbf x$ computes $W$. We obtain $\mathbf d$ by the restoration method that Liu, Liu and Peng~\cite{llp} used for isolated d.c.e.\ degrees, with $\mathbf x$ the degree of the Lachlan set of the construction. A $\mathbf d$-computable isomorphism between decidable copies yields a selector for the uniformly co-c.e.\ sequence of sets of tuples of the right types, although such a selector need not itself be an isomorphism. The other half of the proof is Lemma~\ref{lem:matcher}, which builds a particular decidable copy for which this information suffices: for every decidable $\mathcal A$ and every low c.e.\ set $X$ there is a decidable copy $\mathcal C$ of $\mathcal A$ such that if $X$ computes a map sending each tuple of $\mathcal C$ to a tuple of $\mathcal A$ of the same type, then there are a finite tuple $\bar p$ of $\mathcal A$ and a set of formulas, c.e.\ in $X$, each of which isolates a complete type over $\bar p$, such that every tuple of $\mathcal A$ satisfies one of them. By the relativized easy direction of Nurtazin's characterization of decidable categoricity~\cite[Theorem~1]{nur74}, $X$ then computes isomorphisms between all decidable copies of $\mathcal A$.

Write $\Cat$, $\Dec$ and $\Bi$ for the families of categoricity spectra of computable structures, of decidable categoricity spectra of decidable structures, and of bi-embeddable categoricity spectra of computable structures (Section~\ref{sec:spectra}). Theorem~\ref{thm:ndr} and Lemma~\ref{lem:morley} give $\Dec\subsetneq\Cat$ as families of spectra: the cone $\uparrow\mathbf d$ belongs to $\Cat$ but not to $\Dec$ (Section~\ref{sec:proofB}).

The selector property used for Theorem~\ref{thm:ndr} excludes decidable categoricity in general. Let $X$ be a low c.e.\ set and $Y\not\leq_T X$, and suppose that every uniformly co-c.e.\ sequence of sets with a $Y$-computable selector has an $X$-computable selector. Then $\dT(Y)$ is not a degree of decidable categoricity, so it belongs to $\NDR$ if it is a degree of categoricity, for instance if it is d.c.e.\ (Lemma~\ref{lem:transfer}). In this way no nonzero degree below a $1$-generic degree is a degree of decidable categoricity (Theorem~\ref{thm:ndr-below-generic}), and for each $k\geq2$ some superlow properly $k$-c.e.\ degree is not a degree of decidable categoricity (Theorem~\ref{thm:ndr-finite-ershov}); for $k=2$ this degree belongs to $\NDR$. There are two incomparable superlow properly d.c.e.\ degrees in $\NDR$ whose join is c.e., hence a degree of decidable categoricity; so $\NDR$ is not closed under joins (Theorem~\ref{thm:ndr-not-join-closed}).

Above $\z'''$ the answer to Bazhenov's question is positive. Theorem~\ref{thm:dec-exact-third} shows that $S\cap\uparrow\z'''$ is a decidable categoricity spectrum for every $S\in\Cat\cup\Bi$. Hence every degree of categoricity $\mathbf d\geq\z'''$ is a degree of decidable categoricity, which confirms the conjecture recorded with~\cite[Problem~24]{tianyuan}, with $\alpha=3$; and above $\z'''$ the strong degrees of decidable categoricity, the strong degrees of categoricity and the treeable degrees coincide (Corollary~\ref{cor:above-third-consequences}). Every degree $\mathbf d$ with $\z^{(m)}\leq\mathbf d\leq\z^{(m+1)}$ for some $m\geq3$ is a strong degree of decidable categoricity (Theorem~\ref{thm:strong-dec-intervals}); for $m=0$ this fails by Theorem~\ref{thm:ndr}. The main step is Lemma~\ref{lem:jump-decidable-code}. It replaces an $X'$-computable structure $\mathcal M$ by a structure $\mathcal C$ with an $X$-computable elementary diagram, such that the degrees computing isomorphisms from $\mathcal C$ onto its $X$-computable copies are the degrees above $\dT(X')$ that compute isomorphisms from $\mathcal M$ onto its $X'$-computable copies.

\subsection{Bi-embeddable categoricity}\label{sec:intro-bi}

Two structures are \emph{bi-embeddable}, written $\mathcal A\approx\mathcal B$, if each embeds into the other; then $\mathcal B$ is called a \emph{sibling} of $\mathcal A$. Bazhenov, Fokina, Rossegger and San Mauro~\cite{bfrs19,bfrs21} defined the \emph{bi-embeddable categoricity spectrum} $\CatSpecb(\mathcal A)$ of a computable structure $\mathcal A$ as the set of degrees $\mathbf d$ such that for every computable $\mathcal B\approx\mathcal A$ there are $\mathbf d$-computable embeddings of $\mathcal A$ into $\mathcal B$ and of $\mathcal B$ into $\mathcal A$; its least element, if it exists, is the \emph{degree of bi-embeddable categoricity} of $\mathcal A$. This degree is \emph{strong} if there are computable $\mathcal B_0,\mathcal B_1\approx\mathcal A$ such that $\mu\oplus\nu$ computes it for all embeddings $\mu$ of $\mathcal B_0$ into $\mathcal B_1$ and $\nu$ of $\mathcal B_1$ into $\mathcal B_0$~\cite[Definition~1.2]{bfrs19}. They showed that every degree d.c.e.\ in and above $\z^{(\alpha)}$, for a computable successor ordinal $\alpha$, and the degree $\z^{(\lambda)}$, for a computable limit ordinal $\lambda$, are degrees of bi-embeddable categoricity~\cite[Theorems~2.1 and~2.2]{bfrs21}, that every bi-embeddable categoricity spectrum either contains all degrees or is meager~\cite[Theorem~3.2]{bfrs21}, and they left open whether there are examples separating categoricity spectra from bi-embeddable categoricity spectra~\cite[Section~3]{bfrs21}.

\begin{mainthm}\label{thm:C}
The following hold.
\begin{enumerate}[label=\textup{(\roman*)}]
\item A class of Turing degrees is the bi-embeddable categoricity spectrum of a computable structure if and only if it has the form
\[
\bigcap_{\{n:[T_n]\neq\emp\}}\pj{T_n}
\]
for a uniformly computable sequence of trees $(T_n)_{n\in\omega}$. Every such class is the spectrum of a computable structure in a finite language.
\item Every categoricity spectrum is a bi-embeddable categoricity spectrum, that is, $\Cat\subseteq\Bi$. For every $S\in\Bi$ the class $S\cap\uparrow\z''$ belongs to $\Cat$.
\item The strong degrees of bi-embeddable categoricity are exactly the treeable degrees. Every $\Delta^0_2$ degree is a strong degree of bi-embeddable categoricity, and $\bigcup_i\uparrow\dT(G_i)$ is a bi-embeddable categoricity spectrum for every uniformly $\Delta^0_2$ sequence of sets $(G_i)_{i\in\omega}$.
\end{enumerate}
\end{mainthm}

Theorem~\ref{thm:C} collects Theorem~\ref{thm:bi} and Corollaries~\ref{cor:strongbi}--\ref{cor:cone-bi}. Part~(ii) settles one half of the separation question of~\cite{bfrs21}: no categoricity spectrum fails to be a bi-embeddable categoricity spectrum, and on the cone above $\z''$ the two families coincide. Together with Theorem~\ref{thm:ns} and Lemma~\ref{lem:strong-treeable}, part~(ii) also answers the bi-embeddable form of the question of Fokina, Kalimullin and Miller.

\begin{maincor}\label{cor:D}
The degrees $\mathbf d_i$ of Theorem~\ref{thm:ns} are degrees of bi-embeddable categoricity, and none of them is a strong degree of bi-embeddable categoricity.
\end{maincor}

The structure behind Theorem~\ref{thm:C}(i) has a sort of integer vectors of finite support and, for each $n$, a successor chain of indices; over the first index sits an unmarked chain, and over each later index a marked copy of a tree built from $T_n$. Embeddings must translate the vectors, and a sibling can disturb only finitely many coordinates. A coordinate that is disturbed forces the corresponding tree to have a path, and only finitely many paths are needed for each sibling. This is the bi-embeddable counterpart of the finite-support phenomenon behind Lemma~\ref{lem:pointed}; unlike that lemma, it needs no lower bound $\z''$.

\subsection{Notation and organization}\label{sec:notation}

We follow Soare~\cite{soare} for computability theory. We write $\leq_T$ and $\oplus$ for Turing reducibility and the effective join of sets or functions, $\vee$ for the join of degrees, $\mathbf a\mid\mathbf b$ if the degrees $\mathbf a$ and $\mathbf b$ are incomparable, $\dT(X)$ for the Turing degree of $X$, $X'$ for the jump of $X$, $\emptyset^{(k)}$ for the $k$-th jump of $\emptyset$ and $\z^{(k)}$ for its degree. We write $\Phi_e^X$ for the $e$-th Turing functional with oracle $X$, $W_e^X$ for its domain, $\langle\cdot,\cdot\rangle$ for a computable pairing function, and $\uparrow\mathbf a=\{\mathbf b:\mathbf a\leq\mathbf b\}$. A function is identified with its graph when we speak of its degree. A set is \emph{d.c.e.}\ if it is the difference of two c.e.\ sets; a degree is \emph{d.c.e.}\ if it contains a d.c.e.\ set, and \emph{properly d.c.e.}\ if it contains a d.c.e.\ set but no c.e.\ set. A set $X$ is \emph{low} if $X'\equiv_T\emptyset'$ and \emph{superlow} if $X'\leq_{\mathrm{tt}}\emptyset'$~\cite[Definition~1.5.3]{nies}.

For strings $\sigma,\tau\in\omega^{<\omega}$ we write $\sigma\subseteq\tau$ if $\sigma$ is a prefix of $\tau$, $\sigma\subset\tau$ for a proper prefix, $\sigma\mid\tau$ if they are incomparable, $|\sigma|$ for the length, $\sigma\pref n$ for the prefix of length $n$ and $\sigma\concat\tau$ for concatenation; the same notation applies to functions $f\in\omega^\omega$. A \emph{tree} is a subset of $\omega^{<\omega}$ closed under prefixes; it may be empty. For a tree $T$, $[T]$ is the set of its infinite paths, and
\[
\pj{T}=\{\mathbf a:\ \text{some } f\in[T] \text{ has } \dT(f)\leq\mathbf a\}.
\]
So $\pj{T}=\emp$ if $[T]=\emp$, and a degree $\mathbf a$ is treeable if and only if $\pj{T}=\uparrow\mathbf a$ for some computable tree $T$. A string $\rho$ \emph{meets} a set $W\subseteq\omega^{<\omega}$ if some prefix of $\rho$ belongs to $W$, and a function meets $W$ if some prefix of it does.

Section~\ref{sec:prelim} collects the definitions of the three kinds of spectra and three general lemmas. Section~\ref{sec:ns} proves Theorem~\ref{thm:ns}, Section~\ref{sec:ndr} proves Theorem~\ref{thm:ndr} and the further results on $\NDR$, and Section~\ref{sec:trees} proves Theorem~\ref{thm:C} and Corollary~\ref{cor:D}. Section~\ref{sec:jump-transfer} proves the results on decidable categoricity above $\z'''$.
\section{Spectra and trees}\label{sec:prelim}

\subsection{Three kinds of spectra}\label{sec:spectra}

All languages in this paper are computable: the set of symbols is computable, and it is computable whether a symbol is a relation, function or constant symbol and what its arity is. A computable language may be infinite. A \emph{computable} (respectively \emph{decidable}) structure is one whose domain is $\omega$ or a finite initial segment of $\omega$ and whose atomic (respectively elementary) diagram is computable. A \emph{copy} of $\mathcal A$ is a structure isomorphic to $\mathcal A$. An \emph{embedding} of $\mathcal A$ into $\mathcal B$ is an isomorphism of $\mathcal A$ onto a substructure of $\mathcal B$: an injective map that commutes with the functions and constants and preserves and reflects the relations. We write $\mathcal A\approx\mathcal B$ if each of $\mathcal A,\mathcal B$ embeds into the other, and then call $\mathcal B$ a sibling of $\mathcal A$.

\begin{definition}\label{def:spectra}
Let $\mathcal A$ be a computable structure.
\begin{enumerate}[label=\textup{(\arabic*)}]
\item $\CatSpec(\mathcal A)$ is the set of degrees $\mathbf d$ such that for each computable copy $\mathcal B$ of $\mathcal A$ there is a $\mathbf d$-computable isomorphism from $\mathcal A$ onto $\mathcal B$~\cite{fkm}.
\item If $\mathcal A$ is decidable, $\CatSpecd(\mathcal A)$ is the set of degrees $\mathbf d$ such that for each decidable copy $\mathcal B$ of $\mathcal A$ there is a $\mathbf d$-computable isomorphism from $\mathcal A$ onto $\mathcal B$~\cite{gon11}.
\item $\CatSpecb(\mathcal A)$ is the set of degrees $\mathbf d$ such that for each computable $\mathcal B\approx\mathcal A$ there are $\mathbf d$-computable embeddings of $\mathcal A$ into $\mathcal B$ and of $\mathcal B$ into $\mathcal A$~\cite{bfrs21}.
\end{enumerate}
The least element of each spectrum, when it exists, is the \emph{degree of categoricity}, the \emph{degree of decidable categoricity}, and the \emph{degree of bi-embeddable categoricity} of $\mathcal A$, respectively. Such a least element $\mathbf d$ is \emph{strong} if there are two structures $\mathcal A_0,\mathcal A_1$ of the kind quantified over in the definition (computable copies, decidable copies, or computable structures bi-embeddable with $\mathcal A$) such that every isomorphism from $\mathcal A_0$ onto $\mathcal A_1$ computes $\mathbf d$, or, in the bi-embeddable case, $\mu\oplus\nu\geq_T\mathbf d$ for every embedding $\mu$ of $\mathcal A_0$ into $\mathcal A_1$ and every embedding $\nu$ of $\mathcal A_1$ into $\mathcal A_0$~\cite{fkm,cdhm,bfrs19}.
\end{definition}

A degree is a \emph{(strong) degree of categoricity} if it is the (strong) degree of categoricity of some computable structure, and similarly for the other two notions. We write
\[
\Cat=\{\CatSpec(\mathcal A)\},\qquad \Dec=\{\CatSpecd(\mathcal A)\},\qquad \Bi=\{\CatSpecb(\mathcal A)\},
\]
where $\mathcal A$ ranges over computable structures for $\Cat$ and $\Bi$ and over decidable structures for $\Dec$. $\NS$ is the class of degrees of categoricity that are not strong degrees of categoricity, and $\NDR$ is the class of degrees of categoricity that are not degrees of decidable categoricity.

Each spectrum is closed upwards. The definitions do not change if they ask for maps between any two structures of the relevant kind rather than between $\mathcal A$ and one such structure: maps can be composed, and an isomorphism computes its inverse by search. When only isomorphisms are concerned, functions may be replaced by their graphs and constants by singleton relations without changing $\CatSpec(\mathcal A)$ or $\CatSpecd(\mathcal A)$. This is not so for embeddings: after the replacement a structure bi-embeddable with $\mathcal A$ need not be closed under the former functions, so the class of such structures changes. In Section~\ref{sec:trees} we keep function symbols.

\subsection{Three general facts}

\begin{lemma}\label{lem:morley}
$\Dec\subseteq\Cat$. In particular every degree of decidable categoricity is a degree of categoricity.
\end{lemma}
\begin{proof}
Let $\mathcal A$ be decidable. Expand it by a relation $R_\varphi$ for each first-order formula $\varphi(\bar x)$, interpreted as the set of tuples satisfying $\varphi$. The expansion $\mathcal A^*$ is a computable structure in a computable language. If $\mathcal B^*$ is a computable copy of $\mathcal A^*$, then $R_\varphi^{\mathcal B^*}$ is the set of tuples satisfying $\varphi$ in the reduct $\mathcal B$, so $\mathcal B$ is decidable. Conversely, the expansion $\mathcal B^*$ of a decidable copy $\mathcal B$ of $\mathcal A$ is a computable copy of $\mathcal A^*$. A map is an isomorphism from $\mathcal A^*$ onto $\mathcal B^*$ if and only if it is an isomorphism from $\mathcal A$ onto $\mathcal B$. Hence $\CatSpecd(\mathcal A)=\CatSpec(\mathcal A^*)$.
\end{proof}

\begin{lemma}\label{lem:strong-treeable}
Every strong degree of categoricity, every strong degree of decidable categoricity and every strong degree of bi-embeddable categoricity is treeable.
\end{lemma}
\begin{proof}
For strong degrees of categoricity this is~\cite[Lemma~3]{cr}. We give the argument for all three cases; it codes pairs of maps in opposite directions, required to be mutually inverse in the isomorphism cases, since the set of isomorphisms between two computable structures need not be a $\Pi^0_1$ class. Let $\mathbf d$ and $\mathcal A_0,\mathcal A_1$ be as in Definition~\ref{def:spectra}. If they are finite, then any two structures of the relevant kind are isomorphic by a finite map, so $\mathbf d=\z$, which is treeable; so assume that they have domain $\omega$. Fix an effective list of the atomic formulas of the language, and code a pair of finite partial maps $f\colon\mathcal A_0\to\mathcal A_1$, $g\colon\mathcal A_1\to\mathcal A_0$ with domain $\{0,\dots,n-1\}$ by the string of length $n$ whose $k$-th entry is $\langle f(k),g(k)\rangle$. Let $T$ be the set of such strings for which none of the following is witnessed by the first $n$ atomic formulas and the arguments below $n$: $f$ or $g$ is not injective, or fails to preserve or reflect an atomic formula; and, in the isomorphism cases, $g(f(k))\neq k$ or $f(g(k))\neq k$ for some $k$ where both sides are defined. The diagrams of $\mathcal A_0,\mathcal A_1$ are computable, so $T$ is computable, and it is closed under prefixes because a failure witnessed for a prefix of a string is also witnessed for the string. Its paths are the pairs $(f,g)$ of embeddings of $\mathcal A_0$ into $\mathcal A_1$ and of $\mathcal A_1$ into $\mathcal A_0$; in the isomorphism cases they are the pairs $(f,f^{-1})$ with $f$ an isomorphism, and $f^{-1}\leq_T f$. Thus $\pj{T}$ is the set of degrees computing an isomorphism from $\mathcal A_0$ onto $\mathcal A_1$, respectively computing a pair of embeddings. Every such degree is above $\mathbf d$, and $\mathbf d$ itself computes one because $\mathbf d$ belongs to the spectrum. So $\pj{T}=\uparrow\mathbf d$.
\end{proof}

\begin{lemma}\label{lem:forest-upper}
Each member of $\Cat$, $\Dec$ or $\Bi$ has the form
\begin{equation}\label{eq:forest}
\bigcap_{\{n:[T_n]\neq\emp\}}\pj{T_n}
\end{equation}
for a uniformly computable sequence of trees $(T_n)_{n\in\omega}$.
\end{lemma}
\begin{proof}
The case of $\Dec$ follows from the case of $\Cat$ by Lemma~\ref{lem:morley}. Let $\mathcal A$ be computable. If $\mathcal A$ is finite, every computable copy of $\mathcal A$ is isomorphic to $\mathcal A$ by a finite map, and so is every computable $\mathcal B\approx\mathcal A$: embeddings in both directions force $\mathcal B$ to be finite of the same size, and an embedding between finite structures of the same size is an isomorphism. In this case the spectrum is the set of all degrees, which is~\eqref{eq:forest} for $T_n=\omega^{<\omega}$. Let $\mathcal A$ be infinite.

Every computable copy of $\mathcal A$, and every computable structure bi-embeddable with $\mathcal A$, may be taken to have domain $\omega$. Add a constant $c_a$ for each $a\in\omega$; these constants only name elements in the atomic sentences below, and the maps $f$ and $g$ need not respect them. Regard the constants of the original language as $0$-ary function symbols. For each $n$, read the $n$-th partial computable function $\varphi_n$ as a candidate atomic diagram of a structure $\mathcal B_n$ with domain $\omega$, the value $\varphi_n(\ulcorner\psi\urcorner)\in\{0,1\}$ giving the truth value of the atomic sentence $\psi$. Fix a computable list of the following \emph{items}: for each atomic sentence $\psi$, a number $h(\psi)$, claimed to be the step at which $\varphi_n(\ulcorner\psi\urcorner)$ converges; for each function symbol $F$ and each tuple $\bar a$ from $\omega$ of the right length, a number $F^{\mathcal B_n}(\bar a)$; and for each $k\in\omega$, numbers $f(k)$ and $g(k)$, where $f$ is meant to map $\mathcal A$ into $\mathcal B_n$ and $g$ to map $\mathcal B_n$ into $\mathcal A$. A string of length $s$ supplies the values of the first $s$ items, its $j$-th entry being the value of the $j$-th item. The value of a closed term is computed recursively from the supplied values $F^{\mathcal B_n}(\bar a)$, with $c_a$ denoting $a$, whenever all the values needed are supplied. A string of length $s$ belongs to $T_n$ if none of the following failures is witnessed, using only the values the string supplies and simulations of at most $s$ steps:
\begin{itemize}
\item $\varphi_n(\ulcorner\psi\urcorner)$ does not converge at exactly step $h(\psi)$, or converges to a value other than $0$ and $1$;
\item the truth value given by $\varphi_n$ to an equation $t_1=t_2$ differs from whether the values of $t_1$ and $t_2$ are equal, or the truth value of $R(t_1,\dots,t_k)$ differs from that of $R(c_{b_1},\dots,c_{b_k})$, where $b_i$ is the value of $t_i$;
\item $f$ or $g$ is not injective, fails to commute with a function symbol (using the supplied values on the side of $\mathcal B_n$), or fails to preserve or reflect a relation; or, for $\CatSpec$, $g(f(k))\neq k$ or $f(g(k))\neq k$ for some $k$.
\end{itemize}
Fix an effective list of all instances of these checks, one for each choice of the sentences, symbols and arguments involved. At length $s$ only the first $s$ instances in the list are considered, and an instance is checked only when the string supplies all the values it needs, using simulations of at most $s$ steps; otherwise it is postponed to longer strings. In checks of the second and third kinds, the truth value of an atomic sentence $\psi$ is taken from $\varphi_n$ only if $h(\psi)$ is supplied, $h(\psi)\leq s$, and $\varphi_n(\ulcorner\psi\urcorner)$ converges at step $h(\psi)$. In particular, a claimed halting step $h(\psi)>s$ is refuted at length $s$ only if $\varphi_n(\ulcorner\psi\urcorner)$ converges within $s$ steps. So membership in $T_n$ is decidable, uniformly in $n$. Each failure, if it occurs, is witnessed at a finite length, and a failure witnessed for a string is witnessed for every extension. So $T_n$ is a computable tree, uniformly in $n$.

Suppose $[T_n]\neq\emp$. Along a path all items are supplied and every check is eventually made. So $\varphi_n$ converges on the code of every atomic sentence, with value in $\{0,1\}$, and by the checks of the second kind it is the atomic diagram of the structure $\mathcal B_n$ with domain $\omega$ whose functions are the supplied ones and in which $R(b_1,\dots,b_k)$ holds if $\varphi_n$ gives $R(c_{b_1},\dots,c_{b_k})$ the value $1$. The halting times and the supplied function values are then determined by $\varphi_n$ and computable, and the paths of $T_n$ are exactly these data joined with the pairs $(f,g)$ that are mutually inverse isomorphisms (for $\CatSpec$) or embeddings in the two directions (for $\CatSpecb$). Hence $\pj{T_n}$ is the set of degrees computing such a pair, and for isomorphisms this is the set of degrees computing an isomorphism. Conversely each computable copy of $\mathcal A$, respectively each computable $\mathcal B\approx\mathcal A$, is $\mathcal B_n$ for some $n$ with $[T_n]\neq\emp$. Therefore the spectrum equals~\eqref{eq:forest}.
\end{proof}

\section{Degrees of categoricity that are not strong}\label{sec:ns}

This section proves Theorem~\ref{thm:ns}. Section~\ref{sec:coding} turns a sequence of trees into a categoricity spectrum, using a structure constructed in Section~\ref{sec:coding-construction}, and Section~\ref{sec:embedding} gives the tree embedding. The degrees $\mathbf d_i$ are defined after Lemma~\ref{lem:jumpid}, and Lemmas~\ref{lem:di-jumps}--\ref{lem:rows} verify their properties.

\subsection{Coding a sequence of trees into a categoricity spectrum}\label{sec:coding}

We use a variant of a computable structure built by Turetsky~\cite[proof of Theorem~2]{turetsky}, together with the coding of $\emptyset''$ that Csima and Rossegger added to it~\cite[proof of Lemma~2]{cr}. We list the properties we use. The construction and the proofs of these properties are given in Section~\ref{sec:coding-construction}. Let $T\subseteq\omega^{<\omega}$ be a computable tree with $\emp\in T$. There is a computable structure $\mathcal S=\mathcal S_T$ with the following properties.

\begin{enumerate}[label=(S\arabic*)]
\item\label{S1} $\mathcal S$ is computably categorical.
\item\label{S2} The domain of $\mathcal S$ is the disjoint union of the set of \emph{main points} $(F,\sigma)$, where $F\subseteq\omega$ is finite and $\sigma\in\omega^{<\omega}$, and an infinite computable set $\mathrm{Aux}$ of \emph{auxiliary points}. The language consists of a unary relation, also denoted $\mathrm{Aux}$, that holds exactly at the auxiliary points; unary relations $W_\sigma$ ($\sigma\in\omega^{<\omega}$) with $W_\sigma(x)$ if and only if $x=(F,\sigma)$ for some $F$; binary relations $E_i$ ($i\in\omega$) with $E_i((F,\sigma),(G,\tau))$ if and only if $\sigma=\tau$ and $F\mathbin{\triangle} G=\{i\}$; a binary relation $P$ with $P((F,\sigma),(G,\tau))$ if and only if $\tau=\sigma\concat i$ for some $i$ such that $i\in F$ if and only if $|G|$ is odd; unary relations $V_n$ ($n\in\omega$); and a unary function $f$. The relations $W_\sigma$, $E_i$ and $P$ hold only among main points, and the relations $V_n$ only at auxiliary points. Each $y\in\mathrm{Aux}$ satisfies exactly one $V_n$, and $f(y)$ is a main point; $f(x)=x$ for main points $x$. For each main point $x$ and each $n$ there is at most one $y\in\mathrm{Aux}$ with $V_n(y)$ and $f(y)=x$, and we write $S_n(x)$ if there is one.
\item\label{S3} For every automorphism $\theta$ of $\mathcal S$ and every $\sigma$ there is a finite set $H_\sigma^\theta$ with $\theta((F,\sigma))=(F\mathbin{\triangle} H^\theta_\sigma,\sigma)$ for all $F$.
\item\label{S4} There are a tree $Q\subseteq\omega^{<\omega}$ and a bijection $h\colon T\to Q$ that preserves length and the prefix relation, such that $h$ and its inverse are computable from $\emptyset''$.
\item\label{S5} For every finite $F\subseteq\omega$, the class of automorphisms $\theta$ of $\mathcal S$ with $\theta((\emp,\emp))=(F,\emp)$ is Muchnik equivalent to the class of sequences $(q_j)_{j\in F}$ of paths $q_j\in[Q]$ with $q_j(0)=j$, that is, each member of either class computes a member of the other. In particular such a $\theta$ exists if and only if $[Q]$ has a path through $\langle j\rangle$ for every $j\in F$.
\item\label{S6} For $\sigma\in Q$ and $i<|\sigma|$, $\sigma(i)$ is even if and only if $i\notin\emptyset''$. So every path through $Q$ computes $\emptyset''$.
\end{enumerate}

Properties~\ref{S3} and~\ref{S5} correspond to Claims~2.1 and~2.2 of~\cite{turetsky}, and~\ref{S6} is the coding of~\cite[proof of Lemma~2]{cr}. Csima and Rossegger describe the combined construction, sketch its verification and refer to Turetsky's verification for~\ref{S1}. We use these properties in the form above and relative to an oracle (Lemma~\ref{lem:pointed-rel}), and the details listed at the start of Section~\ref{sec:coding-construction} enter the verification, so we give the construction and its verification in full.

\begin{lemma}\label{lem:pointed}
For every uniformly computable sequence of trees $(T_n)_{n\in\omega}$ there is a computable structure $\mathcal A$ with
\[
\CatSpec(\mathcal A)=\uparrow\z''\cap\bigcap_{\{n:[T_n]\neq\emp\}}\pj{T_n}.
\]
Moreover every self-embedding of $\mathcal A$ is onto, every computable structure bi-embeddable with $\mathcal A$ is isomorphic to $\mathcal A$, and $\CatSpecb(\mathcal A)=\CatSpec(\mathcal A)$.
\end{lemma}

The idea is to name one main point of $\mathcal S$ as a constant. A computable copy of the expanded structure is, up to a computable isomorphism of the reduct, the structure $\mathcal S$ with a different point named; by~\ref{S3} and~\ref{S5} that point is $(F,\emp)$ for a finite $F$ all of whose members begin paths through $Q$. Matching the two named points requires only the finitely many paths indexed by $F$, and these may be chosen separately. Naming a singleton $\{j\}$ forces a path through $Q$ beginning with $j$.

\begin{proof}
Let $T$ consist of the empty string, the strings $\langle 0\rangle\concat 0^k$ ($k\in\omega$), the strings $\langle n+1\rangle$, and the strings $\langle n+1\rangle\concat\tau$ with $\tau\in T_n$ ($n\in\omega$). It is a computable tree with $\emp\in T$. The subtree of $T$ above $\langle 0\rangle$ is a single computable path, and the paths through $T$ above $\langle n+1\rangle$ are the functions $\langle n+1\rangle\concat g$ with $g\in[T_n]$. Let $\mathcal S$, $Q$ and $h$ be as in~\ref{S1}--\ref{S6} for this $T$, and let $j_k$ be the number with $h(\langle k\rangle)=\langle j_k\rangle$. Let $\mathcal A=(\mathcal S,c)$, where the constant $c$ names $(\emp,\emp)$.

Since $h$ is a length-preserving bijection that respects prefixes, it induces a bijection between the paths of $T$ through $\langle k\rangle$ and the paths of $Q$ through $\langle j_k\rangle$. With~\ref{S5} this gives:

\smallskip\noindent\textit{Claim.} For a finite set $F$, the point $(F,\emp)$ lies in the orbit of $(\emp,\emp)$ under the automorphism group of $\mathcal S$ if and only if every $j\in F$ equals $j_k$ for some $k$ with $k=0$ or $[T_{k-1}]\neq\emp$.

\smallskip
First let $\mathbf a\geq\z''$ compute a path through every $T_n$ with $[T_n]\neq\emp$, and let $\mathcal A'=(\mathcal S',c')$ be a computable copy of $\mathcal A$. By~\ref{S1} there is a computable isomorphism $\psi$ from $\mathcal S'$ onto $\mathcal S$. Since $\mathcal A'\cong\mathcal A$, the point $\psi(c')$ is in the orbit of $(\emp,\emp)$, so by~\ref{S3} $\psi(c')=(F,\emp)$ for a finite $F$, and $F$ is as in the Claim. For each $j_k\in F$ fix an $\mathbf a$-computable path through $T$ above $\langle k\rangle$: for $k=0$ it is computable, and for $k=n+1$ it comes from an $\mathbf a$-computable path through $T_n$. Applying $h$, which is computable from $\emptyset''\leq_T\mathbf a$, gives $\mathbf a$-computable paths $q_j\in[Q]$ with $q_j(0)=j$ for $j\in F$. By~\ref{S5} these finitely many paths compute an automorphism $\beta$ of $\mathcal S$ with $\beta((\emp,\emp))=(F,\emp)$, and $\beta^{-1}\leq_T\beta$. Then $\beta^{-1}\circ\psi$ is an $\mathbf a$-computable isomorphism from $\mathcal A'$ onto $\mathcal A$. So $\mathbf a\in\CatSpec(\mathcal A)$.

Conversely, let $\mathbf a\in\CatSpec(\mathcal A)$. By the Claim with $F=\{j_0\}$ there is an automorphism $\beta$ of $\mathcal S$ with $\beta((\emp,\emp))=(\{j_0\},\emp)$, so $\mathcal A_0=(\mathcal S,(\{j_0\},\emp))$ is a computable copy of $\mathcal A$. An $\mathbf a$-computable isomorphism from $\mathcal A$ onto $\mathcal A_0$ is an automorphism $\theta$ of $\mathcal S$ with $\theta((\emp,\emp))=(\{j_0\},\emp)$. By~\ref{S5} it computes a path through $Q$, which computes $\emptyset''$ by~\ref{S6}. Hence $\mathbf a\geq\z''$. Now let $[T_n]\neq\emp$. In the same way $\mathcal A_{n+1}=(\mathcal S,(\{j_{n+1}\},\emp))$ is a computable copy of $\mathcal A$, and an $\mathbf a$-computable isomorphism computes a path $q\in[Q]$ with $q(0)=j_{n+1}$. Applying $h^{-1}$, computable from $\emptyset''\leq_T\mathbf a$, gives an $\mathbf a$-computable path through $T$ above $\langle n+1\rangle$, and hence through $T_n$. So $\mathbf a\in\pj{T_n}$.

Finally, let $e$ be a self-embedding of $\mathcal A$. It preserves the relation for $\mathrm{Aux}$ and each $W_\sigma$ in both directions, so it maps main points over $\sigma$ to main points over $\sigma$ and auxiliary points to auxiliary points. Fix $\sigma$ and let $e((\emp,\sigma))=(H,\sigma)$. The unique $E_i$-neighbour of $(G,\sigma)$ is $(G\mathbin{\triangle}\{i\},\sigma)$, and $e$ preserves $E_i$; by induction on $|F|$, $e((F,\sigma))=(F\mathbin{\triangle} H,\sigma)$ for every $F$. So $e\circ e$ is the identity on main points. If $y\in\mathrm{Aux}$ satisfies $V_m(y)$ and $f(y)=x$, then $e(y)\in\mathrm{Aux}$ satisfies $V_m$ and $f(e(y))=e(x)$; by the uniqueness in~\ref{S2}, $e(e(y))$ is the only element of $\mathrm{Aux}$ satisfying $V_m$ with $f$-value $e(e(x))=x$, namely $y$. Therefore $e\circ e$ is the identity and $e$ is onto.

Let $\mathcal B$ be bi-embeddable with $\mathcal A$ by embeddings $\mu\colon\mathcal A\to\mathcal B$ and $\nu\colon\mathcal B\to\mathcal A$. Then $\nu\circ\mu$ is a self-embedding of $\mathcal A$, hence onto. So $\nu$ is onto and is an isomorphism, and $\mu=\nu^{-1}\circ(\nu\circ\mu)$ is onto as well. Thus the structures bi-embeddable with $\mathcal A$ are its copies, every embedding between $\mathcal A$ and such a structure is an isomorphism, and $\CatSpecb(\mathcal A)=\CatSpec(\mathcal A)$.
\end{proof}

\begin{corollary}[{Csima and Rossegger~\cite[Corollary~4]{cr}}]\label{cor:abovejump}
A degree $\mathbf d\geq\z''$ is a strong degree of categoricity if and only if it is treeable.
\end{corollary}
\begin{proof}
One direction is Lemma~\ref{lem:strong-treeable}. Conversely let $T_0$ be a computable tree with $\pj{T_0}=\uparrow\mathbf d$, and let $T_n=\emp$ for $n\geq 1$. Lemma~\ref{lem:pointed} gives $\mathcal A$ with $\CatSpec(\mathcal A)=\uparrow\z''\cap\uparrow\mathbf d=\uparrow\mathbf d$. In the notation of its proof, every isomorphism from $\mathcal A$ onto $\mathcal A_1$ computes a path through $Q$ beginning with $j_1$, hence $\emptyset''$, hence, through $h^{-1}$, a path through $T_0$, hence $\mathbf d$. So $\mathbf d$ is the strong degree of categoricity of $\mathcal A$.
\end{proof}
\subsection{The coding structure}\label{sec:coding-construction}

In this section we construct the structure $\mathcal S$ of Section~\ref{sec:coding} and prove~\ref{S1}--\ref{S6}. The construction is Turetsky's~\cite[proof of Theorem~2]{turetsky}, with the strategies $R_i$ of Csima and Rossegger~\cite[proof of Lemma~2]{cr}; the outcomes of these strategies decide the parity of the last entry of each nonempty chosen string, according to a guess at whether a number belongs to $\emptyset''$, and along the true path the guess is correct. We fix three details of the construction, since the verification depends on them. First, a strategy for $R_i$ has the outcomes $\infty$ and $\mathrm{fin}_k$ ($k\in\omega$), where $\mathrm{fin}_k$ is taken when the strategy has had the outcome $\infty$ exactly $k$ times before. With the order $\infty<\dots<\mathrm{fin}_1<\mathrm{fin}_0$, a strategy is never visited again once a strategy to its left has been visited after it (Claim~\ref{cl:path}), as in Turetsky's construction, so no strategy needs to be initialized; compare~\cite[proof of Lemma~2]{cr}, where the outcomes are $\infty<\mathrm{fin}$ and the proof of Claim~2.2 refers to initialization. Second, chosen strings grow by Turetsky's rule, which keeps the points $(F,\sigma)$ with $F\neq\emp$ two levels below $(\emp,\sigma)$, and at a string that no strategy chooses only $S_0((\emp,\sigma))$ is declared, as in~\cite{turetsky}. Claims~\ref{cl:levels} and~\ref{cl:finite} below use both properties. The description in~\cite[proof of Lemma~2]{cr} grows a string by one level at $(\emp,\sigma)$, declares $S_k((F,\sigma))$ for every $k$ below the new level and every $F\subseteq\{0,\dots,s\}$ at the stage $s$ of the growth, and declares $S_k((\emp,\sigma))$ for all $k<s$ at strings that are not chosen; with these rules Claim~\ref{cl:levels}(iv) fails. Third, a strategy for $M_e$ takes as its candidate for an element over a string $\sigma$ the least element with the required properties, once at least one failed test has been seen for each smaller element, and until then it takes a finite outcome. This makes the candidates nondecreasing, which is used in Claim~\ref{cl:infinf}; compare the strategy for $M_i$ and the proof of Claim~2.8 in~\cite{turetsky}, where the candidate is the oldest element seen at the current stage. Claim~\ref{cl:finite} shows that a strategy on the true path does not wait forever when $\mathcal B_e\cong\mathcal S$.

\subsubsection{Requirements and notation}

Fix a computable tree $T$ with $\emp\in T$. The main points and the relations $\mathrm{Aux}$, $W_\sigma$, $E_i$ and $P$ are as in~\ref{S2}. We fix a computable bijection between the main points and the even numbers, and let $\mathrm{Aux}$ be the set of odd numbers. On main points $f$ is the identity. The relations $V_n$ and the function $f$ on $\mathrm{Aux}$ are defined during the construction, by declarations, as in~\cite[proof of Theorem~2]{turetsky}. To \emph{declare} $S_n(x)$ at a main point $x$ means the following. If some $y\in\mathrm{Aux}$ has already been given $V_n(y)$ and $f(y)=x$, nothing is done. Otherwise let $y$ be the least odd number not used so far; we let $V_n(y)$ hold, $V_m(y)$ fail for every $m\neq n$, and $f(y)=x$, and $y$ is now used. We show after the construction that every odd number is used. Then $\mathcal S$ is computable: to decide $V_n(y)$ or to find $f(y)$ for an odd number $y$, we run the construction until $y$ is used. It satisfies~\ref{S2}, and $S_n(x)$ holds if and only if $S_n(x)$ is declared at some stage. In particular the relations $S_n$ on the main points are c.e., uniformly in $n$.

Let $(\mathcal B_e)_{e\in\omega}$ be an effective list of the partial computable structures in the language of $\mathcal S$ with domain $\omega$: the $e$-th partial computable function is read as the atomic diagram of $\mathcal B_e$, as in the proof of Lemma~\ref{lem:forest-upper}. For an atomic sentence $\xi$ in the language of $\mathcal S$ with constants for the elements of $\omega$, we write $\mathcal B_{e,s}\models\xi$, respectively $\mathcal B_{e,s}\models\neg\xi$, if the computation of the truth value of $\xi$ halts within $s$ steps with value $1$, respectively $0$. For $x\in\omega$ we write $\mathcal B_{e,s}\models S_n(x)$ if there is $y<s$ with $\mathcal B_{e,s}\models\mathrm{Aux}(y)$, $\mathcal B_{e,s}\models V_n(y)$ and $\mathcal B_{e,s}\models f(y)=x$. If $\mathcal B_{e,s}\models\xi$ then $\mathcal B_{e,s'}\models\xi$ for every $s'\geq s$, and if $\mathcal B_e$ is a structure, in particular if $\mathcal B_e\cong\mathcal S$, then its atomic diagram is total and $\mathcal B_e\models\xi$. Since $\mathcal S$ is infinite, every computable copy of $\mathcal S$ is $\mathcal B_e$ for some $e$.

Fix a computable function $r$ such that $i\in\emptyset''$ if and only if $W_{r(i)}$ is finite~\cite[Theorem~4.3.2]{soare}. We have the following requirements.
\begin{itemize}
\item $N_\pi$ for $\pi\in T$: choose a string $h(\pi)$, the image of $\pi$ in $Q$.
\item $R_i$ for $i\in\omega$: make the last entry of $h(\pi)$ even if $i\notin\emptyset''$ and odd if $i\in\emptyset''$, for every $\pi\in T$ with $|\pi|=i+1$.
\item $M_e$ for $e\in\omega$: if $\mathcal B_e\cong\mathcal S$, then there is a computable isomorphism between $\mathcal S$ and $\mathcal B_e$.
\end{itemize}
Fix a computable list $(\mathcal R_\ell)_{\ell\in\omega}$ in which each of these requirements occurs exactly once, $\mathcal R_0=N_\emp$, $N_\pi$ occurs before $N_{\pi\concat j}$, and $R_i$ occurs before $N_\pi$ for every $\pi$ with $|\pi|=i+1$. For instance, after $N_\emp$ list, for $k=0,1,2,\dots$ in turn, $R_k$, then the requirements $N_\pi$ with $\pi\in T$, $|\pi|\leq k+1$ and all entries of $\pi$ at most $k$ that have not been listed before, by increasing length and, within each length, in lexicographic order, and then $M_k$.

A strategy for $N_\pi$ has a single outcome, which we denote by $\star$. A strategy for $R_i$ has the outcomes $\infty$ and $\mathrm{fin}_k$ ($k\in\omega$), ordered by
\[
\infty<\dots<\mathrm{fin}_2<\mathrm{fin}_1<\mathrm{fin}_0.
\]
A strategy for $M_e$ has the outcomes $\infty_\infty$, $\infty_k$ and $k$ ($k\in\omega$), ordered by
\[
\infty_\infty<\dots<\infty_2<\infty_1<\infty_0<\dots<2<1<0,
\]
as in~\cite{turetsky}; the outcomes $\infty_k$ for $k\in\omega\cup\{\infty\}$ are its \emph{infinite outcomes}. The tree of strategies $\Lambda$ is the set of finite strings $\alpha$ such that $\alpha(\ell)$ is an outcome of a strategy for $\mathcal R_\ell$ for every $\ell<|\alpha|$, and $\alpha\in\Lambda$ is a strategy for $\mathcal R_{|\alpha|}$. We write $\alpha<_L\beta$, and say that $\alpha$ is to the left of $\beta$, if $\alpha\mid\beta$ and $\alpha(\ell)<\beta(\ell)$ for the least $\ell$ with $\alpha(\ell)\neq\beta(\ell)$. If $\alpha$ is a strategy for $N_{\pi\concat j}$, then, by the choice of the list, there are a unique $\beta\subset\alpha$ that is a strategy for $N_\pi$ and a unique $\gamma\subset\alpha$ that is a strategy for $R_{|\pi|}$.

\subsubsection{Informal description}

Over each string $\sigma$ the main points form a copy of the cube of finite subsets of $\omega$, and an automorphism acts on it by a translation $F\mapsto F\mathbin{\triangle} H_\sigma$. The relation $P$ forces an automorphism that moves $(\emp,\sigma)$ to $(H_\sigma,\sigma)$ to move $(\emp,\sigma\concat j)$ for every $j\in H_\sigma$, so a translation at the empty string propagates along paths. The relations $S_n$ decide which strings can be moved. At a string $\sigma\notin Q$, the point $(\emp,\sigma)$ satisfies some $S_n$ that no other point over $\sigma$ satisfies, so every automorphism fixes it; over a string in $Q$, every point satisfies every $S_n$. So the automorphisms that move $(\emp,\emp)$ correspond to paths through $Q$. The strategies for the requirements $N_\pi$ build $Q$ as a copy of $T$: each chooses a string and, whenever it is visited, declares further relations $S_n$ at the points over its string. The strategies for $R_i$ make the last entries of the chosen strings code $\emptyset''$. A strategy $\alpha$ for $M_e$ matches each point $(\emp,\sigma)$ of $\mathcal S$ with $\sigma\notin C_\alpha$ with an element $\chi_\alpha(\sigma)$ of $\mathcal B_e$ that satisfies the same $S_n$. For the finitely many strings $\sigma\in C_\alpha$, which may lie in $Q$, it instead follows candidates $x_\alpha(\sigma,s)$ that are related by $P$ to the elements matched with the points $(\emp,\sigma\concat j)$. If $\mathcal B_e\cong\mathcal S$, then the strategy for $M_e$ on the true path has an outcome $\infty_k$ with $k\in\omega$, the candidates converge, and the matching, corrected at finitely many places, extends along the relations $E_j$ to a computable isomorphism.

\subsubsection{Construction}

The stages are $s=1,2,3,\dots$. At stage $s$ we visit strategies $\alpha_0\subset\alpha_1\subset\dots\subset\alpha_s$ with $|\alpha_\ell|=\ell$. We first visit $\alpha_0=\emp$. When a strategy $\alpha_\ell$ is visited it acts as described below and takes an outcome $o$; if $\ell<s$, we then visit $\alpha_{\ell+1}=\alpha_\ell\concat o$. After $\alpha_s$ has acted, the global strategy acts and the stage ends. A strategy for some $N_\pi$ chooses at most one string, at its first visit; it then \emph{has chosen} this string.

\emph{Growing a string.} To grow a string $\sigma$ at stage $s$, let $n$ be the largest number such that $S_n((\emp,\sigma))$ has been declared before, with $n=-1$ if there is none. Declare, in a fixed computable order, $S_k((\emp,\sigma))$ for every $k<n+2$, and $S_k((F,\sigma))$ for every $F\subseteq\{0,\dots,s-1\}$ and every $k<n$.

\emph{The global strategy.} At the end of stage $s$, declare, in a fixed computable order, $S_0((\emp,\sigma))$ for every $\sigma\in s^{<s}$, that is, every $\sigma$ with $|\sigma|<s$ and all entries less than $s$, that no strategy has chosen.

\emph{Strategy for $N_\emp$.} Its only strategy is the root $\emp$ of $\Lambda$. At its first visit it chooses the empty string. At every visit it grows the empty string, and it takes the outcome $\star$.

\emph{Strategy for $N_{\pi\concat j}$.} Let $\alpha$ be a strategy for $N_{\pi\concat j}$, let $\beta\subset\alpha$ be the strategy for $N_\pi$ and $\gamma\subset\alpha$ the strategy for $R_{|\pi|}$, and let $\zeta$ be the string chosen by $\beta$; $\beta$ chooses it at its first visit, which is no later than the first visit to $\alpha$. At its first visit, at stage $s_0$, $\alpha$ chooses $\zeta\concat m$, where $m$ is the least number greater than $s_0$ and than every entry of every string chosen so far, including strings chosen earlier in stage $s_0$, that is even if $\gamma\concat\infty\subseteq\alpha$ and odd otherwise. At every visit, including the first, $\alpha$ grows the string it has chosen, and it takes the outcome $\star$.

\emph{Strategy for $R_i$.} Let $\gamma$ be a strategy for $R_i$ visited at stage $s$, and let $u<s$ be the last stage at which $\gamma$ was visited, with $u=0$ if there is none. If $W_{r(i),s}\neq W_{r(i),u}$, then $\gamma$ takes the outcome $\infty$. Otherwise it takes the outcome $\mathrm{fin}_k$, where $k$ is the number of stages before $s$ at which $\gamma$ had the outcome $\infty$.

\emph{Levels.} We call $n$ the \emph{level} of a declaration of $S_n(x)$, and the largest level declared at $(\emp,\sigma)$ is the largest $n$ such that $S_n((\emp,\sigma))$ has been declared. For a string $\sigma$ and a stage $s\geq2$ with $\sigma\in(s-1)^{<s-1}$, let $n_\sigma(s)$ be the largest $n$ such that $S_n((\emp,\sigma))$ has been declared before stage $s$. Claim~\ref{cl:levels} shows that $n_\sigma(s)$ is defined.

\emph{Strategy for $M_e$.} Let $\alpha$ be a strategy for $M_e$, and let $C_\alpha$ be the set of strings chosen by strategies $\beta\subset\alpha$. Each such $\beta$ chooses its string no later than the first visit to $\alpha$, so $C_\alpha$ is fixed from then on. The strategy $\alpha$ builds a partial map $\chi_\alpha$ from strings to $\omega$; once $\chi_\alpha(\sigma)$ is defined, it is never changed. Suppose that $\alpha$ is visited at stage $s$. Let $k_0$ be the number of stages before $s$ at which $\alpha$ had an infinite outcome, let $t$ be the last such stage, with $t=0$ if there is none, and let $k_1$ be the number of stages before $s$ at which $\alpha$ had the outcome $\infty_\infty$. Let $B_\alpha(s)$ be the set of strings $\sigma\in t^{<t}$ that have not been chosen by any strategy $\beta$ with $\beta\subset\alpha$ or $\beta\supseteq\alpha\concat k_0$, and let $D_\alpha(s)$ be the set of $\sigma\in B_\alpha(s)$ that have not been chosen by any strategy $\beta\supseteq\alpha\concat\infty_\infty$. By Claim~\ref{cl:choices}(i), a string in $t^{<t}$ that is chosen at all is chosen no later than stage $t<s$, so these sets do not depend on whether ``chosen'' refers to the beginning of stage $s$ or to the whole construction. The empty string is chosen by the root, which is $\subset\alpha$, so every string in $B_\alpha(s)$ is nonempty.
\begin{enumerate}[label=(\arabic*)]
\item For every $\sigma\in B_\alpha(s)$ for which $\chi_\alpha(\sigma)$ is undefined: if there is $x<s$ with $\mathcal B_{e,s}\models W_\sigma(x)$ and $\mathcal B_{e,s}\models S_{n_\sigma(t+1)}(x)$, let $\chi_\alpha(\sigma)$ be the least such $x$.
\item Condition~(a) holds if for every $\sigma\in B_\alpha(s)$, $\chi_\alpha(\sigma)$ is defined, $\mathcal B_{e,s}\models S_{n_\sigma(t+1)}(\chi_\alpha(\sigma))$, and $\mathcal B_{e,s}\models P(\chi_\alpha(\sigma),\chi_\alpha(\sigma\concat j))$ for every $j$ with $\sigma\concat j\in B_\alpha(s)$.
\item Condition~(b) holds if~(a) holds and for every $\sigma\in C_\alpha$ there is $y<s$ such that
\begin{itemize}
\item $\mathcal B_{e,s}\models W_\sigma(y)$, and $\mathcal B_{e,s}\models P(y,\chi_\alpha(\sigma\concat j))$ for every $j$ with $\sigma\concat j\in D_\alpha(s)$; and
\item for every $y'<y$, either $\mathcal B_{e,s}\models\neg W_\sigma(y')$, or $\mathcal B_{e,s}\models\neg P(y',\chi_\alpha(\sigma\concat j))$ for some $j$ with $\sigma\concat j\in D_\alpha(s)$.
\end{itemize}
Such a $y$ is unique, since a truth value computed as $1$ is not also computed as $0$, and we denote it by $x_\alpha(\sigma,s)$.
\item If~(a) or~(b) fails, $\alpha$ takes the outcome $k_0$. Otherwise, if $t>0$ and $x_\alpha(\sigma,s)=x_\alpha(\sigma,t)$ for every $\sigma\in C_\alpha$, then $\alpha$ takes the outcome $\infty_{k_1}$, and otherwise the outcome $\infty_\infty$.
\end{enumerate}
In~(1), $n_\sigma(t+1)$ is defined because $\sigma\in t^{<t}$. In~(4), if $t>0$ then~(b) held at stage $t$, since $\alpha$ had an infinite outcome then, so $x_\alpha(\sigma,t)$ is defined for every $\sigma\in C_\alpha$.

This completes the construction. A string other than the empty string that is chosen has all its entries positive, since $m>s_0\geq1$ in the strategy for $N_{\pi\concat j}$. So for $s\geq2$ the string $0^{s-1}$, which lies in $s^{<s}$ but not in $u^{<u}$ for $u<s$, is never chosen, and the global strategy declares $S_0((\emp,0^{s-1}))$ for the first time at the end of stage $s$. Hence some odd number is used for the first time at every stage $s\geq2$, and every odd number is used.

\subsubsection{Verification}

\begin{claim}\label{cl:path}
\begin{enumerate}[label=\textup{(\roman*)}]
\item If a strategy $\alpha$ is visited at a stage $u$ and a strategy $\beta<_L\alpha$ is visited at a stage $u'>u$, then $\alpha$ is not visited at any stage after $u'$.
\item There is a unique function $p$ such that each $p\pref\ell$ is visited at infinitely many stages and, for every $\ell$, $p(\ell)$ is the leftmost outcome $o$ such that $(p\pref\ell)\concat o$ is visited at infinitely many stages. A strategy that is not an initial segment of $p$ is visited at only finitely many stages, and $p\leq_T\emptyset''$.
\end{enumerate}
\end{claim}

We call $p$ the \emph{true path}, and $p(\ell)$ the \emph{true outcome} of $p\pref\ell$.

\begin{proof}
(i) Let $\delta$ be the longest common initial segment of $\alpha$ and $\beta$, and let $\delta\concat o\subseteq\alpha$ and $\delta\concat o'\subseteq\beta$, so $o'<o$. Then $\delta$ is not a strategy for some $N_\pi$, and $\delta$ takes the outcome $o$ at stage $u$ and $o'$ at stage $u'$. We show that $\delta$ never takes the outcome $o$ after stage $u'$; then $\alpha$ is not visited after $u'$. If $\delta$ is a strategy for $R_i$, then $o=\mathrm{fin}_k$ for some $k$, and $o'$ is $\infty$ or $\mathrm{fin}_{k'}$ with $k'>k$. In both cases $\delta$ has had the outcome $\infty$ more than $k$ times before any stage after $u'$, so it does not take the outcome $\mathrm{fin}_k$ again. Let $\delta$ be a strategy for $M_e$. If $o=k\in\omega$, then $o'$ is an infinite outcome or $o'=k'>k$; in both cases $\delta$ has had an infinite outcome more than $k$ times before any stage after $u'$, so it does not take the outcome $k$ again. If $o=\infty_k$ with $k\in\omega$, then $o'=\infty_\infty$ or $o'=\infty_{k'}$ with $k'>k$. In the first case, $\delta$ had the outcome $\infty_\infty$ at least $k$ times before $u'$ and at stage $u'$; in the second, at least $k'$ times before $u'$. So it has had the outcome $\infty_\infty$ more than $k$ times before any stage after $u'$, and it does not take the outcome $\infty_k$ again. Finally, $o=\infty_\infty$ is impossible, since no outcome is smaller.

(ii) We define $p(\ell)$ by recursion, assuming that $\delta=p\pref\ell$ is visited at infinitely many stages. If $\delta$ is a strategy for some $N_\pi$, let $p(\ell)=\star$. Let $\delta$ be a strategy for $R_i$. If $\delta$ takes the outcome $\infty$ infinitely often, let $p(\ell)=\infty$. Otherwise let $K$ be the number of stages at which it takes the outcome $\infty$; it takes the outcome $\mathrm{fin}_K$ at every visit after the last of them, and it never takes an outcome $\mathrm{fin}_{k'}$ with $k'>K$; let $p(\ell)=\mathrm{fin}_K$. Let $\delta$ be a strategy for $M_e$. If it takes infinite outcomes infinitely often, either it takes $\infty_\infty$ infinitely often and we let $p(\ell)=\infty_\infty$, or it takes $\infty_\infty$ at exactly $K$ stages for some $K$; then every infinite outcome after the last of them is $\infty_K$, no outcome $\infty_{k'}$ with $k'>K$ is ever taken, and we let $p(\ell)=\infty_K$. If it takes infinite outcomes at exactly $K$ stages, then it takes the outcome $K$ at every visit after the last of them, it never takes an outcome $k'>K$, and we let $p(\ell)=K$. In each case $p(\ell)$ is the leftmost outcome taken infinitely often by $\delta$, and $\delta\concat p(\ell)$ is visited at infinitely many stages.

Let $\beta$ be a strategy that is not an initial segment of $p$, let $\delta=\beta\pref\ell$ be its longest initial segment on $p$, and let $o=\beta(\ell)\neq p(\ell)$. If $o<p(\ell)$, then $\delta\concat o$ is visited at only finitely many stages, by the choice of $p(\ell)$. If $p(\ell)<o$ and $\delta\concat o$ is visited at some stage $u$, then $\delta\concat p(\ell)$ is visited at some stage $u'>u$, and by~(i) $\delta\concat o$ is not visited after $u'$. In both cases $\beta$ is visited at only finitely many stages.

The construction is computable. Whether a strategy takes a given outcome infinitely often is a $\Pi^0_2$ question, and how often it takes it, if finitely often, can be found by asking $\emptyset'$ whether it takes it at least $k$ times, for $k=0,1,\dots$. So $\emptyset''$ computes $p$ by the recursion above.
\end{proof}

For a strategy $\gamma$ for $R_i$ on the true path, let $u_0<u_1<\dots$ be the stages at which it is visited. It takes the outcome $\infty$ at $u_{n+1}$ if and only if $W_{r(i),u_{n+1}}\neq W_{r(i),u_n}$. Since these sets increase with union $W_{r(i)}$, this happens infinitely often if and only if $W_{r(i)}$ is infinite. So the true outcome of $\gamma$ is $\infty$ if and only if $i\notin\emptyset''$.

\begin{claim}\label{cl:choices}
\begin{enumerate}[label=\textup{(\roman*)}]
\item A string chosen by a strategy for $N_\pi$ has length $|\pi|$, and no string is chosen by two strategies. The empty string is chosen at stage $1$, and the last entry of a nonempty string chosen at stage $s_0$ is greater than $s_0$. Hence a nonempty string in $s^{<s}$ that is chosen at all is chosen before stage $s$.
\item For $\pi\in T$, let $h(\pi)$ be the string chosen by the strategy for $N_\pi$ on the true path, and let $Q=\{h(\pi):\pi\in T\}$. Then $Q$ is a tree, $h\colon T\to Q$ is a bijection that preserves length, $h(\pi\concat j)=h(\pi)\concat m$ for some $m$, and $h(\pi)\subseteq h(\pi')$ if and only if $\pi\subseteq\pi'$. Moreover $h$ and its inverse are computable from $\emptyset''$. So~\ref{S4} holds.
\end{enumerate}
\end{claim}

\begin{proof}
(i) The root chooses the empty string. A strategy $\alpha$ for $N_{\pi\concat j}$ chooses $\zeta\concat m$, where $\zeta$ is chosen by the strategy $\beta\subset\alpha$ for $N_\pi$; by induction $|\zeta|=|\pi|$. Every string chosen before $\zeta\concat m$ is different from it: either its length or its prefix of length $|\zeta|$ differs, or its last entry is less than $m$. The last entry $m$ is greater than the stage $s_0$ at which it is chosen. If a string in $s^{<s}$ is chosen at stage $s_0$, then $s_0<m<s$.

(ii) The strategy $p\pref\ell$ with $\mathcal R_\ell=N_\pi$ is visited, so it has chosen a string, and $h$ is defined on $T$. If $\alpha$ is the strategy for $N_{\pi\concat j}$ on the true path, then the strategy $\beta\subset\alpha$ for $N_\pi$ is on the true path, so $\alpha$ chooses $h(\pi)\concat m$ for some $m$. By induction, $h(\pi)\pref k=h(\pi\pref k)$ for $k\leq|\pi|$, and $|h(\pi)|=|\pi|$. Different elements of $T$ have different strategies on the true path, so $h$ is injective by~(i). Since $T$ is a tree, $Q$ is a tree. If $h(\pi)\subseteq h(\pi')$, then $h(\pi'\pref|\pi|)=h(\pi')\pref|\pi|=h(\pi)$, so $\pi'\pref|\pi|=\pi$. Given $\pi\in T$, $\emptyset''$ computes the strategy for $N_\pi$ on the true path by Claim~\ref{cl:path}, and the string it chooses is found by running the construction until its first visit. Given $\sigma\in Q$, $h^{-1}(\sigma)$ is found by searching for $\pi\in T$ with $h(\pi)=\sigma$.
\end{proof}

\begin{claim}\label{cl:levels}
Let $\sigma$ be a string.
\begin{enumerate}[label=\textup{(\roman*)}]
\item If no strategy chooses $\sigma$, then the only declaration made at main points over $\sigma$ is $S_0((\emp,\sigma))$, made at the end of the least stage $u$ with $\sigma\in u^{<u}$. So $n_\sigma(s)=0$ whenever $\sigma\in(s-1)^{<s-1}$.
\item If $\sigma$ is chosen, then all declarations at main points over $\sigma$ are made when $\sigma$ grows, which happens at the stages at which the strategy that chose it is visited. For $s$ with $\sigma\in(s-1)^{<s-1}$, $n_\sigma(s)$ is defined; $n_\sigma(s+1)=n_\sigma(s)+1$ if $\sigma$ grows at stage $s$, and $n_\sigma(s+1)=n_\sigma(s)$ otherwise. Before stage $s$, $S_k((F,\sigma))$ has been declared for no $F\neq\emp$ and $k\geq n_\sigma(s)-1$.
\item If $\sigma\in Q$, then $\mathcal S\models S_n((F,\sigma))$ for every $n$ and every $F$.
\item If $\sigma\notin Q$, then $n_\sigma=\lim_sn_\sigma(s)$ exists, $\mathcal S\models S_{n_\sigma}((\emp,\sigma))$, and $\mathcal S\not\models S_k((F,\sigma))$ for every $F\neq\emp$ and every $k\geq n_\sigma-1$. In particular $(\emp,\sigma)$ is the only element of $\mathcal S$ satisfying $W_\sigma\wedge S_{n_\sigma}$, and if $n_\sigma\geq1$ it is the only element satisfying $W_\sigma\wedge S_{n_\sigma-1}$.
\end{enumerate}
\end{claim}

\begin{proof}
Declarations at main points over $\sigma$ are made only by growing $\sigma$, which only the strategy that chose $\sigma$ does, and by the global strategy, which acts at $\sigma$ only at the end of stages $u$ with $\sigma\in u^{<u}$ at which $\sigma$ has not been chosen. By Claim~\ref{cl:choices}(i), if $\sigma\in u^{<u}$ is not chosen by the end of stage $u$, then it is never chosen. This gives~(i).

(ii) Let $\sigma$ be chosen at stage $s_0$. If $\sigma$ is nonempty, its last entry is greater than $s_0$, so the global strategy never acts at $\sigma$ (before stage $s_0$ because $\sigma\notin u^{<u}$ for $u\leq s_0$, and afterwards because $\sigma$ is chosen); the empty string is chosen at stage $1$, before the global strategy first acts. The strategy that chose $\sigma$ grows it at stage $s_0$. If $\sigma\in(s-1)^{<s-1}$, then $s_0\leq s-1$, so $S_0((\emp,\sigma))$ has been declared before stage $s$ and $n_\sigma(s)$ is defined. A growth of $\sigma$ at a time when $S_n((\emp,\sigma))$ is the largest level declared at $(\emp,\sigma)$ makes $S_{n+1}((\emp,\sigma))$ the largest one, and declares $S_k((F,\sigma))$ with $F\neq\emp$ only for $k<n$, that is, for $k\leq(n+1)-2$. So, by induction on the number of growths, $S_k((F,\sigma))$ with $F\neq\emp$ has only been declared for $k$ at most $2$ less than the largest level declared at $(\emp,\sigma)$. Since $\sigma$ grows at most once at each stage, this gives~(ii).

(iii) If $\sigma\in Q$, then $\sigma$ was chosen by a strategy on the true path, which is visited at infinitely many stages. So $\sigma$ grows at infinitely many stages, and the largest level declared at $(\emp,\sigma)$ tends to infinity. Given $F$ and $n$, let $s$ be a stage with $F\subseteq\{0,\dots,s-1\}$ at which $\sigma$ grows and the largest level declared at $(\emp,\sigma)$ before this growth is greater than $n$; this growth declares $S_n((F,\sigma))$.

(iv) If $\sigma\notin Q$ is chosen, then the strategy that chose it is not on the true path, since otherwise $\sigma=h(\pi)$ for some $\pi$. By Claim~\ref{cl:path}(ii) it is visited at only finitely many stages, so $\sigma$ grows only finitely often, and~(ii) gives the conclusion. If $\sigma$ is not chosen, (i) gives it with $n_\sigma=0$. Every level from $0$ to $n_\sigma$ is declared at $(\emp,\sigma)$. Auxiliary points do not satisfy $W_\sigma$.
\end{proof}

\begin{claim}\label{cl:aut}
\begin{enumerate}[label=\textup{(\roman*)}]
\item Property~\ref{S3} holds.
\item Let $\theta$ be an automorphism of $\mathcal S$, and write $H_\sigma$ for $H^\theta_\sigma$. Then $j\in H_\sigma$ if and only if $|H_{\sigma\concat j}|$ is odd, for every $\sigma$ and $j$, and $H_\sigma=\emp$ for every $\sigma\notin Q$.
\item Conversely, let $(H_\sigma)_{\sigma\in\omega^{<\omega}}$ be finite sets with the two properties in~(ii). Let $\theta((F,\sigma))=(F\mathbin{\triangle} H_\sigma,\sigma)$ for main points, and for $y\in\mathrm{Aux}$ with $V_n(y)$ let $\theta(y)$ be the unique $y'\in\mathrm{Aux}$ with $V_n(y')$ and $f(y')=\theta(f(y))$. Then $\theta$ is an automorphism of $\mathcal S$, and it is computable from the sequence $(H_\sigma)_\sigma$.
\item Property~\ref{S5} holds, and the reductions in both directions are uniform.
\end{enumerate}
\end{claim}

\begin{proof}
(i) This is the argument of~\cite[Claim~2.1]{turetsky}. An automorphism $\theta$ preserves $\mathrm{Aux}$ and each $W_\sigma$, so it maps the main points over $\sigma$ onto themselves. Let $\theta((\emp,\sigma))=(H,\sigma)$. We show $\theta((F,\sigma))=(F\mathbin{\triangle} H,\sigma)$ by induction on $|F|$. For $F\neq\emp$ pick $i\in F$ and let $G=F\setminus\{i\}$. Then $E_i((G,\sigma),(F,\sigma))$, so $E_i((G\mathbin{\triangle} H,\sigma),\theta((F,\sigma)))$, and the only main point in this relation with $(G\mathbin{\triangle} H,\sigma)$ is $(G\mathbin{\triangle} H\mathbin{\triangle}\{i\},\sigma)=(F\mathbin{\triangle} H,\sigma)$.

(ii) Since $P((\emp,\sigma),(\emp,\sigma\concat j))$ holds, so does $P((H_\sigma,\sigma),(H_{\sigma\concat j},\sigma\concat j))$, which says that $j\in H_\sigma$ if and only if $|H_{\sigma\concat j}|$ is odd. If $\sigma\notin Q$, then $(\emp,\sigma)$ is the only element satisfying $W_\sigma\wedge S_{n_\sigma}$ by Claim~\ref{cl:levels}(iv); $\theta$ preserves this formula, so $\theta((\emp,\sigma))=(\emp,\sigma)$ and $H_\sigma=\emp$.

(iii) On the main points over each $\sigma$, $\theta$ is a bijection, its own inverse, and it preserves $W_\sigma$ and every $E_i$. It preserves $P$: since $|G\mathbin{\triangle} H|\equiv|G|+|H|\pmod 2$, the condition ``$j\in F\mathbin{\triangle} H_\sigma$ if and only if $|G\mathbin{\triangle} H_{\sigma\concat j}|$ is odd'' is equivalent to ``$j\in F$ if and only if $|G|$ is odd'', because $j\in H_\sigma$ if and only if $|H_{\sigma\concat j}|$ is odd. It preserves each $S_n$ in both directions on the main points: over $\sigma\notin Q$ it is the identity, and over $\sigma\in Q$ every main point satisfies every $S_n$ by Claim~\ref{cl:levels}(iii). Hence for $y\in\mathrm{Aux}$ with $V_n(y)$ we have $S_n(\theta(f(y)))$, so $\theta(y)$ exists, and it is unique by~\ref{S2}. Applying the same definition twice gives the identity, so $\theta$ is a bijection of $\mathrm{Aux}$, and it preserves $\mathrm{Aux}$, every $V_n$ and $f$. So $\theta$ is an automorphism. Given $(H_\sigma)_\sigma$, $\theta$ is computed on main points directly, and on $y\in\mathrm{Aux}$ by finding the $n$ with $V_n(y)$ and then searching for $\theta(y)$, using that $\mathcal S$ is computable.

(iv) Let $\theta$ be an automorphism with $\theta((\emp,\emp))=(F,\emp)$, so $H_\emp=F$, and let $j\in F$. Let $\sigma_0=\langle j\rangle$ and $\sigma_{k+1}=\sigma_k\concat\min H_{\sigma_k}$. By~(ii) and induction, $|H_{\sigma_k}|$ is odd, in particular $H_{\sigma_k}\neq\emp$, and so $\sigma_k\in Q$. So $q_j=\bigcup_k\sigma_k$ is a path through $Q$ with $q_j(0)=j$, computed from $\theta$, since $H_\sigma$ can be read off $\theta((\emp,\sigma))$. Conversely, let $q_j\in[Q]$ with $q_j(0)=j$ for $j\in F$. Let $H_\emp=F$; for nonempty $\sigma$ let $H_\sigma=\{q_j(|\sigma|)\}$ if $\sigma\subset q_j$ for some $j\in F$, and $H_\sigma=\emp$ otherwise. This is well defined, since the paths $q_j$ have different first entries. We check~(ii). For $\sigma=\emp$: if $j\in F$ then $H_{\langle j\rangle}$ is a singleton, and if $j\notin F$ then $\langle j\rangle$ is a prefix of no $q_{j'}$, so $H_{\langle j\rangle}=\emp$. For nonempty $\sigma\subset q_{j'}$: $H_{\sigma\concat j}$ is a singleton if $j=q_{j'}(|\sigma|)$, that is, if $j\in H_\sigma$, and empty otherwise. For nonempty $\sigma$ that is a prefix of no $q_{j'}$, $H_\sigma$ and all $H_{\sigma\concat j}$ are empty. Finally $H_\sigma\neq\emp$ only if $\sigma=\emp$ or $\sigma$ is a prefix of a path through $Q$, and then $\sigma\in Q$. By~(iii) the sets $H_\sigma$ define an automorphism $\theta$, computable from $(q_j)_{j\in F}$, and $\theta((\emp,\emp))=(F,\emp)$.
\end{proof}

\begin{claim}\label{cl:parity}
Property~\ref{S6} holds.
\end{claim}

\begin{proof}
Let $\sigma=h(\pi)\in Q$ and $i<|\sigma|$. Then $\sigma(i)$ is the last entry of $h(\pi\pref(i+1))$, which is chosen by the strategy $\alpha$ for $N_{\pi\pref(i+1)}$ on the true path. The strategy $\gamma\subset\alpha$ for $R_i$ is on the true path, so $\gamma\concat o\subseteq\alpha$ for its true outcome $o$. By the choice of $m$, $\sigma(i)$ is even if and only if $o=\infty$, that is, if and only if $i\notin\emptyset''$. If $q\in[Q]$, then $q\pref n\in Q$ for every $n$, so $i\in\emptyset''$ if and only if $q(i)$ is odd.
\end{proof}

\begin{claim}\label{cl:B}
Let $\alpha$ be a strategy for $M_e$ visited at stages $s_0<s_1$.
\begin{enumerate}[label=\textup{(\roman*)}]
\item $B_\alpha(s_0)\subseteq B_\alpha(s_1)$ and $D_\alpha(s_0)\subseteq D_\alpha(s_1)$. If $\alpha$ has no infinite outcome at any stage in $[s_0,s_1)$, then $B_\alpha(s_0)=B_\alpha(s_1)$ and $D_\alpha(s_0)=D_\alpha(s_1)$.
\item Let $\alpha$ be visited at stage $s$, let $t$ be the last stage before $s$ at which $\alpha$ had an infinite outcome, and let $\sigma\in B_\alpha(s)$. Then $\sigma$ does not grow at any stage $u$ with $t<u<s$.
\end{enumerate}
\end{claim}

\begin{proof}
(i) The part about $B_\alpha$ is the analogue of~\cite[Claim~2.5]{turetsky}. For $i<2$ let $k^i$ be the number of stages before $s_i$ at which $\alpha$ had an infinite outcome, and $t_i$ the last such stage ($t_i=0$ if there is none); so $k^0\leq k^1$ and $t_0\leq t_1$. If no infinite outcome occurs in $[s_0,s_1)$, then $k^0=k^1$ and $t_0=t_1$, and the two sets are defined in the same way. In general, let $\sigma\in B_\alpha(s_0)$. Then $\sigma\in t_0^{<t_0}\subseteq t_1^{<t_1}$ and $\sigma$ is not chosen by any $\beta\subset\alpha$. Suppose that $\sigma$ is chosen by some $\beta\supseteq\alpha\concat k^1$. If $k^1=k^0$, then $\sigma\notin B_\alpha(s_0)$; so $k^1>k^0$. Since $\sigma$ is nonempty, $\beta$ chose it before stage $t_0<s_0$, by Claim~\ref{cl:choices}(i), so $\alpha\concat k^1$ was visited before $s_0$. But $\alpha$ takes the outcome $k^1$ only at stages before which it has had $k^1$ infinite outcomes, and before $s_0$ it has had only $k^0<k^1$. So $\sigma\in B_\alpha(s_1)$. Whether $\sigma$ is chosen by a strategy $\beta\supseteq\alpha\concat\infty_\infty$ does not depend on the stage, so $D_\alpha(s_0)\subseteq D_\alpha(s_1)$.

(ii) We may assume that $\sigma$ is chosen, by a strategy $\beta$; then $\beta\not\subset\alpha$ and $\beta\not\supseteq\alpha\concat k_0$, where $k_0$ is the number of stages before $s$ at which $\alpha$ had an infinite outcome. By Claim~\ref{cl:choices}(i), $\beta$ chose $\sigma$ at a stage $c<t$. Suppose that $\beta$ is visited at a stage $u$ with $t<u<s$. If $\beta\supseteq\alpha$, then $\alpha$ is visited at $u$; since $t<u<s$, it has had $k_0$ infinite outcomes before $u$ and takes no infinite outcome at $u$, so it takes the outcome $k_0$, and $\beta\supseteq\alpha\concat k_0$, a contradiction. Otherwise $\beta\mid\alpha$. If $\beta<_L\alpha$, then $\alpha$, visited at $t<u$, is not visited after $u$ by Claim~\ref{cl:path}(i), although it is visited at $s$. If $\alpha<_L\beta$, then $\beta$, visited at $c<t$, is not visited after $t$, although it is visited at $u$.
\end{proof}

\begin{claim}\label{cl:finite}
Let $\alpha$ be the strategy for $M_e$ on the true path, and suppose that its true outcome is some $K\in\omega$. Then $\mathcal B_e\not\cong\mathcal S$.
\end{claim}

\begin{proof}
By the proof of Claim~\ref{cl:path}(ii), $\alpha$ has an infinite outcome at exactly $K$ stages; let $t$ be the last of them, with $t=0$ if $K=0$, and let $s_*$ be the first stage after $t$ at which $\alpha$ is visited. Suppose that $\psi$ is an isomorphism from $\mathcal B_e$ onto $\mathcal S$; in particular the atomic diagram of $\mathcal B_e$ is total. By Claim~\ref{cl:B}(i), $B_*=B_\alpha(s)$ and $D_*=D_\alpha(s)$ do not depend on the stage $s\geq s_*$ at which $\alpha$ is visited. If $B_*\neq\emp$ then $t>0$.

\emph{Step 1: every $\sigma\in B_*$ is not in $Q$, and $n_\sigma(s)=n_\sigma(t+1)$ for all $s\geq t+1$.} If $\sigma\in B_*$ is not chosen, this holds by Claim~\ref{cl:levels}(i), since chosen strings are the only members of $Q$. Let $\sigma$ be chosen by $\beta$; then $\beta\not\subset\alpha$ and $\beta\not\supseteq\alpha\concat K$. We show that $\beta$ is not visited after stage $t$. If $\beta\supseteq\alpha\concat o$ for an infinite outcome $o$, then $\beta$ is visited only at stages at which $\alpha$ has an infinite outcome, and these are at most $t$. If $\beta\supseteq\alpha\concat k$ with $k\in\omega$, $k\neq K$, then $\beta$ is visited only at stages before which $\alpha$ has had exactly $k$ infinite outcomes, and after $t$ this number is $K$. If $\beta\mid\alpha$, then $\beta$ chose $\sigma$ before stage $t$, by Claim~\ref{cl:choices}(i), since $\sigma$ is nonempty; if $\alpha<_L\beta$, then $\beta$ is not visited after $t$ by Claim~\ref{cl:path}(i), and if $\beta<_L\alpha$, a visit to $\beta$ after $t$ would prevent all later visits to $\alpha$, which is visited at infinitely many stages. So $\beta$ is visited at only finitely many stages; it is not on the true path, so $\sigma\notin Q$, and $\sigma$ does not grow after stage $t$. By Claim~\ref{cl:levels}(ii), $n_\sigma(s)=n_\sigma(t+1)$ for $s\geq t+1$. So $n_\sigma=n_\sigma(t+1)$ in the notation of Claim~\ref{cl:levels}(iv).

\emph{Step 2: for every $\sigma\in B_*$, $\chi_\alpha(\sigma)$ is eventually defined, $\mathcal B_e\models S_{n_\sigma}(\chi_\alpha(\sigma))$, and $\psi(\chi_\alpha(\sigma))=(\emp,\sigma)$.} The element $\psi^{-1}((\emp,\sigma))$ satisfies $W_\sigma\wedge S_{n_\sigma}$ in $\mathcal B_e$. At a visit $s\geq s_*$, the level used in~(1) is $n_\sigma(t+1)=n_\sigma$. So if $\chi_\alpha(\sigma)$ is still undefined at a visit $s\geq s_*$ such that $\psi^{-1}((\emp,\sigma))<s$ and $\mathcal B_{e,s}$ already witnesses these facts about $\psi^{-1}((\emp,\sigma))$, then it is defined at $s$. By the definition in~(1), $\mathcal B_e\models W_\sigma(\chi_\alpha(\sigma))$. Let $x=\chi_\alpha(\sigma)$, defined at a visit $u$, and suppose that $\mathcal B_e\not\models S_{n_\sigma}(x)$. At stage $u$ the level used was $n_\sigma(t_u+1)$, where $t_u$ is the last stage before $u$ at which $\alpha$ had an infinite outcome, and $\mathcal B_e\models S_{n_\sigma(t_u+1)}(x)$. If $u>t$, then $t_u=t$ and $n_\sigma(t+1)=n_\sigma$, which is impossible. So $u\leq t$, and $\sigma\in B_\alpha(u)\subseteq B_\alpha(t)$ by Claim~\ref{cl:B}(i). Let $t'$ be the last stage before $t$ at which $\alpha$ had an infinite outcome; $t'>0$, since $\sigma\in B_\alpha(t)\subseteq t'^{<t'}$. Since $\alpha$ had an infinite outcome at $t$, condition~(a) held at $t$, so $\mathcal B_e\models S_{n_\sigma(t'+1)}(x)$, and hence $n_\sigma(t'+1)\neq n_\sigma$. By Claim~\ref{cl:B}(ii), applied at the visit $t$, $\sigma$ does not grow at the stages $u'$ with $t'<u'<t$, and by Step~1 it does not grow after $t$. So, by Claim~\ref{cl:levels}(i) and~(ii), $\sigma$ is chosen, it grows at stage $t$, and $n_\sigma=n_\sigma(t+1)=n_\sigma(t'+1)+1$. Then $x$ satisfies $W_\sigma\wedge S_{n_\sigma-1}\wedge\neg S_{n_\sigma}$ in $\mathcal B_e$. By Claim~\ref{cl:levels}(iv), the only element of $\mathcal S$ satisfying $W_\sigma\wedge S_{n_\sigma-1}$ is $(\emp,\sigma)$, which satisfies $S_{n_\sigma}$. This contradicts the existence of $\psi$. So $\mathcal B_e\models W_\sigma(x)\wedge S_{n_\sigma}(x)$, and $\psi(x)=(\emp,\sigma)$ by Claim~\ref{cl:levels}(iv).

\emph{Step 3: condition~(a) holds at all large visits.} For $\sigma,\sigma\concat j\in B_*$, Step~2 gives $\psi(\chi_\alpha(\sigma))=(\emp,\sigma)$ and $\psi(\chi_\alpha(\sigma\concat j))=(\emp,\sigma\concat j)$, and $P((\emp,\sigma),(\emp,\sigma\concat j))$ holds in $\mathcal S$. So $\mathcal B_e\models P(\chi_\alpha(\sigma),\chi_\alpha(\sigma\concat j))$. The finitely many facts required by~(a) are true in $\mathcal B_e$, so they are computed within $s$ steps for all large $s$.

\emph{Step 4: condition~(b) holds at all large visits.} Let $\sigma\in C_\alpha$ and $x^*=\psi^{-1}((\emp,\sigma))$. Then $\mathcal B_e\models W_\sigma(x^*)$, and for $\sigma\concat j\in D_*\subseteq B_*$ we have $\psi(\chi_\alpha(\sigma\concat j))=(\emp,\sigma\concat j)$ by Step~2, so $\mathcal B_e\models P(x^*,\chi_\alpha(\sigma\concat j))$. So there is a least $y_\sigma$ with $\mathcal B_e\models W_\sigma(y_\sigma)$ and $\mathcal B_e\models P(y_\sigma,\chi_\alpha(\sigma\concat j))$ for all $\sigma\concat j\in D_*$, and every $y'<y_\sigma$ fails one of these facts; since the diagram of $\mathcal B_e$ is total, the failure is computed as the value $0$. These finitely many computations, for all $\sigma\in C_\alpha$, halt within $s$ steps for all large $s$, and then~(b) holds with $x_\alpha(\sigma,s)=y_\sigma$.

By Steps~3 and~4, $\alpha$ has an infinite outcome at some visit after $t$, contrary to the choice of $t$.
\end{proof}

\begin{claim}\label{cl:offQ}
Let $\alpha$ be the strategy for $M_e$ on the true path, and let $\psi$ be an isomorphism from $\mathcal B_e$ onto $\mathcal S$. Then the true outcome of $\alpha$ is infinite, and the following hold.
\begin{enumerate}[label=\textup{(\roman*)}]
\item Every string $\sigma\notin C_\alpha$ belongs to $B_\alpha(s)$ for all large stages $s$ at which $\alpha$ is visited, and $\chi_\alpha(\sigma)$ is defined.
\item $\psi(\chi_\alpha(\sigma))=(\emp,\sigma)$ for every $\sigma\notin Q$.
\end{enumerate}
\end{claim}

\begin{proof}
The true outcome is infinite by Claim~\ref{cl:finite}, so $\alpha$ has infinite outcomes at infinitely many stages. Hence the numbers $k_0$ and $t$ at the visits to $\alpha$ tend to infinity. Let $\sigma\notin C_\alpha$. Then $\sigma\in t^{<t}$ for large $t$, and $\sigma$ is not chosen by any strategy $\beta\subset\alpha$. If $\sigma$ is chosen by some $\beta\supseteq\alpha\concat k$ with $k\in\omega$, then $k_0\neq k$ at all large visits. So $\sigma\in B_\alpha(s)$ for all large visits $s$, by Claim~\ref{cl:B}(i). At the next stage at which $\alpha$ has an infinite outcome, (a) holds, so $\chi_\alpha(\sigma)$ is defined. This proves~(i).

Let $\sigma\notin Q$; then $\sigma\notin C_\alpha$, because the strategies $\beta\subset\alpha$ are on the true path. By~(i) and Claim~\ref{cl:levels}(iv), there is a stage $s$ at which $\alpha$ has an infinite outcome such that $\sigma\in B_\alpha(s)$ and $n_\sigma(t+1)=n_\sigma$ for the last stage $t$ before $s$ at which $\alpha$ had an infinite outcome. Condition~(a) at $s$ and~(1) give $\mathcal B_e\models W_\sigma(\chi_\alpha(\sigma))\wedge S_{n_\sigma}(\chi_\alpha(\sigma))$. Since $(\emp,\sigma)$ is the only element of $\mathcal S$ satisfying $W_\sigma\wedge S_{n_\sigma}$, $\psi(\chi_\alpha(\sigma))=(\emp,\sigma)$.
\end{proof}

\begin{claim}\label{cl:infinf}
Let $\alpha$ be the strategy for $M_e$ on the true path. If its true outcome is $\infty_\infty$, then $\mathcal B_e\not\cong\mathcal S$.
\end{claim}

\begin{proof}
Suppose that $\psi$ is an isomorphism from $\mathcal B_e$ onto $\mathcal S$, and let $t_0<t_1<\dots$ be the stages at which $\alpha$ has an infinite outcome. Fix $\sigma\in C_\alpha$. By condition~(b), $x_\alpha(\sigma,t_k)$ is the least $y$ such that $\mathcal B_e\models W_\sigma(y)$ and $\mathcal B_e\models P(y,\chi_\alpha(\sigma\concat j))$ for all $\sigma\concat j\in D_\alpha(t_k)$: every smaller $y'$ fails one of these facts. Since $D_\alpha(t_k)\subseteq D_\alpha(t_{k+1})$ by Claim~\ref{cl:B}(i), and $\chi_\alpha$ is never changed, $x_\alpha(\sigma,t_{k+1})$ satisfies the conditions for $D_\alpha(t_k)$, and so $x_\alpha(\sigma,t_k)\leq x_\alpha(\sigma,t_{k+1})$.

Every string in $Q$ is chosen by a strategy on the true path, and the strategies on the true path other than $\alpha$ are either $\subset\alpha$ or $\supseteq\alpha\concat\infty_\infty$. So no string in $Q$ belongs to any $D_\alpha(t_k)$. By Claim~\ref{cl:offQ}(ii), $\psi(\chi_\alpha(\sigma\concat j))=(\emp,\sigma\concat j)$ for every $\sigma\concat j\in D_\alpha(t_k)$. Since $P((\emp,\sigma),(\emp,\sigma\concat j))$ holds in $\mathcal S$, the element $x^*=\psi^{-1}((\emp,\sigma))$ satisfies the conditions for every $D_\alpha(t_k)$, and so $x_\alpha(\sigma,t_k)\leq x^*$ for every $k$. A nondecreasing bounded sequence is eventually constant. As $C_\alpha$ is finite, for all large $k$ we have $x_\alpha(\sigma,t_{k+1})=x_\alpha(\sigma,t_k)$ for every $\sigma\in C_\alpha$, and $\alpha$ takes an outcome $\infty_{k_1}$ with $k_1\in\omega$ at $t_{k+1}$. So $\alpha$ has the outcome $\infty_\infty$ at only finitely many stages, contrary to the assumption.
\end{proof}

\begin{claim}\label{cl:iso}
If $\mathcal B_e\cong\mathcal S$, then there is a computable isomorphism from $\mathcal S$ onto $\mathcal B_e$. So~\ref{S1} holds.
\end{claim}

\begin{proof}
This follows~\cite[Claim~2.9]{turetsky}. Let $\psi$ be an isomorphism from $\mathcal B_e$ onto $\mathcal S$, and let $\alpha$ be the strategy for $M_e$ on the true path. By Claims~\ref{cl:finite} and~\ref{cl:infinf}, its true outcome is $\infty_K$ for some $K\in\omega$. Let $t_0<t_1<\dots$ be the stages at which $\alpha$ has an infinite outcome. Only finitely many of them have the outcome $\infty_\infty$, so for every $\sigma\in C_\alpha$ the value $x_\sigma=x_\alpha(\sigma,t_k)$ is the same for all large $k$. Let $D_*=\bigcup_kD_\alpha(t_k)$. By Claim~\ref{cl:offQ}(i), $\chi_\alpha(\sigma)$ is defined for every $\sigma\notin C_\alpha$, so $\chi_\alpha$ restricted to the complement of $C_\alpha$ is computable: we run the construction until the value is defined.

We extend $\chi_\alpha$ to $C_\alpha$, non-uniformly. The set $C_\alpha$ is finite, and it is closed under prefixes: if a strategy $\beta\subset\alpha$ for $N_{\pi\concat j}$ chooses $\zeta\concat m$, then $\zeta$ is chosen by the strategy for $N_\pi$ below $\beta$, which is also $\subset\alpha$. We define $\chi_\alpha(\sigma)$ for $\sigma\in C_\alpha$ in order of decreasing length, so that $\chi_\alpha(\sigma\concat j)$ is defined for every $j$ when $\chi_\alpha(\sigma)$ is defined. By~(b), $\mathcal B_e\models W_\sigma(x_\sigma)$, and $\mathcal B_e\models P(x_\sigma,\chi_\alpha(\sigma\concat j))$ for every $\sigma\concat j\in D_*$. Only finitely many $\sigma\concat j$ are not in $D_*$: such a string either lies in $C_\alpha$ or is chosen by a strategy $\beta\supseteq\alpha\concat\infty_\infty$ (by Claim~\ref{cl:offQ}(i) and the definition of $D_\alpha$), and only finitely many strategies extending $\alpha\concat\infty_\infty$ are ever visited, since $\alpha\concat\infty_\infty$ is visited at only finitely many stages. So the set $J=\{j:\mathcal B_e\models\neg P(x_\sigma,\chi_\alpha(\sigma\concat j))\}$ is finite. Let $\psi(x_\sigma)=(F,\sigma)$, and let $\chi_\alpha(\sigma)=\psi^{-1}((F\mathbin{\triangle} J,\sigma))$.

Now $\chi_\alpha$ is a total computable function, and $\mathcal B_e\models W_\sigma(\chi_\alpha(\sigma))$ for every $\sigma$. Let $H_\sigma$ be the finite set with $\psi(\chi_\alpha(\sigma))=(H_\sigma,\sigma)$. We show that $\mathcal B_e\models P(\chi_\alpha(\sigma),\chi_\alpha(\sigma\concat j))$ for all $\sigma$ and $j$. If $\sigma\notin C_\alpha$, then $\sigma\concat j\notin C_\alpha$; both strings belong to $B_\alpha(t_k)$ for large $k$, by Claim~\ref{cl:offQ}(i), and~(a) at $t_k$ gives the claim. Let $\sigma\in C_\alpha$, so that $\psi(x_\sigma)=(H_\sigma\mathbin{\triangle} J,\sigma)$. If $j\notin J$, then $P(\psi(x_\sigma),(H_{\sigma\concat j},\sigma\concat j))$ holds in $\mathcal S$, and since $j\in H_\sigma\mathbin{\triangle} J$ if and only if $j\in H_\sigma$, so does $P((H_\sigma,\sigma),(H_{\sigma\concat j},\sigma\concat j))$. If $j\in J$, then $P(\psi(x_\sigma),(H_{\sigma\concat j},\sigma\concat j))$ fails, and since $j\in H_\sigma\mathbin{\triangle} J$ if and only if $j\notin H_\sigma$, $P((H_\sigma,\sigma),(H_{\sigma\concat j},\sigma\concat j))$ holds. Applying $\psi^{-1}$ gives the claim in both cases.

Hence $j\in H_\sigma$ if and only if $|H_{\sigma\concat j}|$ is odd, for all $\sigma$ and $j$. If $\sigma\notin Q$, then $\sigma\notin C_\alpha$ and $H_\sigma=\emp$ by Claim~\ref{cl:offQ}(ii). Let $\theta$ be the automorphism of $\mathcal S$ given by Claim~\ref{cl:aut}(iii) for these sets $H_\sigma$.

We define $g\colon\mathcal S\to\mathcal B_e$. Let $g((\emp,\sigma))=\chi_\alpha(\sigma)$. For $F\neq\emp$, let $j=\max F$ and let $g((F,\sigma))$ be the element $w$ with $\mathcal B_e\models E_j(g((F\setminus\{j\},\sigma)),w)$. For $y\in\mathrm{Aux}$ with $V_n(y)$, let $g(y)$ be the element $y'$ with $\mathcal B_e\models\mathrm{Aux}(y')\wedge V_n(y')\wedge f(y')=g(f(y))$. We show that $\psi\circ g=\theta$, which shows at the same time that the elements $w$ and $y'$ exist and are unique. On main points we use induction on $|F|$: $\psi(g((\emp,\sigma)))=(H_\sigma,\sigma)$, and if $\psi(g((G,\sigma)))=(G\mathbin{\triangle} H_\sigma,\sigma)$ with $G=F\setminus\{j\}$, then $\psi(w)$ must be the only element in the relation $E_j$ with $(G\mathbin{\triangle} H_\sigma,\sigma)$, namely $(F\mathbin{\triangle} H_\sigma,\sigma)$. For $y\in\mathrm{Aux}$ with $V_n(y)$ and $f(y)=x$, $\psi(y')$ must be the element of $\mathrm{Aux}$ satisfying $V_n$ with $f$-value $\psi(g(x))=\theta(x)$, which is $\theta(y)$; it exists and is unique by~\ref{S2} and Claim~\ref{cl:aut}(iii). So $g=\psi^{-1}\circ\theta$ is an isomorphism from $\mathcal S$ onto $\mathcal B_e$. It is computable, since $\chi_\alpha$, $\mathcal S$ and $\mathcal B_e$ are computable and the searches terminate. Every computable copy of $\mathcal S$ is some $\mathcal B_e$, so~\ref{S1} holds.
\end{proof}

Property~\ref{S2} holds by the construction, \ref{S3} and~\ref{S5} by Claim~\ref{cl:aut}, \ref{S4} by Claim~\ref{cl:choices}, \ref{S6} by Claim~\ref{cl:parity}, and~\ref{S1} by Claim~\ref{cl:iso}.

\subsection{An eagerly generic tree embedding}\label{sec:embedding}

The following lemma is a relative form of the tree embedding that Harrington used for McLaughlin's conjecture, as presented by Gerdes~\cite[Section~3]{gerdes}. Property~(c) is the eager genericity of~\cite[Definition~3.2]{gerdes} for $\Sigma^0_1(C)$ properties. Property~(d) and the collision rule of Step~4 below that gives it follow Gerdes~\cite[Section~4.2]{gerdes}: there, for an ordinal $\beta$, a tree is \emph{uniquely $\beta$ small} if any two of its paths whose values at a coordinate are both bounded by a fixed fast-growing function associated with $\beta$ agree up to and including that coordinate~\cite[Definition~4.3]{gerdes}; such trees are obtained by cutting the node of larger code when two nodes collide below an approximation to that function (proof of~\cite[Lemma~4.7]{gerdes}); and a function that majorizes two distinct paths of such a tree computes the corresponding jump (proof of~\cite[Lemma~4.6]{gerdes}). We give a self-contained version over an arbitrary oracle $C$, with the settling-time function of $C'$ and the bookkeeping that Lemmas~\ref{lem:di-jumps}--\ref{lem:rows} need.

\begin{lemma}\label{lem:adjacent}
Let $C\subseteq\omega$ and let $R\subseteq\omega^{<\omega}$ be a $C'$-computable tree with $\emp\in R$. There are a $C$-computable tree $T$ and a $C'$-computable map $\theta\colon R\to T$ with the following properties.
\begin{enumerate}[label=\textup{(\alph*)}]
\item $\theta(\emp)=\emp$; $\sigma\subset\tau$ implies $\theta(\sigma)\subset\theta(\tau)$; and $\sigma\mid\tau$ implies $\theta(\sigma)\mid\theta(\tau)$.
\item The map $\Theta\colon[R]\to[T]$, $\Theta(f)=\bigcup_n\theta(f\pref n)$, is a bijection. Uniformly, $\Theta(f)\leq_T f\oplus C'$ and $\Theta^{-1}(p)\leq_T p\oplus C'$; in particular $\Theta$ is a homeomorphism.
\item For every $p\in[T]$ and every set $W\subseteq\omega^{<\omega}$ that is c.e.\ in $C$ there is an $n$ such that either $p\pref n$ meets $W$, or no $\rho\in T$ with $\rho\supseteq p\pref n$ meets $W$.
\item For distinct $p,q\in[T]$, $C'\leq_T C\oplus p\oplus q$.
\end{enumerate}
\end{lemma}

\subsubsection{Notation}

Let $\mu(x)$ be the largest number $t$ such that, for some $e\leq x$, the computation $\Phi^C_e(e)$ halts at step $t$; let $\mu(x)=0$ if no such $e$ exists. Let $\mu_s(x)$ be defined in the same way, counting only halting steps $t\leq s$. Then $\mu_s(x)\leq\mu_{s+1}(x)$, $\mu_s(x)$ is computable from $C$ uniformly in $s$ and $x$, and $\mu(x)=\lim_s\mu_s(x)$. If $g(x)\geq\mu(x)$ for all $x\geq x_0$, then $C'\leq_T C\oplus g$: for $e\geq x_0$, $\Phi^C_e(e)$ halts if and only if it halts within $g(e)$ steps.

Since $R$ is $C'$-computable, the Limit Lemma gives a $C$-computable sequence $(R_s)_{s\in\omega}$ of sets of strings with $R(\sigma)=\lim_s R_s(\sigma)$ for all $\sigma$. Fix a computable bijection $\code\colon\omega^{<\omega}\to\omega$ with $\code(\sigma)<\code(\tau)$ whenever $\sigma\subset\tau$. Let $\widehat R_s$ be the set of strings $\sigma$ with $\code(\sigma)\leq s$ and $\sigma\pref k\in R_s$ for every $k\leq|\sigma|$. For each $e$ let $\mathcal W_e$ be the set of strings whose codes lie in $W^C_e$, with the $C$-computable enumeration $(\mathcal W_{e,s})_{s\in\omega}$. Every set of strings that is c.e.\ in $C$ is $\mathcal W_e$ for some $e$.

We call the strings that are candidates for membership in $R$ \emph{nodes}; the strings $\theta(\sigma)$ assigned to them are their \emph{images}. At the end of each stage $s$ the construction has a finite set $A_s$ of \emph{active} nodes, closed under prefixes and containing $\emp$, an image $\theta_s(\sigma)$ for each $\sigma\in A_s$, and the finite tree $T[s]\subseteq\omega^{<\omega}$ of all images used so far. We write $\sigma^-$ for the parent of $\sigma\neq\emp$. An active node $\sigma\neq\emp$ \emph{covers} $x$ at stage $s$ if $|\theta_s(\sigma^-)|\leq x<|\theta_s(\sigma)|$, that is, if $\theta_s(\sigma)$ is the first image along $\sigma$ that is defined at coordinate $x$.

\subsubsection{Informal description}

We want to copy $R$, which is only $C'$-computable, into a $C$-computable tree $T$. Each node $\sigma$ in the current approximation to $R$ receives an image $\theta(\sigma)$, extending the image of its parent by one new digit. A node that leaves the approximation loses its image, and its descendants lose theirs; it may later return and receive a new image with a new digit. Each new digit is larger than the stage at which it is used, so a string enters $T$ before the stage named by its last digit, and $T$ is $C$-computable. The images of abandoned assignments stay in $T$. An abandoned assignment never becomes current again, although its image may later become part of the image of an ancestor through an eager extension, described below; only new assignments add strings to $T$.

The first aim is that these dead ends create no paths through $T$ that do not come from $R$. Because digits are never reused, once the image of $\tau$ has settled, an infinite path through $\theta(\tau)$ must continue with the digit of one particular assignment of one child of $\tau$. Each stage adds only finitely many strings, so if that assignment is ever abandoned, only finitely many strings follow its digit. Hence the assignment is permanent, the child belongs to $R$, and the path runs through its final image. By induction every path through $T$ is the image of a path through $R$.

The second aim is eager genericity: each path $p$ through $T$ should decide each set $\mathcal W_e$ of strings, c.e.\ in $C$, by a finite initial segment of $p$. Either $p$ meets $\mathcal W_e$, or some prefix of $p$ has no extension in $T$ meeting $\mathcal W_e$. The node $\sigma$ of length $e+1$ is responsible for $\mathcal W_e$. Whenever $\theta(\sigma)$ does not meet $\mathcal W_e$ but some string already in $T$ extends $\theta(\sigma)$ and meets $\mathcal W_e$, we move $\theta(\sigma)$ to that string and discard the images of the descendants of $\sigma$. This \emph{eager extension} happens at most once for each assignment, since afterwards the image meets $\mathcal W_e$. In the limit, if some string of $T$ above the final image of $\sigma$ met $\mathcal W_e$, the image would have moved. The descendants are discarded because their images need not extend the new image; their new images will.

The third aim is that two distinct paths $p,q$ together with $C$ compute $C'$. It suffices that from the first coordinate $x_0$ where they differ on, $\max(p(x),q(x))\geq\mu(x)$. For each $x\geq x_0$ the paths pass through the images of different nodes covering $x$. So we impose the \emph{collision rule}: if two nodes covering $x$ have different images through coordinate $x$ and both images have value at most $\mu_s(x)$ at $x$, the node with the larger code is discarded together with its descendants. In the limit, two permanent nodes covering $x$ with different images cannot both have value at most $\mu(x)$ at $x$.

Apart from finitely many changes of the approximation to $R$ and finitely many eager extensions of its ancestors, the collision rule is the only way a node of $R$ can be discarded, so we must check that it stops discarding it. A node is discarded only in favour of a node of smaller code. Suppose the nodes of smaller code than $\sigma$ have settled, with images of length less than $L$, and the stage exceeds $\mu(x)$ for every $x<L$. A new assignment of $\sigma$ then has a digit larger than the stage, and the later entries of its image are larger still. So at every coordinate where it could collide with a node of smaller code, its value exceeds the modulus, and it is never discarded again. The injury is therefore finite, in the order of codes. Eager extensions only add a single move to each assignment.

\subsubsection{Construction}

At stage $0$ let $A_0=\{\emp\}$, $\theta_0(\emp)=\emp$ and $T[0]=\{\emp\}$. At stage $s\geq1$ start with $A=A_{s-1}$, $\theta=\theta_{s-1}$ and the tree $T[s-1]$, and carry out the following steps.

\begin{enumerate}[label=\textbf{Step \arabic*.},leftmargin=*,align=left]
\item \emph{(Approximation.)} Remove from $A$ every $\sigma\neq\emp$ with $\sigma\notin \widehat R_s$, together with all its descendants.
\item \emph{(Assignment.)} For each $\sigma=\tau\concat i\in\widehat R_s$, in increasing order of $\code(\sigma)$: if $\sigma\notin A$ and $\tau\in A$, let $b$ be the least number greater than $s$, greater than $i$, greater than the last entry of $\theta(\tau)$ if $\theta(\tau)\neq\emp$, and greater than every digit used in this step earlier in the construction, including the digits of the assignments made earlier in the current stage. Add $\sigma$ to $A$, set $\theta(\sigma)=\theta(\tau)\concat b$, and add this string to the tree. We say that $\sigma$ receives a new \emph{assignment} with \emph{digit} $b$.
\item \emph{(Eager extension.)} For each $\sigma\in A\setminus\{\emp\}$ that is still in $A$ when its turn comes, in increasing order of $\code(\sigma)$: let $e=|\sigma|-1$. If $\theta(\sigma)$ does not meet $\mathcal W_{e,s}$ and some $\rho$ in the tree with $\theta(\sigma)\subset\rho$ belongs to $\mathcal W_{e,s}$, take the least such $\rho$ in order of code, remove from $A$ all proper descendants of $\sigma$, and set $\theta(\sigma)=\rho$.
\item \emph{(Collisions.)} As long as there are $x$ and two nodes $\sigma,\sigma'$ covering $x$ with
\[
\theta(\sigma)\pref(x+1)\neq\theta(\sigma')\pref(x+1),\qquad \theta(\sigma)(x)\leq\mu_s(x),\qquad \theta(\sigma')(x)\leq\mu_s(x),
\]
choose the least such $x$, and among the pairs for this $x$ the one whose larger code is least; remove from $A$ the member of the pair with the larger code, together with its descendants.
\end{enumerate}
Let $A_s$, $\theta_s$ and $T[s]$ be the values at the end of stage $s$, and let $T=\bigcup_s T[s]$. The loop in Step~4 ends because each round removes a node from the finite set $A$.

\subsubsection{Verification}

\begin{lemma}\label{lem:adj-book}
The following hold at the end of every stage $s$. They also hold after every single action of the construction (a removal in Step~1 or~4, an assignment in Step~2, an eager extension of a node $\sigma$ in Step~3, which removes the proper descendants of $\sigma$ and changes $\theta(\sigma)$ in one action), for the current values of $A$, $\theta$ and the tree; we state them for $A_s$, $\theta_s$ and $T[s]$.
\begin{enumerate}[label=\textup{(\roman*)}]
\item $A_s$ is closed under prefixes and contains $\emp$. For $\tau\concat i\in A_s$ we have $\theta_s(\tau)\subset\theta_s(\tau\concat i)$, and the entry of $\theta_s(\tau\concat i)$ at position $|\theta_s(\tau)|$ is the digit of the current assignment of $\tau\concat i$. Consequently $\theta_s$ preserves $\subset$ and incomparability on $A_s$.
\item $T[s]$ is closed under prefixes and contains $\theta_s(\sigma)$ for every $\sigma\in A_s$; every nonempty string in $T[s]$ has strictly increasing entries.
\item A nonempty string enters the tree only in Step~2, as $\theta(\tau)\concat b$, at a stage $s<b$. Hence a nonempty $\rho$ belongs to $T$ if and only if $\rho\in T[m]$, where $m$ is the last entry of $\rho$, and $T$ is $C$-computable.
\item Different assignments have different digits. If $\sigma\in A_s\setminus\{\emp\}$ has current digit $b$, then the entries of $\theta_s(\sigma)$ after position $|\theta_s(\sigma^-)|$ are greater than $b$.
\end{enumerate}
\end{lemma}
\begin{proof}
All four statements hold at stage $0$ and are preserved by each single action. Steps~1 and~4 remove a node together with its descendants. Step~2 adds $\tau\concat i$ only when $\tau$ is active and gives it a digit larger than every earlier digit and larger than the last entry of $\theta(\tau)$. Step~3 replaces $\theta(\sigma)$ by a string $\rho$ of the tree that extends it, and removes the proper descendants of $\sigma$; the image of the parent of $\sigma$ is unchanged, and $\rho$ has increasing entries by~(ii), so the entry at position $|\theta(\sigma^-)|$ is still the digit of $\sigma$ and the later entries exceed it. While $\sigma$ is active its parent's image does not change, since a change of the parent's image in Step~3 removes $\sigma$. Distinct children of one node carry different digits at the same position, so their images are incomparable, and incomparability of the images of arbitrary incomparable nodes follows by considering their longest common prefix. In particular, two distinct nodes $\sigma,\sigma'$ covering $x$ are incomparable, and their images differ at position $|\theta(\tau)|\leq x$, where $\tau$ is their longest common prefix; so the first condition in Step~4 always holds. For~(iii), Steps~1, 3 and~4 add nothing to the tree, and Step~2 at stage $s$ adds a string whose last entry, its largest entry, exceeds $s$. Since the tree only grows, $\rho\in T$ if and only if $\rho$ entered by stage $m-1$.
\end{proof}

\begin{lemma}\label{lem:adj-stable}
For every node $\sigma$ there is a stage $s_\sigma$ such that either $\sigma\notin A_s$ for all $s\geq s_\sigma$, or $\sigma\in A_s$ and $\theta_s(\sigma)=\theta_{s_\sigma}(\sigma)$ for all $s\geq s_\sigma$. The second alternative holds if and only if $\sigma\in R$.
\end{lemma}
\begin{proof}
By induction on $\code(\sigma)$. The node $\emp$ is always active with image $\emp$. If $\sigma\notin R$, then there is a stage $t$ with $\sigma\notin \widehat R_s$ for all $s\geq t$, so from Step~1 of stage $t$ on it is not active at any point of the construction, not only at the ends of stages: Step~1 removes it if it is active, and Step~2 never reassigns it.

We also note: if $\tau$ is active with the same image $\rho$ at the end of every stage $s\geq s'$, then it is active with image $\rho$ at every point of every stage $s>s'$. Indeed, this is so at the start of stage $s$. A removal of $\tau$ during stage $s$ would leave $\tau$ inactive at the end of the stage: nothing is assigned after Step~2, and after a removal in Step~1 we have $\tau\notin \widehat R_s$, since a node with an ancestor outside $\widehat R_s$ is itself outside $\widehat R_s$, so it is not reassigned in Step~2. A change of the image of $\tau$ in Step~3 would make it strictly longer than $\rho$ at the end of the stage, unless $\tau$ was removed in Step~4. Each case contradicts the hypothesis.

Let $\sigma\in R$ with $\sigma\neq\emp$, and let $\tau=\sigma^-$. By the induction hypothesis and the two remarks above there is a stage $s_0$ after which every node of smaller code than $\sigma$ is either inactive at every point of the construction, or active with a fixed image at every point; in particular $\tau$ is active with a fixed image. Let $L$ be larger than the length of each of these fixed images. Enlarging $s_0$, we may assume that $\sigma\in \widehat R_s$ for every $s\geq s_0$ and that $s_0>\mu(x)$ for every $x<L$.

We claim that an assignment of $\sigma$ made at a stage $s>s_0$ is never removed. It is not removed in Step~1, because $\sigma$ and its prefixes belong to $\widehat R_t$ for every $t\geq s_0$. It is not removed as a descendant of an ancestor in Steps~1, 3 or~4, because the ancestors have smaller codes and are active with fixed images, and a removal or an eager extension of an ancestor would contradict this. In Step~4, $\sigma$ itself could be removed only in a collision at some $x$ with a node $\sigma'$ of smaller code covering $x$. Then $\sigma'$ is active after $s_0$, so $x<|\theta(\sigma')|<L$; and since $\sigma$ covers $x$, Lemma~\ref{lem:adj-book}(iv) gives $\theta(\sigma)(x)\geq b>s>s_0>\mu(x)\geq\mu_{s'}(x)$ at the stage $s'$ of the collision, where $b$ is the digit of the assignment. So the collision condition fails. This proves the claim.

If $\sigma$ is not active at the end of stage $s_0$, or its assignment current at that point is removed later, then $\sigma$ receives a new assignment in Step~2 of the next stage, and that assignment is permanent. Within a permanent assignment the image changes at most once, in Step~3: after an eager extension at stage $s$ the image meets $\mathcal W_{e,s}$, and so it meets $\mathcal W_{e,s'}$ at every later stage $s'$.
\end{proof}

For $\sigma\in R$ let $\theta(\sigma)=\lim_s\theta_s(\sigma)$.

\begin{lemma}\label{lem:adj-paths}
$\theta$ satisfies Lemma~\ref{lem:adjacent}\textup{(a)} and is $C'$-computable, and $\Theta$ satisfies Lemma~\ref{lem:adjacent}\textup{(b)}.
\end{lemma}
\begin{proof}
For $\sigma,\tau\in R$, property~(a) holds at every stage after $s_\sigma$ and $s_\tau$, by Lemma~\ref{lem:adj-book}(i). To compute $\theta(\sigma)$ from $C'$: decide whether $\sigma\in R$, then search for a stage $s$ with $\sigma\in A_s$ such that no stage $t>s$ has $\sigma\notin A_t$ or $\theta_t(\sigma)\neq\theta_s(\sigma)$. The latter is a $\Pi^0_1(C)$ condition, decided by $C'$, and the search ends by Lemma~\ref{lem:adj-stable}.

By~(a) the images $\theta(f\pref n)$ strictly increase and lie in $T$, so $\Theta(f)\in[T]$, and $\Theta$ is injective. Clearly $\Theta(f)\leq_T f\oplus C'$.

To show that $\Theta$ is onto, let $p\in[T]$. Suppose that $\tau\in R$ and $\theta(\tau)\subset p$; we find $i$ with $\tau\concat i\in R$ and $\theta(\tau\concat i)\subset p$. Let $s_1$ be a stage after which $\tau$ and all its prefixes are active with fixed images, let $k=|\theta(\tau)|$, and let $b=p(k)$. Only finitely many strings belong to $T[s_1]$. Each prefix $p\pref m$ with $m>k$ that is not in $T[s_1]$ entered the tree at some stage $s>s_1$, in Step~2, as the image $\theta(\sigma)$ of a node $\sigma$ receiving a new assignment at that moment (Lemma~\ref{lem:adj-book}(iii)). At that moment, the current image of $\tau$ is $\theta(\tau)$, by the second remark in the proof of Lemma~\ref{lem:adj-stable}, and Lemma~\ref{lem:adj-book} applies. Since $\theta(\sigma)=p\pref m\supset\theta(\tau)$, and $\sigma\neq\tau$ because $\tau$ stays active and so receives no new assignment, $\sigma$ is a proper descendant of $\tau$ by Lemma~\ref{lem:adj-book}(i); let $\tau\concat i\subseteq\sigma$. By Lemma~\ref{lem:adj-book}(i), the assignment of $\tau\concat i$ that is current at that moment has digit $b$, and by Lemma~\ref{lem:adj-book}(iv) digits determine assignments. So one assignment of one child $\tau\concat i$ is current at the moment each such prefix of $p$ enters the tree. These moments occur at unboundedly many stages, since only finitely many strings enter at each stage, and an assignment that has been removed never becomes current again. Hence this assignment is permanent, $\tau\concat i\in R$ by Lemma~\ref{lem:adj-stable}, and $\theta(\tau\concat i)\supseteq\theta(\tau)\concat b$. After the stage at which $\theta(\tau\concat i)$ reaches its final value, every string extending $\theta(\tau)\concat b$ that enters the tree is, when it enters, the image of a newly assigned proper descendant of $\tau\concat i$, by the same argument and because $\tau\concat i$ is not reassigned and keeps its final image at every point; so it extends $\theta(\tau\concat i)$. Infinitely many prefixes of $p$ enter the tree after that stage, so $\theta(\tau\concat i)\subset p$.

Starting from $\tau=\emp$ and iterating, we obtain $f\in[R]$ with $\Theta(f)=p$. The child $\tau\concat i$ found at each step is unique, since the final images of distinct children are incomparable. Given $p$ and $C'$, we can find it by searching for $i$ with $\tau\concat i\in R$ and $\theta(\tau\concat i)\subset p$; so $\Theta^{-1}(p)\leq_T p\oplus C'$. Both $\Theta$ and $\Theta^{-1}$ are computed by Turing functionals with the fixed oracle $C'$, so they are continuous.
\end{proof}

\begin{lemma}\label{lem:adj-eager}
$T$ satisfies Lemma~\ref{lem:adjacent}\textup{(c)}.
\end{lemma}
\begin{proof}
Let $p\in[T]$, $f=\Theta^{-1}(p)$, let $W=\mathcal W_e$, and let $\sigma=f\pref(e+1)$. Suppose that $\theta(\sigma)$ does not meet $\mathcal W_e$ and some $\rho\in T$ with $\rho\supseteq\theta(\sigma)$ meets $\mathcal W_e$. Since $T$ is closed under prefixes, some $\rho'\in T\cap \mathcal W_e$ satisfies $\theta(\sigma)\subset\rho'$. Choose a stage $s>s_\sigma$ with $\rho'\in T[s-1]\cap \mathcal W_{e,s}$. At Step~3 of stage $s$, $\sigma$ is active with image $\theta(\sigma)$, which does not meet $\mathcal W_{e,s}$, and $\rho'$ qualifies, so the image of $\sigma$ changes. This contradicts $s>s_\sigma$. So~(c) holds with $n=|\theta(\sigma)|$.
\end{proof}

\begin{lemma}\label{lem:adj-two}
$T$ satisfies Lemma~\ref{lem:adjacent}\textup{(d)}.
\end{lemma}
\begin{proof}
Let $p\neq q$ be paths through $T$, $f=\Theta^{-1}(p)$ and $g=\Theta^{-1}(q)$, and let $x_0$ be least with $p(x_0)\neq q(x_0)$. For $x\geq x_0$ let $\sigma_x\subseteq f$ be the node with $|\theta(\sigma_x^-)|\leq x<|\theta(\sigma_x)|$, and define $\sigma'_x\subseteq g$ in the same way. These nodes exist because the lengths of the images along a path strictly increase from $0$. From some stage on both are active with their final images, and both cover $x$, with $\theta(\sigma_x)\pref(x+1)=p\pref(x+1)\neq q\pref(x+1)=\theta(\sigma'_x)\pref(x+1)$. If $p(x)\leq\mu(x)$ and $q(x)\leq\mu(x)$, then at every sufficiently late stage $s$, with $\mu_s(x)=\mu(x)$, Step~4 would remove one of them. Hence $\max(p(x),q(x))>\mu(x)$ for all $x\geq x_0$, and $C'\leq_T C\oplus p\oplus q$ by the remark on $\mu$.
\end{proof}

Lemmas~\ref{lem:adj-book}--\ref{lem:adj-two} prove Lemma~\ref{lem:adjacent}.

\begin{lemma}\label{lem:jumpid}
Let $T$ be a tree given by Lemma~\ref{lem:adjacent} for a set $C$, and let $w\in[T]$. Then $(C\oplus w)'\equiv_T C'\oplus w$.
\end{lemma}
\begin{proof}
Clearly $C'\oplus w\leq_T(C\oplus w)'$. Conversely, fix $e$ and let $W$ be the set of strings $\rho$ such that $\Phi_e^{C\oplus\rho}(e)$ converges with use on the second component bounded by $|\rho|$; it is c.e.\ in $C$. If $\Phi_e^{C\oplus w}(e)$ converges then $w$ meets $W$, and if $w$ meets $W$ it converges. By Lemma~\ref{lem:adjacent}(c), some prefix $w\pref n$ either meets $W$ or has no extension in $T$ meeting $W$. Given $n$, each alternative is $\Sigma^0_1(C)$ or $\Pi^0_1(C)$ respectively, since $T$ is $C$-computable, and so is decided by $C'$. Searching for the least $n$ for which one alternative holds decides whether $\Phi_e^{C\oplus w}(e)$ converges, uniformly in $e$.
\end{proof}

We now define the degrees $\mathbf d_i$ of Theorem~\ref{thm:ns}. Let $B=\emptyset''$ and $D=B''=\emptyset^{(4)}$. Apply Lemma~\ref{lem:adjacent} with $C=B'$ and $R=\omega^{<\omega}$; this gives a $B'$-computable tree $T_1$ and a $D$-computable map $\theta_2\colon\omega^{<\omega}\to T_1$. Apply it again with $C=B$ and $R=T_1$, which is $B'$-computable; this gives a $B$-computable tree $T_0$ and a $B'$-computable map $\theta_1\colon T_1\to T_0$. Let $\Theta_2$ and $\Theta_1$ be the induced maps on paths. For a computable $p\in\omega^\omega$ put
\[
v_p=\Theta_2(p)\in[T_1],\qquad z_p=\Theta_1(v_p)\in[T_0],\qquad Y_p=B\oplus z_p .
\]
For $i\in\omega$ let $p_i=\langle i\rangle\concat 0^\omega$, write $v_i,z_i,Y_i$ for $v_{p_i},z_{p_i},Y_{p_i}$, and let $\mathbf d_i=\dT(Y_i)$.

\begin{lemma}\label{lem:di-jumps}
Let $p,p_*$ be distinct computable functions.
\begin{enumerate}[label=\textup{(\roman*)}]
\item $z_p\leq_T D$ and $B'\oplus z_p\equiv_T B'\oplus v_p$.
\item $Y_p'\equiv_T B'\oplus z_p$ and $Y_p''\equiv_T D$. Hence $Y_p<_T D$.
\item $Y_p$ and $B'$ are Turing incomparable. Hence $B<_T Y_p$.
\item $Y_p\oplus Y_{p_*}\equiv_T D$.
\item For distinct $g,h\in[T_0]$, $D\leq_T B\oplus g\oplus h$.
\end{enumerate}
\end{lemma}
\begin{proof}
(i) $\Theta_2$ and $\Theta_1$ are computable from $D$ and $B'$ respectively, on computable inputs, so $z_p\leq_T D$. By Lemma~\ref{lem:adjacent}(b) for $\Theta_1$, $z_p\leq_T v_p\oplus B'$ and $v_p\leq_T z_p\oplus B'$.

(ii) By Lemma~\ref{lem:jumpid} for $T_0$ and $C=B$, $Y_p'\equiv_T B'\oplus z_p$. By~(i) and Lemma~\ref{lem:jumpid} for $T_1$ and $C=B'$, $Y_p''\equiv_T(B'\oplus v_p)'\equiv_T D\oplus v_p\equiv_T D$, since $v_p\leq_T D$. Then $Y_p<_T Y_p'\leq_T D$.

(iii) If $B'\leq_T Y_p$, then $Y_p'\equiv_T B'\oplus z_p\leq_T Y_p$, which is impossible. Suppose $Y_p\leq_T B'$. Then $z_p\leq_T B'$, and $v_p\leq_T B'$ by~(i). The set of strings incompatible with $v_p$ is then computable from $B'$, and $v_p$ does not meet it. By Lemma~\ref{lem:adjacent}(c) for $T_1$ and $C=B'$, some prefix $v_p\pref n$ has no extension in $T_1$ incompatible with $v_p$. But $\Theta_2$ is a homeomorphism from $\omega^\omega$ onto $[T_1]$, so $[T_1]$ has no isolated points, and some path through $T_1$ other than $v_p$ extends $v_p\pref n$. This is a contradiction. Finally $B\leq_T Y_p$, and $Y_p\equiv_T B$ would give $Y_p\leq_T B'$; so $B<_T Y_p$.

(v) By Lemma~\ref{lem:adjacent}(d) for $T_0$ and $C=B$, $B'\leq_T B\oplus g\oplus h$. By Lemma~\ref{lem:adjacent}(b) for $\Theta_1$, $g=\Theta_1(v)$ and $h=\Theta_1(w)$ for distinct $v,w\in[T_1]$, with $v\leq_T g\oplus B'$ and $w\leq_T h\oplus B'$. By Lemma~\ref{lem:adjacent}(d) for $T_1$ and $C=B'$, $D=B''\leq_T B'\oplus v\oplus w$. Hence $D\leq_T B\oplus g\oplus h$.

(iv) $z_p\neq z_{p_*}$ because $\Theta_2$ and $\Theta_1$ are injective. By~(v), $D\leq_T B\oplus z_p\oplus z_{p_*}\leq_T Y_p\oplus Y_{p_*}$, and the converse holds by~(i).
\end{proof}

Lemma~\ref{lem:di-jumps} gives properties~(i) and~(ii) of Theorem~\ref{thm:ns}: $\z''<\mathbf d_i<\z^{(4)}$, $\mathbf d_i\mid\z'''$, and $\mathbf d_i\vee\mathbf d_j=\z^{(4)}$ for $i\neq j$. If $\mathbf d_i\leq\mathbf d_j$ for some $i\neq j$, then $\mathbf d_i\vee\mathbf d_j=\mathbf d_j<\z^{(4)}$; so the $\mathbf d_i$ are pairwise incomparable.

\begin{lemma}\label{lem:nontree}
For no $i$ and no $B$-computable tree $U\subseteq\omega^{<\omega}$ is $\pj{U}=\uparrow\mathbf d_i$. In particular $\mathbf d_i$ is not treeable.
\end{lemma}
\begin{proof}
Suppose $\pj{U}=\uparrow\mathbf d_i$ for a $B$-computable tree $U$. Then some functional $\Psi$ satisfies $\Psi^{Y_i}\in[U]$. For $k\in\omega$ let $\mathcal V_k$ be the set of strings $\rho$ such that $\Psi^{B\oplus\rho}$ converges on all inputs below $k$, with use on the second component bounded by $|\rho|$, and its outputs form a string in $U$. Each $\mathcal V_k$ is c.e.\ in $B$, uniformly in $k$, and $z_i$ meets every $\mathcal V_k$.

Let $\mathcal V$ be the set of strings $\sigma\in T_1$ such that for some $k$ no extension of $\theta_1(\sigma)$ in $T_0$ meets $\mathcal V_k$. For fixed $\sigma$ and $k$ this is a $\Pi^0_1(B)$ property of $\theta_1(\sigma)$, and $\theta_1$ is $B'$-computable, so $\mathcal V$ is c.e.\ in $B'$. We claim that a path $v\in[T_1]$ meets $\mathcal V$ if and only if $\Theta_1(v)$ fails to meet some $\mathcal V_k$. If $v\pref n\in\mathcal V$ is witnessed by $k$, then $\Theta_1(v)$, all of whose prefixes lie in $T_0$, does not meet $\mathcal V_k$. Conversely, if $\Theta_1(v)$ does not meet $\mathcal V_k$, Lemma~\ref{lem:adjacent}(c) for $T_0$ and $C=B$ gives $m$ such that no extension of $\Theta_1(v)\pref m$ in $T_0$ meets $\mathcal V_k$. Since the lengths of the images $\theta_1(v\pref n)$ are unbounded, $\theta_1(v\pref n)\supseteq\Theta_1(v)\pref m$ for some $n$, and then $v\pref n\in\mathcal V$.

In particular $v_i$ does not meet $\mathcal V$. By Lemma~\ref{lem:adjacent}(c) for $T_1$ and $C=B'$ there is $n$ such that no extension of $v_i\pref n$ in $T_1$ meets $\mathcal V$. The set of $f\in\omega^\omega$ with $\Theta_2(f)\supseteq v_i\pref n$ is open and contains $p_i$, so it contains a computable $p_*\neq p_i$, for instance $p_*=(p_i\pref m)\concat\langle 1\rangle\concat 0^\omega$ for large $m$. The path $v_{p_*}=\Theta_2(p_*)$ extends $v_i\pref n$, and it does not meet $\mathcal V$: its prefixes of length at most $n$ are prefixes of $v_i$, and its longer prefixes extend $v_i\pref n$. By the claim, $z_{p_*}=\Theta_1(v_{p_*})$ meets every $\mathcal V_k$, so $\Psi^{Y_{p_*}}\in[U]$ and $\dT(Y_{p_*})\in\pj{U}=\uparrow\mathbf d_i$. But $Y_{p_*}<_T D$ by Lemma~\ref{lem:di-jumps}(ii), while $Y_i\oplus Y_{p_*}\equiv_T D$ by Lemma~\ref{lem:di-jumps}(iv). If $Y_i\leq_T Y_{p_*}$, then $D\leq_T Y_{p_*}$, a contradiction.
\end{proof}

It remains to show that each $\mathbf d_i$ is a degree of categoricity.

\begin{lemma}\label{lem:rows}
For each $i$ there is a uniformly computable sequence of trees $(U_n)_{n\in\omega}$ with $[U_n]\neq\emp$ for every $n$ and $\uparrow\z''\cap\bigcap_n\pj{U_n}=\uparrow\mathbf d_i$.
\end{lemma}
\begin{proof}
Fix $i$ and write $z=z_i$. Since $z\leq_T D=B''$, the graph $\{\langle a,b\rangle:z(a)=b\}$ is $\Delta^0_3(B)$ by the relativized form of Post's theorem~\cite[Theorem~4.4.2]{soare}, hence $\Pi^0_3(B)$: there is a $B$-computable relation $R_0$ with $z(a)=b$ if and only if $\forall c\,\exists m\,\forall k\,R_0(a,b,c,m,k)$. For $r=\langle a,c\rangle$ and a function $g$ let $R(g;r,m,k)$ hold if $R_0(a,g(a),c,m,k)$. Then $R$ is $B$-computable, uses only the value $g(a)$ of $g$, and
\[
g=z\quad\Longleftrightarrow\quad\forall r\,\exists m\,\forall k\ R(g;r,m,k).
\]

First we build $B$-computable trees. For each $n$ let $\mathcal V_n$ be the following set of strings. Every string of length less than $n$ belongs to $\mathcal V_n$. A string $\nu$ of length at least $n$, written $\nu=\langle m_0,\dots,m_{n-1}\rangle\concat\rho$, belongs to $\mathcal V_n$ if $\rho\in T_0$ and $R(\rho;r,m_r,k)$ holds for all $r<n$ and all $k<|\rho|$ for which the value of $\rho$ that $R$ uses is defined, that is, for which $a<|\rho|$ where $r=\langle a,c\rangle$. Each $\mathcal V_n$ is a $B$-computable tree, uniformly in $n$. Its paths are the functions $\langle m_0,\dots,m_{n-1}\rangle\concat g$ with $g\in[T_0]$ and $\forall k\,R(g;r,m_r,k)$ for every $r<n$. Choosing witnesses $m_r$ for $z$, $Y_i$ computes a path through every $\mathcal V_n$. Conversely, let $X\geq_T B$ compute, for each $n$ separately, a path $\langle m^n_0,\dots,m^n_{n-1}\rangle\concat g_n$ through $\mathcal V_n$. If $g_n\neq g_{n'}$ for some $n,n'$, these are distinct paths through $T_0$ computable from $X$, and $D\leq_T B\oplus g_n\oplus g_{n'}\leq_T X$ by Lemma~\ref{lem:di-jumps}(v); then $Y_i\leq_T X$, since $Y_i\leq_T D$. Otherwise all $g_n$ equal one function $g$, which satisfies every conjunct of the description, so $g=z$ and $Y_i\leq_T X$. Thus $\uparrow\dT(B)\cap\bigcap_n\pj{\mathcal V_n}=\uparrow\mathbf d_i$.

Next we replace the oracle $B$ by halting times. Let $H_1(e)=0$ if $\Phi_e(e)$ diverges and $H_1(e)=t+1$ if it halts at step $t$. Let $H_2(e)=0$ if $\Phi_e^{\emptyset'}(e)$ diverges and $H_2(e)=t+1$ if it halts at step $t$. Then $H_1\equiv_T\emptyset'$ and $H_1\oplus H_2\equiv_T\emptyset''=B$. A string $\sigma$ of length $\ell$ \emph{codes} the triple $(h_1,h_2,\nu)$ of strings of length $\ell$ if $\sigma(j)=\langle h_1(j),h_2(j),\nu(j)\rangle$ for every $j<\ell$; a function codes a triple of functions in the same way, and it is Turing equivalent to their join. Let $E_1=\{q:h_1(q)>0\}$ and $E_2=\{q:h_2(q)>0\}$. Let $U_n$ be the set of strings that code a triple $(h_1,h_2,\nu)$ of strings of a common length $\ell$ such that for no $\ell'\leq\ell$ one of the following failures is witnessed at length $\ell'$:
\begin{itemize}
\item some $e<\ell'$ has $h_1(e)=t+1$ with $t<\ell'$ and $\Phi_e(e)$ does not halt at exactly step $t$, or has $h_1(e)=0$ and $\Phi_e(e)$ halts within $\ell'$ steps;
\item some $e<\ell'$ has $h_2(e)=t+1$ with $t<\ell'$, the computation $\Phi^{E_1}_e(e)$ run for $t$ steps asks only questions below $\ell'$, and it does not halt at exactly step $t$; or some $e<\ell'$ has $h_2(e)=0$ and $\Phi^{E_1}_e(e)$ halts within $\ell'$ steps asking only questions below $\ell'$;
\item for some $\ell''\leq\ell'$, the $B$-computable procedure for $\mathcal V_n$, run on $\nu\pref\ell''$ with the oracle $E_2$ in place of $B$, answers within $\ell'$ steps and asking only questions below $\ell'$ that $\nu\pref\ell''\notin \mathcal V_n$.
\end{itemize}
The checks at length $\ell'$ use only the entries below $\ell'$. We test every $\ell''\leq\ell'$, and not only $\ell''=\ell'$, because the procedure for $\mathcal V_n$ may need more than $\ell''$ steps on strings of length $\ell''$. The sequence $(U_n)$ is uniformly computable, and each $U_n$ is closed under prefixes, since a failure witnessed at length $\ell'$ for a string is witnessed for every string extending it.

If $h_1=H_1$, $h_2=H_2$ and $\nu\in[\mathcal V_n]$, no failure is ever witnessed, because $E_1=\emptyset'$ and $E_2=B$. Conversely, let a path through $U_n$ code $(h_1,h_2,\nu)$. If $h_1(e)\neq H_1(e)$, the first check refutes this at every length $\ell'$ larger than $e$ and than the halting step involved; so $h_1=H_1$ and $E_1=\emptyset'$. If $h_2(e)\neq H_2(e)$, the second check refutes this, with the correct oracle, at every length $\ell'$ larger than $e$, than the halting step involved and than the oracle questions asked up to that step; so $h_2=H_2$ and $E_2=B$. Finally, if $\nu\pref\ell''\notin \mathcal V_n$, the procedure for $\mathcal V_n$ with oracle $B$ says so after finitely many steps and questions, and the third check refutes this at every large enough length $\ell'\geq\ell''$; so $\nu\in[\mathcal V_n]$. Hence the paths through $U_n$ are the functions coding $(H_1,H_2,\nu)$ with $\nu\in[\mathcal V_n]$, so $[U_n]\neq\emp$, and $\pj{U_n}=\uparrow\dT(B)\cap\pj{\mathcal V_n}$. Hence $\uparrow\z''\cap\bigcap_n\pj{U_n}=\uparrow\mathbf d_i$.
\end{proof}

\begin{proof}[Proof of Theorem~\ref{thm:ns}]
By Lemmas~\ref{lem:rows} and~\ref{lem:pointed}, for each $i$ there is a computable structure $\mathcal A_i$ with $\CatSpec(\mathcal A_i)=\uparrow\mathbf d_i$, so $\mathbf d_i$ is a degree of categoricity. By Lemma~\ref{lem:nontree} it is not treeable, and by Lemma~\ref{lem:strong-treeable} it is not a strong degree of categoricity. Properties~(i) and~(ii) were shown after Lemma~\ref{lem:di-jumps}. Finally $\z^{(4)}$ is treeable. For $k=3,4$ let $H_k(e)=0$ if $\Phi_e^{\emptyset^{(k-1)}}(e)$ diverges and $H_k(e)=t+1$ if it halts at step $t$. The strings that code quadruples $(h_1,\dots,h_4)$ coordinatewise and pass the checks of the first two kinds in the proof of Lemma~\ref{lem:rows}, where the check for $h_k$ with $k\geq2$ uses the oracle $\{q:h_{k-1}(q)>0\}$, form a computable tree. By the argument of that proof its only path codes $(H_1,\dots,H_4)$, and this path has degree $\z^{(4)}$. By Corollary~\ref{cor:abovejump} it is a strong degree of categoricity, so $\mathbf d_i\vee\mathbf d_j=\z^{(4)}\notin\NS$ for $i\neq j$.
\end{proof}
\section{Degrees of categoricity that are not degrees of decidable categoricity}\label{sec:ndr}

This section proves Theorem~\ref{thm:ndr}. Section~\ref{sec:types} recalls types and isolating formulas, Section~\ref{sec:matcher} builds a decidable copy that turns type information into isomorphisms, Section~\ref{sec:dce} builds the pair $\mathbf x<\mathbf d$, and Section~\ref{sec:proofB} combines them. Sections~\ref{sec:ndr-generic}--\ref{sec:ndr-join} give further degrees that are not degrees of decidable categoricity, and further members of $\NDR$.

\subsection{Types, selectors and isolating formulas}\label{sec:types}

For a structure $\mathcal A$ and a finite tuple $\bar a$ of its elements, $\tp^{\mathcal A}(\bar a)$ is the set of first-order formulas $\varphi(\bar x)$, with $|\bar x|=|\bar a|$, such that $\mathcal A\models\varphi(\bar a)$. Tuples of elements of $\omega$ are coded by numbers. A \emph{selector} for a sequence $(P_n)_{n\in\omega}$ of subsets of $\omega$ is a total function $f$ with $f(n)\in P_n$ for every $n$ (compare the selector functions of the uniformization theorem~\cite[Theorem~2.1.8]{soare}, which choose from the sections of a c.e.\ relation). The sequence is \emph{uniformly co-c.e.}\ if $\{\langle n,v\rangle:v\notin P_n\}$ is c.e.

Let $\mathcal C$ and $\mathcal A$ be decidable copies of one structure. Let $\bar c_n$ be the tuple of $\mathcal C$ with code $n$, and let $P^{\mathcal C,\mathcal A}_n$ be the set of codes of tuples $\bar u$ of $\mathcal A$ with $\tp^{\mathcal A}(\bar u)=\tp^{\mathcal C}(\bar c_n)$. The sequence $(P^{\mathcal C,\mathcal A}_n)_{n\in\omega}$ is uniformly co-c.e., since a code is excluded from $P^{\mathcal C,\mathcal A}_n$ as soon as a difference in length or a formula separating the two tuples is found in the elementary diagrams. A selector for this sequence sends each tuple of $\mathcal C$, given by its code, to a tuple of $\mathcal A$ of the same type; different tuples are treated independently. An isomorphism from $\mathcal C$ onto $\mathcal A$ computes such a selector.

A formula $\lambda(\bar x,\bar p)$ with parameters $\bar p$ from $\mathcal A$ \emph{isolates a complete type over $\bar p$} if it is satisfied in $\mathcal A$ and for every formula $\varphi(\bar x,\bar y)$, one of $\forall\bar x(\lambda(\bar x,\bar p)\to\varphi(\bar x,\bar p))$ and $\forall\bar x(\lambda(\bar x,\bar p)\to\neg\varphi(\bar x,\bar p))$ holds in $\mathcal A$. The following lemma is the relativized form of the easy direction of Nurtazin's characterization of the decidable structures all of whose decidable copies are computably isomorphic~\cite[Theorem~1]{nur74}.

\begin{lemma}\label{lem:nurtazin}
Let $\mathcal A$ be decidable, $\bar p$ a tuple of $\mathcal A$, $X\subseteq\omega$, and $\Lambda$ a set of formulas $\lambda(\bar x,\bar y)$ that is c.e.\ in $X$, such that each $\lambda(\bar x,\bar p)$ with $\lambda\in\Lambda$ isolates a complete type over $\bar p$, and every tuple $\bar a$ of $\mathcal A$ satisfies $\lambda(\bar x,\bar p)$ for some $\lambda\in\Lambda$. Then every decidable copy of $\mathcal A$ has an $X$-computable isomorphism onto $\mathcal A$.
\end{lemma}
\begin{proof}
Let $\mathcal B$ be a decidable copy, fix an isomorphism $g\colon\mathcal A\to\mathcal B$, and let $\bar q=g(\bar p)$; we use $\bar q$ as finite information. Then $\tp^{\mathcal B}(\bar q)=\tp^{\mathcal A}(\bar p)$, so each $\lambda(\bar x,\bar q)$ with $\lambda\in\Lambda$ isolates a complete type over $\bar q$ in $\mathcal B$, and every tuple of $\mathcal B$ satisfies some $\lambda(\bar x,\bar q)$ with $\lambda\in\Lambda$, namely one satisfied by its preimage under $g$ with $\bar p$.

We build finite maps $\bar b\mapsto\bar a$ from $\mathcal B$ to $\mathcal A$ with $\tp^{\mathcal B}(\bar q\bar b)=\tp^{\mathcal A}(\bar p\bar a)$, starting from the empty map, alternately adding the least element of $\mathcal B$ not in the domain and the least element of $\mathcal A$ not in the range. To add $b\in\mathcal B$, enumerate $\Lambda$ with $X$ and search for $\lambda$ with $\mathcal B\models\lambda(\bar b b,\bar q)$, which exists. Then $\mathcal B\models\exists y\,\lambda(\bar b y,\bar q)$, so $\mathcal A\models\exists y\,\lambda(\bar a y,\bar p)$, and we search for $a$ with $\mathcal A\models\lambda(\bar a a,\bar p)$. For every $\varphi$, the sentence saying that $\lambda(\bar x,\bar y)$ implies $\varphi$ (or implies $\neg\varphi$) holds of $\bar p$ in $\mathcal A$ if and only if it holds of $\bar q$ in $\mathcal B$; since $\lambda$ isolates complete types over these parameters and is satisfied by $\bar a a$ and $\bar b b$, we get $\tp^{\mathcal A}(\bar p\bar a a)=\tp^{\mathcal B}(\bar q\bar b b)$. Adding an element of $\mathcal A$ is symmetric. The union of the maps is an $X$-computable isomorphism from $\mathcal B$ onto $\mathcal A$.
\end{proof}

\subsection{A decidable copy that turns type information into isomorphisms}\label{sec:matcher}

\begin{lemma}\label{lem:matcher}
Let $X$ be a low c.e.\ set and $\mathcal A$ a decidable structure. There is a decidable copy $\mathcal C$ of $\mathcal A$ such that if $X$ computes a selector for $(P^{\mathcal C,\mathcal A}_n)_{n\in\omega}$, then every decidable copy of $\mathcal A$ has an $X$-computable isomorphism onto $\mathcal A$.
\end{lemma}

If $\mathcal A$ is finite, every copy is isomorphic to $\mathcal A$ by a finite map and we may take $\mathcal C=\mathcal A$. From now on $\mathcal A$ is infinite with domain $\omega$.

\subsubsection{Requirements and notation}

The domain of $\mathcal C$ is $\omega$; to distinguish its elements from those of $\mathcal A$ we call them \emph{labels}. A \emph{label sentence} is a first-order sentence of the language expanded by constants for labels. Fix an effective list $(\varphi_s)_{s\in\omega}$ of all label sentences, and an effective list $(\psi_k)_{k\in\omega}$ of all formulas. At the end of each stage $s$ the construction has a finite set $\mathrm{Lab}_s$ of labels, a finite set $\delta_s$ of \emph{committed} label sentences, each of the form $\varphi_t$ or $\neg\varphi_t$ for some $t<s$, and an injective map $F_s\colon\mathrm{Lab}_s\to\mathcal A$ that \emph{realizes} $\delta_s$, meaning that every member of $\delta_s$ is true in $\mathcal A$ when each label $\ell$ is interpreted by $F_s(\ell)$. During a stage we write $\mathrm{Lab}$, $\delta$ and $F$ for the current values. The structure $\mathcal C$ will be the copy of $\mathcal A$ obtained by pulling $\mathcal A$ back along $F=\lim_sF_s$, and every label sentence will be committed or refuted at a finite stage. We meet the requirements
\begin{itemize}
\item[$R_e$:] if $\Phi^X_e$ is a selector for $(P^{\mathcal C,\mathcal A}_n)_{n\in\omega}$, then there are a tuple $\bar p$ of $\mathcal A$ and a set $\Lambda$, c.e.\ in $X$, satisfying the hypotheses of Lemma~\ref{lem:nurtazin},
\end{itemize}
in the priority order $R_0<R_1<\cdots$. Lemma~\ref{lem:nurtazin} then gives Lemma~\ref{lem:matcher}, since a selector for $(P^{\mathcal C,\mathcal A}_n)_{n\in\omega}$ computable from $X$ is $\Phi^X_e$ for some $e$.

For a tuple $\bar d=(d_0,\dots,d_{m-1})$ of labels from $\mathrm{Lab}$, the \emph{projection} of $\delta$ to $\bar d$ is the formula $\mathrm{pr}_\delta(x_0,\dots,x_{m-1})$ obtained as follows. First rename bound variables in the members of $\delta$ so that none of $x_0,\dots,x_{m-1}$ occurs bound. In the conjunction of $\delta$ and the formulas $\ell\neq\ell'$ for distinct $\ell,\ell'\in\mathrm{Lab}$, replace each label occurring in $\bar d$ by the variable $x_k$ for the least $k$ with $d_k$ equal to that label, replace the remaining labels of $\mathrm{Lab}$ by further new variables, and quantify these existentially; then add the equations $x_{k'}=x_k$ for all $k<k'$ with $d_k=d_{k'}$. Thus for a tuple $\bar u$ of $\mathcal A$, $\mathcal A\models\mathrm{pr}_\delta(\bar u)$ if and only if some injective map $G\colon\mathrm{Lab}\to\mathcal A$ realizing $\delta$ has $G(\bar d)=\bar u$. When $\bar d=\bar c\bar b$ we write the variables as $\bar y\bar x$, with $\bar y$ for the entries of $\bar c$ and $\bar x$ for those of $\bar b$.

A strategy $R_e$ that has no matching receives one at Step~3 of the construction: a \emph{matching} is a pair $(\bar c_e,\bar p_e)$, where $\bar c_e$ lists the labels then in $\mathrm{Lab}$ and $\bar p_e=F(\bar c_e)$. For a tuple $\bar b$ of labels, a tuple $\bar u$ of $\mathcal A$ of the same length is a \emph{possible placement} of $\bar b$ for $R_e$ if some injective $G\colon\mathrm{Lab}\to\mathcal A$ realizing $\delta$ has $G(\bar c_e)=\bar p_e$ and $G(\bar b)=\bar u$.

Since $X$ is low, the $\Sigma^0_1(X)$ set $\{i:X\in\mathcal U_i\}$ is $\Delta^0_2$, where $(\mathcal U_i)_{i\in\omega}$ is an effective list of the c.e.\ open subsets of $2^\omega$, each given by a c.e.\ set of strings. So there is a computable function $j$ with $\lim_t j(i,t)=1$ if $X\in\mathcal U_i$ and $\lim_t j(i,t)=0$ otherwise. The construction enumerates open sets $\mathcal U_r$ for indices $r$ from a computable set of \emph{reserved indices}. It is uniform in a computable set of indices given in advance; for indices that are not the right ones some wait may never end, and the construction is then partial. We use a computable sequence of indices $q_0<q_1<\cdots$ such that, when the construction is run with the reserved indices $q_0,q_1,\dots$, the open set it enumerates under the reserved index $q_k$ is $\mathcal U_{q_k}$ for every $k$. To obtain it, let $f$ be a computable function such that, for all $a$ and $k$, $\mathcal U_{f(a,k)}$ is the open set enumerated under the $k$-th reserved index when the construction is run with the reserved indices $\Phi_a(0),\Phi_a(1),\dots$, and such that $f(a,0)<f(a,1)<\cdots$ for every $a$, by the padding lemma~\cite[Lemma~1.5.2]{soare}. By the recursion theorem~\cite[Theorem~2.2.1]{soare} there is $a$ with $\Phi_a(k)=f(a,k)$ for every $k$, and we let $q_k=f(a,k)$. Let $(X_t)_{t\in\omega}$ be a computable enumeration of $X$ with $X_t\subseteq X_{t+1}$. The construction keeps a clock $t$, which advances by one at each stage and at each step of a wait. A string $\rho\in2^{<\omega}$ is \emph{spoiled} at time $t$ if $\rho$ is not an initial segment of (the characteristic function of) $X_t$. We use this only for strings $\rho$ that were initial segments of $X_{t_0}$ for some earlier time $t_0$; for these, a disagreement with $X_t$ is a number $n$ with $\rho(n)=0$ and $n\in X_t$, so being spoiled persists, a string $\rho\subset X$ is never spoiled, and a string $\rho\not\subset X$ is eventually spoiled.

A \emph{record} of $R_e$ is a quadruple $(\bar b,\bar v,\rho,\theta)$ where $\bar b$ is a tuple of labels, $\Phi_e^{X_t}$ on the code of $\bar c_e\bar b$ converges to the code of a tuple $\bar v$ of $\mathcal A$ with $|\bar v|=|\bar c_e\bar b|$, $\rho$ is the initial segment of $X_t$ given by the use of this computation (the \emph{oracle string} of the record), and $\theta(\bar y,\bar x)=\mathrm{pr}_\delta(\bar c_e\bar b)$ at the time the record is made. So $\bar v$ is the tuple that $\Phi^X_e$ offers as having the type of $\bar c_e\bar b$, if $\rho\subset X$, and $\mathcal A\models\theta(\bar p_e,\bar u)$ means that $\bar u$ was a possible placement of $\bar b$ when the record was made. $R_e$ keeps at most one record for each tuple $\bar b$.

\subsubsection{Informal description}

Fix $e$, and assume first that $R_e$ is the only requirement. Once $R_e$ has a matching, the pairs $\bar c_e\mapsto\bar p_e$ are fixed. Suppose $\Phi^X_e$ is a selector for $(P^{\mathcal C,\mathcal A}_n)_{n\in\omega}$. For each tuple $\bar b$ of labels it predicts a tuple $\bar v$ of $\mathcal A$ with $\tp^{\mathcal C}(\bar c_e\bar b)=\tp^{\mathcal A}(\bar v)$, and the formula $\theta(\bar p_e,\bar x)$ of the record describes where $\bar b$ may still be placed. We want each such formula to isolate a complete type over $\bar p_e$; together with the true records these formulas then cover $\mathcal A$, and Lemma~\ref{lem:nurtazin} applies. So $R_e$ watches for a formula $\psi$ that splits $\theta(\bar p_e,\bar x)$, that is, holds of one possible placement and fails of another. When it finds one, it would like to move $\bar b$ to a possible placement $\bar u$ on which $\psi$ takes the value opposite to its value on $\bar v$, and keep it there. Then $\tp^{\mathcal C}(\bar c_e\bar b)=\tp^{\mathcal A}(\bar p_e\bar u)\neq\tp^{\mathcal A}(\bar v)$, and $\Phi^X_e$ is not such a selector after all. This is the \emph{splitting challenge}.

The first problem is that the prediction $\bar v$ comes from a computation $\Phi^{X_t}_e$ whose oracle string $\rho$ may not be an initial segment of $X$. A move made on a false prediction is wasted, and if it is kept it restrains the construction for nothing. We use the lowness of $X$ by the guessing method of Robinson, as presented by Nies~\cite[proof of Theorem~5.3.22]{nies}. Before moving, $R_e$ enumerates the cylinder $[\rho]$ into its reserved open set $\mathcal U_r$ and waits until either $\rho$ is spoiled or $j(r,t)=1$. A false $\rho$ is eventually spoiled; a true $\rho$ is never spoiled, and then $X\in\mathcal U_r$, so $j(r,t)$ eventually equals $1$. If $\rho$ is spoiled, nothing is done. If $j(r,t)=1$, $R_e$ moves $\bar b$, but treats the action as provisional: it suspends itself, and if $\rho$ is later spoiled, it discards its records and starts again with the same matching and the same reserved set. Since $j(r,t)\to0$ when no true oracle string is ever enumerated into $\mathcal U_r$, there are only finitely many provisional actions; and if a true oracle string is enumerated, the corresponding action is permanent and $R_e$ is satisfied.

The second problem is that the elementary diagram of $\mathcal C$ is decided step by step. At each stage one more label sentence is committed with the truth value given by the current map. A commitment can remove possible placements of $\bar b$ that the formula $\theta$ of a record still allows. Afterwards a splitting challenge might choose a placement that is no longer possible. So before each commitment $R_e$ checks its records. If adding the tentative decision $\hat\varphi$ would remove a placement allowed by $\theta(\bar p_e,\bar x)$, let $\eta(\bar y,\bar x)$ be the projection of $\delta\cup\{\hat\varphi\}$ to $\bar c_e\bar b$. Then the current placement satisfies $\eta(\bar p_e,\bar x)$, and some placement allowed by $\theta$ fails it; both are possible. $R_e$ challenges with the one whose $\eta$-value is opposite to $\eta(\bar v)$. If it acts with a placement failing $\eta$, the tentative decision computed from the new map is $\neg\hat\varphi$, so the commitment cannot destroy the disagreement. This is the \emph{commitment challenge}. If neither challenge fires, every placement allowed by a record remains possible, and this is the invariant that makes the splitting challenge executable.

Finally, the strategies are combined by finite injury. An action of $R_e$ initializes all weaker strategies, and every new matching contains all current labels, so the pairs fixed by the matchings and actions of stronger strategies are part of it. The matchings of the strategies after their last initializations are nested and cover more and more labels and elements of $\mathcal A$. So the maps $F_s$ converge to a bijection, and $\mathcal C$ is a decidable copy of $\mathcal A$. Before each commitment the strategies are checked from the weakest to the strongest, so that every surviving record of an unsuspended strategy has been checked against the decision that is actually committed. A suspended strategy makes no tests, and its records are discarded when it is restarted or initialized.

\subsubsection{Construction}

At stage $0$ let $\mathrm{Lab}_0=\emp$, $\delta_0=\emp$, $F_0=\emp$; no strategy has a matching. To \emph{initialize} $R_e$ means to cancel its matching and all its other parameters and records, and to make it unsuspended; it then has no matching until it receives a new one at a subsequent Step~3. To \emph{restart} $R_e$ means to discard all its records and make it unsuspended, keeping its matching and its reserved index. Stage $s\geq1$ commits $\varphi_{s-1}$ or its negation, and consists of the following steps.

\begin{enumerate}[label=\textbf{Step \arabic*.},leftmargin=*,align=left]
\item \emph{(Spoiled oracle strings.)} For each $R_e$ that has a matching, in order of priority: discard every record of $R_e$ whose oracle string is spoiled; if $R_e$ is suspended and the oracle string of its action is spoiled, restart $R_e$ and initialize every $R_{e'}$ with $e'>e$.
\item \emph{(New labels.)} Add to $\mathrm{Lab}$ the labels $\ell\leq s$ and the labels occurring in $\varphi_{s-1}$, and further new labels, and extend $F$ injectively, mapping the new labels to elements outside the range of $F$, so that the range of $F$ contains $\{0,\dots,s\}$. The new labels do not occur in $\delta$.
\item \emph{(Matchings.)} For each $e<s$ such that $R_e$ has no matching, in increasing order of $e$: let $\bar c_e$ list $\mathrm{Lab}$, let $\bar p_e=F(\bar c_e)$, and let $r_e$ be the next unused reserved index. Now $R_e$ has the matching $(\bar c_e,\bar p_e)$.
\item \emph{(Records.)} For each unsuspended $R_e$ with $e<s$ that has a matching, and each tuple $\bar b$ of labels from $\mathrm{Lab}$ with code below $s$ for which $R_e$ has no record: if $\Phi^{X_t}_e$ converges within $s$ steps on the code of $\bar c_e\bar b$ to the code of a tuple $\bar v$ with $|\bar v|=|\bar c_e\bar b|$, make the record $(\bar b,\bar v,\rho,\theta)$ as above.
\item \emph{(Checking.)} Let the \emph{tentative decision} $\hat\varphi$ be $\varphi_{s-1}$ if $F$ realizes $\varphi_{s-1}$, and $\neg\varphi_{s-1}$ otherwise; it is recomputed whenever $F$ changes. For $e=s-1,s-2,\dots,0$ (from the weakest strategy to the strongest): if $R_e$ has a matching and is unsuspended, go through its records in the order in which they were made. For a record $(\bar b,\bar v,\rho,\theta)$ that is still present, carry out the first of the following tests that fires, if any; here $\bar p=\bar p_e$.
\begin{enumerate}[label=(\arabic*)]
\item \emph{Commitment challenge.} Let $\eta(\bar y,\bar x)=\mathrm{pr}_{\delta\cup\{\hat\varphi\}}(\bar c_e\bar b)$. The test fires if $\mathcal A\models\exists\bar x\,(\theta(\bar p,\bar x)\wedge\neg\eta(\bar p,\bar x))$. The target $\bar u^*$ is the first $\bar u$, in a fixed computable enumeration of tuples, with $\mathcal A\models\theta(\bar p,\bar u)\wedge\neg\eta(\bar p,\bar u)$ if $\mathcal A\models\eta(\bar v)$, and $\bar u^*=F(\bar b)$ otherwise.
\item \emph{Splitting challenge.} For $k<s$ in increasing order, considering only the $\psi_k$ whose free variables are among $\bar y,\bar x$, the test for $\psi_k(\bar y,\bar x)$ fires if $\mathcal A\models\exists\bar x\,\exists\bar x'\,(\theta(\bar p,\bar x)\wedge\theta(\bar p,\bar x')\wedge\psi_k(\bar p,\bar x)\wedge\neg\psi_k(\bar p,\bar x'))$. The target $\bar u^*$ is the first $\bar u$, in a fixed computable enumeration of tuples, with $\mathcal A\models\theta(\bar p,\bar u)$ and $\mathcal A\models\psi_k(\bar p,\bar u)\leftrightarrow\neg\psi_k(\bar v)$.
\end{enumerate}
When a test fires, enumerate $[\rho]$ into $\mathcal U_{r_e}$ and \emph{wait}: repeatedly advance the clock by one; if $\rho$ is spoiled, discard the record and go on to the next record of $R_e$; otherwise, if $j(r_e,t)=1$, \emph{act}: let $G$ be the first injective map $\mathrm{Lab}\to\mathcal A$, in a fixed computable enumeration of finite maps, realizing $\delta$ with $G(\bar c_e)=\bar p$ and $G(\bar b)=\bar u^*$, set $F=G$, initialize every $R_{e'}$ with $e'>e$, suspend $R_e$, with $\rho$ as the oracle string of its action, and go on to $e-1$.
\item \emph{(Commitment.)} Add the current tentative decision $\hat\varphi$ to $\delta$.
\end{enumerate}
No further rule keeps the pairs $\bar c_e\mapsto\bar p_e$ or $\bar b\mapsto\bar u^*$ fixed. They are kept because an action of a strategy $R_{e'}$ satisfies $G(\bar c_{e'})=\bar p_{e'}$, the matching of $R_{e'}$ contains the matchings of all stronger strategies and, after an action of a stronger strategy, the pairs that action set, and every weaker strategy is initialized after an action (Lemma~\ref{lem:m-real} and the proof of Lemma~\ref{lem:m-sat}).
Let $\mathrm{Lab}_s$, $\delta_s$ and $F_s$ be the values at the end of stage $s$.
\subsubsection{Verification}

Lemmas~\ref{lem:m-real}--\ref{lem:m-act} are proved together by induction along the operations of the construction, where an action, with the initializations and the suspension it causes, is one operation: before an action, Lemmas~\ref{lem:m-real} and~\ref{lem:m-inv}, as they hold after the preceding operation, give the map $G$ of Lemma~\ref{lem:m-act}, and after the action Lemmas~\ref{lem:m-real} and~\ref{lem:m-inv} are checked for the new values.

\begin{lemma}\label{lem:m-real}
At the end of every stage and after every single operation of the construction, $F$ is injective and realizes $\delta$, and $F(\bar c_e)=\bar p_e$ for every strategy $R_e$ that has a matching $(\bar c_e,\bar p_e)$. Every wait ends, so every stage ends.
\end{lemma}
\begin{proof}
Step~2 adds labels that do not occur in $\delta$ and maps them injectively, without changing the values on existing labels. An action replaces $F$ by a map realizing $\delta$. Step~6 adds the decision $\hat\varphi$ computed from the current $F$, which $F$ realizes.

The strategies that have a matching always form an initial segment $R_0,\dots,R_m$, because Step~3 treats every $e<s$, in increasing order, and an initialization of a strategy also initializes all weaker ones. So when a strategy receives a matching, every stronger strategy already has its current matching, which by induction satisfies $F(\bar c_e)=\bar p_e$; as the new matching lists all labels, it contains the pairs $\bar c_e\mapsto\bar p_e$. A stronger strategy cannot receive a new matching while a weaker one keeps its own, since the stronger one would first have to be initialized, which initializes the weaker one too. Hence the matching of each strategy contains the pairs of the current matchings of all stronger strategies. An action of $R_{e'}$ keeps the pairs of its own matching, hence those of all stronger strategies, and it initializes all weaker ones. So the pairs $\bar c_e\mapsto\bar p_e$ are kept as long as $R_e$ has its matching.

A wait on a record with oracle string $\rho$ ends at the first time at which $\rho$ is spoiled or $j(r_e,t)=1$. If $\rho\not\subset X$, then $\rho$ is spoiled at some time, because the enumeration $(X_t)$ is increasing (see the definition of spoiled strings). If $\rho\subset X$, then $\rho$ is never spoiled, $X\in\mathcal U_{r_e}$ after $[\rho]$ is enumerated, and $j(r_e,t)=1$ for all large $t$ by the choice of $j$, which rests on the lowness of $X$. A wait on a record with oracle string $\rho\not\subset X$ may also end with $j(r_e,t)=1$; the action it leads to is provisional: once $\rho$ is spoiled, Step~1 restarts $R_e$, unless $R_e$ has been initialized in the meantime. Each stage has finitely many records and tests.
\end{proof}

\begin{lemma}\label{lem:m-inv}
Let $(\bar b,\bar v,\rho,\theta)$ be a record of an unsuspended strategy $R_e$. From the time it is made until it is discarded or $R_e$ is suspended, restarted or initialized, the following holds at the end of every stage and after every single operation of the construction: every $\bar u$ with $\mathcal A\models\theta(\bar p_e,\bar u)$ is a possible placement of $\bar b$ for $R_e$.
\end{lemma}
\begin{proof}
When the record is made, this is the meaning of $\theta=\mathrm{pr}_\delta(\bar c_e\bar b)$. Possible placements depend only on $\mathrm{Lab}$, $\delta$ and the matching of $R_e$. Step~2 adds labels that do not occur in $\delta$, and a realization of $\delta$ extends to them because $\mathcal A$ is infinite. Actions do not change $\delta$. It remains to consider the commitment in Step~6 of a stage at which the record is present and $R_e$ is unsuspended. Strategies are checked from the weakest to the strongest. An action of a strategy stronger than $R_e$, after $R_e$ has been checked, initializes $R_e$; actions of weaker strategies happen before $R_e$ is checked; and an action of $R_e$ itself suspends $R_e$. A strategy becomes unsuspended during Step~5 only by an initialization, which cancels its records. So if the record is present at Step~6 and $R_e$ is unsuspended, then $R_e$ was unsuspended when it was checked and did not act, the record was checked against the decision $\hat\varphi$ that is committed, and the commitment challenge did not fire: a test that fires ends either with the record discarded or with an action. Thus every $\bar u$ with $\mathcal A\models\theta(\bar p_e,\bar u)$ satisfies $\eta(\bar p_e,\bar u)$, where $\eta=\mathrm{pr}_{\delta\cup\{\hat\varphi\}}(\bar c_e\bar b)$, and so it is a possible placement after $\hat\varphi$ is committed.
\end{proof}

\begin{lemma}\label{lem:m-act}
When $R_e$ acts on a record $(\bar b,\bar v,\rho,\theta)$ with target $\bar u^*$, the map $G$ exists, and some formula $\chi(\bar y,\bar x)$ holds in $\mathcal A$ of exactly one of the tuples $\bar p_e\bar u^*$ and $\bar v$.
\end{lemma}
\begin{proof}
If $\bar u^*=F(\bar b)$, then $F$ itself is such a map: it realizes $\delta$ and has $F(\bar c_e)=\bar p_e$ by Lemma~\ref{lem:m-real}. So $G$ exists; it is the first such map in the fixed enumeration and need not be $F$. Otherwise $\mathcal A\models\theta(\bar p_e,\bar u^*)$, and $G$ exists by Lemma~\ref{lem:m-inv}. For a splitting challenge with $\psi_k$, take $\chi=\psi_k$. For a commitment challenge with $\mathcal A\models\eta(\bar v)$, take $\chi=\eta$: the target fails $\eta(\bar p_e,\bar x)$. For a commitment challenge with $\mathcal A\models\neg\eta(\bar v)$, again take $\chi=\eta$: the target is $F(\bar b)$, and $F$ realizes $\delta\cup\{\hat\varphi\}$ because $\hat\varphi$ was computed from $F$, so $\mathcal A\models\eta(\bar p_e,F(\bar b))$.
\end{proof}

In the case of a commitment challenge with $\mathcal A\models\eta(\bar v)$, the decision computed from $G$ is $\neg\hat\varphi$: if it were $\hat\varphi$, then $G$ would realize $\delta\cup\{\hat\varphi\}$ and $\mathcal A\models\eta(\bar p_e,\bar u^*)$. So the commitment that prompted the challenge does not undo it.

\begin{lemma}\label{lem:m-finite}
Every $R_e$ is initialized only finitely often. After its last initialization it acts only finitely often and restarts only finitely often.
\end{lemma}
\begin{proof}
By induction on $e$. Strategies stronger than $R_e$ act and restart only finitely often, and only their actions and restarts initialize $R_e$; so $R_e$ is initialized finitely often. After its last initialization its reserved index $r=r_e$ is fixed, and each challenge of $R_e$ enumerates a cylinder $[\rho]$ into $\mathcal U_r$, where $\rho$ is the oracle string of the record.

Every action of $R_e$ ends a wait, at a time $t$ with $j(r,t)=1$, and the clock advances at each step of a wait, so different actions happen at different times. Every restart follows an action.

Suppose $X\in\mathcal U_r$. Then some oracle string $\rho\subset X$ was enumerated, by a challenge at some time $t_1$. That string is never spoiled, so the wait that begins at $t_1$ ends with an action, at some time $t_2$; then $R_e$ is suspended, and it is never restarted, since the oracle string of its action is never spoiled. So all actions of $R_e$ after its last initialization happen at times up to $t_2$, and there are finitely many.

Suppose $X\notin\mathcal U_r$. Then $j(r,t)=1$ for only finitely many $t$, so there are finitely many actions.
\end{proof}

\begin{lemma}\label{lem:m-dec}
For every label $\ell$, $F_s(\ell)$ is defined and constant for all large $s$. The limit $F$ is a bijection from $\omega$ onto $\mathcal A$, and the structure $\mathcal C$ on $\omega$ that makes $F$ an isomorphism onto $\mathcal A$ is decidable.
\end{lemma}
\begin{proof}
Fix $e$. By Lemma~\ref{lem:m-finite}, $R_e$ has a final matching; let $s_e$ be the stage at whose Step~3 it receives it. At that point the set $\mathrm{Lab}$ contains all labels $\ell\leq s_e$ and the range of $F$ contains $\{0,\dots,s_e\}$, so $\bar c_e$ contains all labels $\ell\leq s_e$ and $\bar p_e$ contains all elements $a\leq s_e$ of $\mathcal A$; and $s_e>e$. By Lemma~\ref{lem:m-real}, $F(\bar c_e)=\bar p_e$ at every later point. Hence $F(\ell)$ converges for each label $\ell$, and $F$ is injective; it is onto because each element of $\mathcal A$ lies in some $\bar p_e$.

By Lemma~\ref{lem:m-real} each committed sentence is realized by all later maps, and hence by $F$, since its finitely many labels have their final values from some stage on. At stage $s+1$ the sentence $\varphi_s$ or its negation is committed, and its labels belong to $\mathrm{Lab}$ by Step~2. So $\mathcal C\models\varphi_s$ if and only if $\varphi_s$, rather than $\neg\varphi_s$, was committed at stage $s+1$, and the elementary diagram of $\mathcal C$ is computable.
\end{proof}

\begin{lemma}\label{lem:m-sat}
Every requirement $R_e$ is met.
\end{lemma}
\begin{proof}
Suppose $\Phi^X_e$ is a selector for $(P^{\mathcal C,\mathcal A}_n)_{n\in\omega}$, and let $(\bar c,\bar p)=(\bar c_e,\bar p_e)$ be the final matching of $R_e$. After its last initialization $R_e$ never acts on a record with oracle string $\rho\subset X$. Indeed, such an action would never be undone: $\rho$ is never spoiled, so $R_e$ is never restarted and never acts again; $R_e$ is not initialized again, so no stronger strategy acts; and a weaker strategy that acts later received its matching after this action, so, as in the proof of Lemma~\ref{lem:m-real}, its matching contains the pairs $\bar b\mapsto\bar u^*$ and its action keeps them. So $F(\bar c\bar b)=\bar p\bar u^*$ forever and $\tp^{\mathcal C}(\bar c\bar b)=\tp^{\mathcal A}(\bar p\bar u^*)$. Since $\rho\subset X$, $\bar v$ is the true value of $\Phi^X_e$ on $\bar c\bar b$, and Lemma~\ref{lem:m-act} shows that it has a different type, contradicting the assumption that $\Phi^X_e$ is a selector for this sequence. By Lemma~\ref{lem:m-finite} there is a stage $s_1$ after which $R_e$ has its final matching, is unsuspended, and neither acts nor restarts: its last action, if any, has an oracle string $\rho\not\subset X$, which is eventually spoiled, and the restart that follows is its last.

Let $\Lambda$ be the set of formulas $\theta(\bar y,\bar x)$, read as formulas $\lambda(\bar x,\bar y)$ as in Lemma~\ref{lem:nurtazin}, of the records of $R_e$ that are present at some stage after $s_1$ and whose oracle strings are initial segments of $X$. Running the construction and comparing oracle strings with $X$ shows that $\Lambda$ is c.e.\ in $X$.

Each $\theta\in\Lambda$ isolates a complete type over $\bar p$. It is satisfied, by the placement of $\bar b$ when the record was made. Suppose some $\psi_k(\bar y,\bar x)$, with free variables among $\bar y,\bar x$, held of one tuple satisfying $\theta(\bar p,\bar x)$ and failed of another. The record has an oracle string $\rho\subset X$, so after $s_1$ it is never discarded, and it is checked at every stage. At a stage $s>k$ some test fires on it: the splitting challenge for $\psi_k$, if nothing earlier does. The wait then ends with an action, because $\rho$ is never spoiled. This contradicts the choice of $s_1$.

Every tuple $\bar a$ of $\mathcal A$ satisfies some $\theta(\bar p,\bar x)$ with $\theta\in\Lambda$. Let $\bar b=F^{-1}(\bar a)$. The computation $\Phi^X_e$ on the code of $\bar c\bar b$ converges with an oracle string $\rho\subset X$, and $X_t$ agrees with $X$ on $\rho$ from some time on. Records for $\bar b$ with oracle strings not contained in $X$ are eventually spoiled and discarded. So after $s_1$, $R_e$ eventually has a record for $\bar b$ whose oracle string is an initial segment of $X$, and it keeps it. Its formula $\theta$ is $\mathrm{pr}_{\delta'}(\bar c\bar b)$ for the set $\delta'$ of sentences committed when the record was made. The limit map $F$ realizes $\delta'$ and sends $\bar c\bar b$ to $\bar p\bar a$, so $\mathcal A\models\theta(\bar p,\bar a)$.
\end{proof}

\begin{proof}[Proof of Lemma~\ref{lem:matcher}]
By Lemma~\ref{lem:m-dec}, $\mathcal C$ is a decidable copy of $\mathcal A$. If $X$ computes a selector for $(P^{\mathcal C,\mathcal A}_n)_{n\in\omega}$, it is $\Phi^X_e$ for some $e$. By Lemma~\ref{lem:m-sat} there are $\bar p$ and $\Lambda$ as in Lemma~\ref{lem:nurtazin}, which gives the conclusion.
\end{proof}
\subsection{A d.c.e.\ degree whose selectors come from a c.e.\ degree}\label{sec:dce}

\begin{lemma}\label{lem:selectors}
There are a superlow d.c.e.\ set $D$ of properly d.c.e.\ degree and a noncomputable c.e.\ set $L<_T D$ with the following properties.
\begin{enumerate}[label=\textup{(\arabic*)}]
\item Whenever $D$ computes a selector for a uniformly co-c.e.\ sequence of sets, so does $L$.
\item $\dT(L)$ is the greatest c.e.\ degree below $\dT(D)$.
\item For computable sets $S\subseteq\omega$ let $\mathbf y_S=\dT(L\oplus\bigoplus_{i\in S}D_i)$, where $D_i=\{k:\langle i,k\rangle\in D\}$ and $\bigoplus_{i\in S}D_i=\{\langle i,k\rangle\in D:i\in S\}$. Then $\mathbf y_S\leq\mathbf y_{S'}$ if and only if $S\subseteq S'$, $\mathbf y_{S\cup S'}=\mathbf y_S\vee\mathbf y_{S'}$, $\mathbf y_\emp=\dT(L)$ and $\mathbf y_\omega=\dT(D)$. For $S\neq\emp$ the degree $\mathbf y_S$ is properly d.c.e.
\end{enumerate}
\end{lemma}

Part~(2) says that $\dT(D)$ is an isolated d.c.e.\ degree in the sense of Cooper and Yi~\cite{cy}, isolated by $\dT(L)$. Part~(1) is the property used in Section~\ref{sec:proofB}; it implies~(2).

\subsubsection{Requirements and notation}

We build $D$ by a computable construction in which each number enters $D$ at most once and leaves $D$ at most once, and at most one number enters $D$ at each stage. Let $L$ be the \emph{Lachlan set} of the construction (see~\cite[Section~3]{llp}):
\[
L=\{s:\ \text{the number that enters } D \text{ at stage } s \text{ leaves } D \text{ at a later stage}\}.
\]
For a number $y\in D_s$ the \emph{entry stage} of $y$ is the stage at which it entered. Column $i$ is the set $\{\langle i,k\rangle:k\in\omega\}$, and $D^{\neq i}=\bigoplus_{k\neq i}D_k$ is the set of numbers in $D$ outside column $i$; as in Lemma~\ref{lem:selectors}(3), the numbers keep their positions. Let $(P^j_n)_{n\in\omega}$, $j\in\omega$, be the uniformly co-c.e.\ sequences $P^j_n=\{v:\langle n,v\rangle\notin W_j\}$; every uniformly co-c.e.\ sequence is one of them. We say that $v$ is \emph{forbidden} for $(j,n)$ at stage $s$ if $\langle n,v\rangle\in W_{j,s}$. Computations at stage $s$ are run for at most $s$ steps, and we write $\Phi^Z(x)[s]$ for such a computation with oracle $Z$; we only use computations whose use is below $s$. The requirements are
\[
\begin{array}{ll}
P_{i,e}: & D_i\neq\Phi_e^{L\oplus D^{\neq i}},\\[2pt]
H_e: & \text{if }\Phi_e^{D}(e)\text{ converges then a computation for it is eventually preserved},\\[2pt]
N_{i,j}: & \text{if }\Phi^D_i\text{ is a selector for }(P^j_n)_{n\in\omega},\text{ then }L\text{ computes a selector for }(P^j_n)_{n\in\omega},
\end{array}
\]
for all $i,e,j\in\omega$, arranged in a computable priority list $Q_0,Q_1,\dots$, in which each requirement occurs once.

\subsubsection{Informal description}

The construction follows the restoration method that Liu, Liu and Peng~\cite[Section~3]{llp} use for isolated d.c.e.\ degrees.

A strategy for $N_{i,j}$ in isolation records the computations $\Phi^{D_s}_i(n)=v$ it observes, together with the oracle string $\sigma$ that was used. If later $v$ becomes forbidden for $(j,n)$, it \emph{restores} $D$ to $\sigma$: it extracts the numbers that entered $D$ after the computation was observed and lie below its use. This is possible as long as every number that was in $D$ at the observation is still in $D$, since a number that has left $D$ can never return. After a restoration the forbidden computation is preserved by restraint, so $\Phi^D_i$ is not a selector. If the strategy never restores, $L$ computes a selector: for each $n$, search for a recorded computation none of whose positive oracle bits ever leaves $D$. A number that enters at stage $t$ and later leaves puts $t$ into $L$, so the positive bits of a record never leave if and only if the set $J$ of their entry stages is disjoint from $L$, which $L$ can check. The output of such a record cannot be forbidden, since otherwise the strategy would restore it. The computation of $\Phi^D_i(n)$ on the final $D$ is eventually recorded and qualifies, so the search ends.

$P_{i,e}$ is met by a Friedberg--Muchnik witness in column $i$, which makes $D\not\leq_T L$ and keeps the columns independent. $H_e$ preserves a convergent computation $\Phi^{D}_e(e)$ once it is seen; bounding the number of injuries gives superlowness.

The difficulty is that restorations extract numbers. A restoration by $N_{i,j}$ extracts only numbers that entered after its record was made. An action of a stronger requirement initializes $N_{i,j}$ and cancels its records. So the extracted numbers were entered by weaker requirements, which respected the restraints of the stronger ones, and a restoration injures only weaker requirements. The condition that the positive bits of the record are still in $D$ can fail: a weaker restoration may extract a number that a stronger $N$-strategy recorded as a positive bit. Such a record is then simply not used. Finally, at most one number enters $D$ at each stage, so that from $D$ we can decide whether the number that entered at stage $s$ is still in $D$, that is, whether $s\in L$.

\subsubsection{Construction}

Each requirement acts at most once between initializations, and when a requirement acts, all weaker requirements are initialized. To \emph{initialize} a requirement means to cancel its witness, its records and its restraint, to reset its bit to $0$ if it is some $H_e$, and to make it unfinished. A \emph{restraint} held by a requirement is respected by all weaker requirements.

At stage $s\geq1$ visit $Q_0,\dots,Q_{s-1}$ in this order. Let $Q_r$ be visited.
\begin{itemize}
\item $Q_r=P_{i,e}$. If it has no witness, let its witness be the least number $w=\langle i,m\rangle$ in column $i$ that is larger than $s$ and than every number chosen as a witness before. If $w\notin D_s$, $Q_r$ has not acted since its last initialization, $\Phi_e^{Z}(m)[s]=0$ with use $u<s$, where $Z=L_s\oplus D^{\neq i}_s$, and no number has entered $D$ at stage $s$, then enumerate $w$ into $D$ and act. Its restraint: no number $y<u$ outside column $i$ may enter or leave $D$; no number whose entry stage is below $u$ may leave $D$; and $w$ may not leave $D$. (In $Z=L_s\oplus D^{\neq i}_s$ bit $2k$ is $L_s(k)$ and bit $2k+1$ is $D^{\neq i}_s(k)$, so $Z\pref u$ depends only on $L_s\pref u$ and $D^{\neq i}_s\pref u$; the restraint is stronger than needed. Its first clause keeps $D^{\neq i}\pref u$ fixed. Since $u<s$, the numbers with entry stage below $u$ entered at earlier stages, and the second clause keeps $L\pref u$ fixed.)
\item $Q_r=H_e$. If its bit is $0$ and $\Phi_e^{D_s}(e)[s]$ converges with use $u<s$, set its bit to $1$ and act. Its restraint: no number below $u$ may enter or leave $D$.
\item $Q_r=N_{i,j}$, unfinished. For each $n<s$ such that $\Phi_i^{D_s}(n)[s]$ converges to some $v$ with use $u<s$, if there is no record $(n,v,D_s\pref u,\cdot)$ yet, make the record $(n,v,\sigma,J)$ with $\sigma=D_s\pref u$ and $J=\{\text{entry stage of }y: y<u,\ y\in D_s\}$. Then look for the earliest record $(n,v,\sigma,J)$ such that $v$ is forbidden for $(j,n)$ at stage $s$ and every $y<|\sigma|$ with $\sigma(y)=1$ is in $D_s$. If there is one, \emph{restore}: extract from $D$ every $y<|\sigma|$ with $\sigma(y)=0$ and $y\in D_s$; then act and become finished. Its restraint: no number below $|\sigma|$ may enter or leave $D$.
\end{itemize}
The sets $D_s$, $L_s$ and the records are updated as soon as a requirement acts, so later requirements at the same stage see the changes. A number never leaves $D$ at the stage at which it enters: the $P$-requirement that enters it initializes all weaker requirements, which are the requirements visited later in the stage, and a record that one of them makes at this stage has the number as a positive bit if the number is below its use. So the number that enters $D$ at stage $s$, if any, is in $D$ at the end of stage $s$, and $s\in L$ if and only if it leaves $D$ at a later stage. Entries respect the restraints of stronger requirements: a restraint forbids entries only below a bound that is smaller than the stage at which it is imposed, the witness $w$ of $P_{i,e}$ is larger than the stage at which it is chosen, and a stronger requirement that acts after $w$ is chosen initializes $P_{i,e}$ and cancels $w$.

\subsubsection{Verification}

\begin{lemma}\label{lem:s-restore}
When $N_{i,j}$ restores $D$ to $\sigma$ at stage $s$, using a record made at stage $s_0$, every number it extracts entered $D$ after the record was made (possibly later in the same stage), no extracted number is protected by a restraint of a requirement stronger than $N_{i,j}$, and afterwards $D\pref|\sigma|=\sigma$.
\end{lemma}
\begin{proof}
A number $y$ with $\sigma(y)=0$ and $y\in D_s$ was not in $D$ when the record was made, and numbers enter $D$ at most once, so $y$ entered later. Entries are made only by $P$-requirements. A stronger requirement that acts after the record was made initializes $N_{i,j}$ and cancels the record, so $y$ was entered by a weaker requirement, at a time when every restraint of a stronger requirement present at stage $s$ already existed: such restraints were imposed by actions of stronger requirements before the record was made, at stage $s_0$ or earlier, since stronger requirements are visited first. So $y$ is not a number whose entry those restraints forbid. Each of these restraints that forbids a number to leave $D$, other than the two kinds treated next, also forbids it to enter; so none of them forbids $y$ to leave $D$. A restraint that forbids extracting the numbers whose entry stages are below a use $u$ was imposed at some stage $s'>u$ before the record was made, and $y$ entered after the record was made, so at stage $s'$ or later; hence its entry stage is not below $u$. Finally a witness $w$ protected by a stronger $P$-requirement entered before the record was made, so $w$ is not extracted. The positive bits of $\sigma$ are in $D_s$ by the condition for restoring, so $D\pref|\sigma|=\sigma$ afterwards.
\end{proof}

\begin{lemma}\label{lem:s-finite}
The requirement $Q_r$ is initialized at most $2^r$ times, counting the initial state, and it acts at most $2^r$ times.
\end{lemma}
\begin{proof}
A requirement acts at most once between initializations, and it is initialized only by actions of stronger requirements. So the number $I_r$ of initializations of $Q_r$ satisfies $I_r\leq 1+\sum_{r'<r}I_{r'}$, and $I_r\leq 2^r$ by induction.
\end{proof}

\begin{lemma}\label{lem:s-lachlan}
$D$ is d.c.e., $L$ is c.e., $L\leq_T D$, and $D$ is c.e.\ in $L$.
\end{lemma}
\begin{proof}
Numbers enter and leave $D$ at most once, so $D$ is d.c.e.; $L$ is enumerated when a number leaves $D$. Given $s$, compute the number $y$ that entered at stage $s$, if any; then $s\in L$ if and only if $y\notin D$. Conversely $y\in D$ if and only if $y$ entered $D$ at some stage $s$ with $s\notin L$, which is c.e.\ in $L$.
\end{proof}

\begin{lemma}\label{lem:s-low}
$D$ is superlow.
\end{lemma}
\begin{proof}
Let $g(e,s)$ be the bit of $H_e$ at the end of stage $s$. If $H_e=Q_r$, its bit changes from $0$ to $1$ only when it acts and from $1$ to $0$ only when it is initialized, so $g(e,\cdot)$ changes at most $2^{r+1}$ times by Lemma~\ref{lem:s-finite}. After the last initialization of $H_e$, if $\Phi^D_e(e)$ converges with use $u$, then $D_s\pref u=D\pref u$ for all large $s$, since $D$ is d.c.e., and at a large stage $H_e$ sees the computation and acts unless its bit is already $1$. Once the bit is $1$, the restraint is respected by weaker requirements, which do not change $D$ below $u$, by Lemma~\ref{lem:s-restore} for restorations; and stronger requirements no longer act. So the computation is preserved and $\Phi^D_e(e)$ converges. Hence $\lim_s g(e,s)=D'(e)$, the number of changes is bounded by a computable function of $e$, and $D'\leq_{\mathrm{tt}}\emptyset'$~\cite[Proposition~1.4.4]{nies}.
\end{proof}

\begin{lemma}\label{lem:s-P}
Every $P_{i,e}$ is met. Hence $D_i\not\leq_T L\oplus\bigoplus_{k\neq i}D_k$ for every $i$.
\end{lemma}
\begin{proof}
Let $w=\langle i,m\rangle$ be the witness of $P_{i,e}$ after its last initialization. If $P_{i,e}$ acts, with use $u$, the restraint keeps $w$ in $D$ and preserves the oracle of the computation: weaker requirements respect it (Lemma~\ref{lem:s-restore} for restorations), and stronger requirements do not act. Indeed $D^{\neq i}\pref u$ changes only if a number $y<u$ outside column $i$ enters or leaves $D$, and $L\pref u$ changes only if a number whose entry stage is below $u$ leaves $D$. So $D_i(m)=D(w)=1\neq0=\Phi_e^{L\oplus D^{\neq i}}(m)$. If it never acts, $w\notin D$; and if $\Phi_e^{L\oplus D^{\neq i}}(m)=0$, it would be seen at some stage at which no stronger requirement enters a number, and $P_{i,e}$ would act, since entries by weaker requirements come later in the stage. The second claim follows, since $D^{\neq i}=\bigoplus_{k\neq i}D_k$.
\end{proof}

\begin{lemma}\label{lem:s-N}
Every $N_{i,j}$ is met.
\end{lemma}
\begin{proof}
Suppose $\Phi^D_i$ is a selector for $(P^j_n)_n$, and let $s_*$ be the stage of the last initialization of $N_{i,j}$ ($s_*=0$ if there is none). Within stage $s_*$ the initializing action comes before the visit to $N_{i,j}$, since stronger requirements are visited first; so the records of $N_{i,j}$ made at stage $s_*$ or later are never cancelled. If $N_{i,j}$ restores at stage $s_*$ or later, with a record $(n,v,\sigma,J)$, then $D\pref|\sigma|=\sigma$ is preserved from then on, as in the proof of Lemma~\ref{lem:s-low}, so $\Phi^D_i(n)=v$ with $v$ forbidden. This is impossible, so $N_{i,j}$ never restores at stage $s_*$ or later.

Using $s_*$ as finite information, $L$ computes the following function $f$: for each $n$, search through the records of $N_{i,j}$ made at stage $s_*$ or later for the earliest record $(n,v,\sigma,J)$ with $J\cap L=\emp$, and let $f(n)=v$. The computation $\Phi^D_i(n)$ on the final $D$ is recorded at some stage $s\geq s_*$, with $J$ the set of entry stages of numbers that never leave $D$; so the search ends. For the record found, no positive bit of $\sigma$ ever leaves $D$, since a positive bit with entry stage $t$ that leaves puts $t$ into $L$. If $v$ were forbidden for $(j,n)$, then at every sufficiently late stage this record would satisfy the condition for restoring, and $N_{i,j}$ would restore. So $f(n)\in P^j_n$, and $f\leq_T L$ is a selector.
\end{proof}

\begin{proof}[Proof of Lemma~\ref{lem:selectors}]
By Lemmas~\ref{lem:s-lachlan} and~\ref{lem:s-low}, $D$ is a superlow d.c.e.\ set, $L$ is c.e.\ and $L\leq_T D$. Part~(1) is Lemma~\ref{lem:s-N}.

(2) Let $W\leq_T D$ be c.e. Let $h(n)=0$ if $n\notin W$, and $h(n)=t+1$ if $n$ enters $W$ at stage $t$ of a fixed enumeration. The sequence of singletons $P_n=\{h(n)\}$ is uniformly co-c.e.: the value $t+1$ is excluded once it is known that $n$ did not enter $W$ at stage $t$, and $0$ is excluded once $n$ enters $W$. $D$ computes $h$, the only selector. By~(1), $h\leq_T L$, so $W\leq_T L$.

By Lemma~\ref{lem:s-P}, $D\not\leq_T L$. If $D$ had c.e.\ degree, then $D\equiv_T W$ for a c.e.\ $W$, and $W\leq_T L$ by~(2), a contradiction. So $\dT(D)$ is properly d.c.e. Since $D$ is c.e.\ in $L$ (Lemma~\ref{lem:s-lachlan}), $L$ is not computable, as otherwise $D$ would be c.e.

(3) For computable $S\subseteq S'$ clearly $\mathbf y_S\leq\mathbf y_{S'}$. If $i\in S\setminus S'$, then $\mathbf y_S\leq\mathbf y_{S'}$ would give $D_i\leq_T L\oplus\bigoplus_{k\neq i}D_k$, contradicting Lemma~\ref{lem:s-P}. Joins of index sets correspond to joins of degrees because the sets are computable, and $\mathbf y_\omega=\dT(L\oplus D)=\dT(D)$. For $S\neq\emp$, $L\oplus\bigoplus_{i\in S}D_i$ is d.c.e., since $\bigoplus_{i\in S}D_i$ is the intersection of the d.c.e.\ set $D$ with a computable set, and $\mathbf y_S>\dT(L)$; by~(2), $\mathbf y_S\leq\dT(D)$ is not c.e., so it is properly d.c.e.
\end{proof}

\subsection{Proof of Theorem~\ref{thm:ndr}}\label{sec:proofB}

Let $D$ and $L$ be as in Lemma~\ref{lem:selectors}, $\mathbf d=\dT(D)$ and $\mathbf x=\dT(L)$. Since $L\leq_T D$, $L'\leq_1D'$, so $L$ is superlow and in particular low. Let $\mathcal A$ be decidable with $\mathbf d\in\CatSpecd(\mathcal A)$, and let $\mathcal C$ be the decidable copy given by Lemma~\ref{lem:matcher} for $X=L$. A $D$-computable isomorphism from $\mathcal C$ onto $\mathcal A$ computes a selector for the uniformly co-c.e.\ sequence $(P^{\mathcal C,\mathcal A}_n)_{n\in\omega}$ of Section~\ref{sec:types}. By Lemma~\ref{lem:selectors}(1), $L$ computes a selector for this sequence, and by Lemma~\ref{lem:matcher} every decidable copy of $\mathcal A$ has an $L$-computable isomorphism onto $\mathcal A$. So $\mathbf x\in\CatSpecd(\mathcal A)$. The converse holds because $\mathbf x\leq\mathbf d$ and spectra are closed upwards.

Let $\mathbf e\leq\mathbf d$ with $\mathbf e\not\leq\mathbf x$. If $\mathbf e$ were the degree of decidable categoricity of some $\mathcal A$, then $\mathbf d\in\uparrow\mathbf e=\CatSpecd(\mathcal A)$, so $\mathbf x\in\CatSpecd(\mathcal A)$ and $\mathbf e\leq\mathbf x$, a contradiction. So $\mathbf e$ is not a degree of decidable categoricity. If $\mathbf e$ is d.c.e., then it is a strong degree of categoricity, so $\mathbf e\in\NDR$; here we use that every d.c.e.\ degree is a strong degree of categoricity. Fokina, Kalimullin and Miller~\cite[Theorem~3.1]{fkm} showed that every d.c.e.\ degree is a degree of categoricity, and their proof gives a pair of computable copies witnessing that it is strong~\cite[Theorem~5.9 with $m=0$, and the paragraph after Definition~6.2]{fkm}. This applies to $\mathbf e=\mathbf d$, and to the degrees $\mathbf y_{\{i\}}$ of Lemma~\ref{lem:selectors}(3), which are pairwise incomparable, properly d.c.e., not below $\mathbf x$, and superlow because they are below $\mathbf d$. Finally $\uparrow\mathbf d\in\Cat\setminus\Dec$: it is a categoricity spectrum because $\mathbf d$ is a degree of categoricity, and it is not a decidable categoricity spectrum because its least element $\mathbf d$ is not a degree of decidable categoricity. With $\Dec\subseteq\Cat$ (Lemma~\ref{lem:morley}) this gives $\Dec\subsetneq\Cat$.
\subsection{A criterion excluding decidable categoricity}\label{sec:ndr-generic}

The part of the proof of Theorem~\ref{thm:ndr} that uses Lemma~\ref{lem:selectors}(1) applies to other pairs of sets. We state it separately.

\begin{lemma}\label{lem:transfer}
Let $X$ be a low c.e.\ set and $Y\subseteq\omega$, and suppose that every uniformly co-c.e.\ sequence of subsets of $\omega$ that has a $Y$-computable selector also has an $X$-computable selector. Then $\dT(Y)\in\CatSpecd(\mathcal A)$ implies $\dT(X)\in\CatSpecd(\mathcal A)$ for every decidable structure $\mathcal A$. If moreover $Y\not\leq_T X$, then $\dT(Y)$ is not a degree of decidable categoricity; so $\dT(Y)\in\NDR$ if $\dT(Y)$ is a degree of categoricity, in particular if $\dT(Y)$ is d.c.e.
\end{lemma}
\begin{proof}
Let $\mathcal A$ be decidable with $\dT(Y)\in\CatSpecd(\mathcal A)$, and let $\mathcal C$ be the decidable copy of $\mathcal A$ given by Lemma~\ref{lem:matcher} for $X$. A $Y$-computable isomorphism from $\mathcal C$ onto $\mathcal A$ computes a selector for the uniformly co-c.e.\ sequence $(P^{\mathcal C,\mathcal A}_n)_{n\in\omega}$ of Section~\ref{sec:types}. By hypothesis $X$ computes a selector for this sequence, so by Lemma~\ref{lem:matcher} every decidable copy of $\mathcal A$ has an $X$-computable isomorphism onto $\mathcal A$, and $\dT(X)\in\CatSpecd(\mathcal A)$.

Now let $Y\not\leq_T X$. If $\dT(Y)$ were the degree of decidable categoricity of a decidable structure $\mathcal A$, then $\dT(Y)\in\CatSpecd(\mathcal A)=\uparrow\dT(Y)$, so $\dT(X)\in\uparrow\dT(Y)$ and $Y\leq_T X$, a contradiction. A d.c.e.\ degree is a degree of categoricity by~\cite[Theorem~3.1]{fkm}.
\end{proof}

The hypothesis of Lemma~\ref{lem:transfer} passes from $Y$ to every set computable from $Y$. Lemma~\ref{lem:selectors}(1) states it for $Y=D$ and $X=L$. The lemma does not assume $X\leq_T Y$; the construction in Section~\ref{sec:ndr-finite-ershov} does not give it.

A set $G\subseteq\omega$ is \emph{$1$-generic} if for every c.e.\ set $W$ of binary strings some initial segment of $G$ belongs to $W$ or has no extension in $W$~\cite[Definition~6.3.1]{soare}, and a degree is $1$-generic if it contains a $1$-generic set. There is a $1$-generic set $G\leq_T\emptyset'$~\cite[Theorem~1.8.52]{nies}.

\begin{theorem}\label{thm:ndr-below-generic}
No nonzero degree below a $1$-generic degree is a degree of decidable categoricity.
\end{theorem}
\begin{proof}
Let $G$ be $1$-generic and let $(P_n)_{n\in\omega}$ be a uniformly co-c.e.\ sequence with a $G$-computable selector $\Phi^G$. Let $W$ be the set of binary strings $\tau$ such that for some $n$ the computation $\Phi^\tau(n)$ converges, with use at most $|\tau|$, to some $v\notin P_n$. Since $\{\langle n,v\rangle:v\notin P_n\}$ is c.e., so is $W$. No initial segment of $G$ belongs to $W$, because $\Phi^G(n)\in P_n$ for every $n$. Hence some $\sigma\subset G$ has no extension in $W$. Given $n$, search for $\tau\supseteq\sigma$ such that $\Phi^\tau(n)$ converges with use at most $|\tau|$. Such $\tau$ exist since $\Phi^G(n)$ converges, and the output lies in $P_n$ since $\tau\notin W$. So $(P_n)_{n\in\omega}$ has a computable selector.

Now let $\mathbf y\neq\z$ be a degree with $\mathbf y\leq\dT(G)$, and let $Y\in\mathbf y$. A uniformly co-c.e.\ sequence with a $Y$-computable selector has a $G$-computable selector, hence a computable one. Lemma~\ref{lem:transfer} with $X=\emptyset$ shows that $\mathbf y$ is not a degree of decidable categoricity.
\end{proof}

Since every c.e.\ degree is a degree of decidable categoricity~\cite{gon11}, \cite[Theorem~2.3]{cdhm}, Theorem~\ref{thm:ndr-below-generic} implies that no $1$-generic degree bounds a nonzero c.e.\ degree. This is a theorem of Jockusch; see the remark after~\cite[Theorem~1.8.52]{nies}.

\subsection{Properly \texorpdfstring{$k$}{k}-c.e.\ degrees}\label{sec:ndr-finite-ershov}

For $k\in\omega$, a set $Y$ is \emph{$k$-c.e.}\ if $Y=\lim_sY_s$ for a computable sequence $(Y_s)_{s\in\omega}$ of sets with $Y_0=\emptyset$ in which each $Y_s(x)$ changes at most $k$ times~\cite[Definition~3.8.6]{soare}. The $1$-c.e.\ sets are the c.e.\ sets, and the $2$-c.e.\ sets are the d.c.e.\ sets. A degree is \emph{properly $k$-c.e.}\ if it contains a $k$-c.e.\ set but no $(k-1)$-c.e.\ set. For $k=2$ the following theorem is part of Theorem~\ref{thm:ndr}.

\begin{theorem}\label{thm:ndr-finite-ershov}
For every $k\geq2$ there is a superlow properly $k$-c.e.\ degree that is not a degree of decidable categoricity. For $k=2$ this degree belongs to $\NDR$.
\end{theorem}

The theorem follows from Lemma~\ref{lem:transfer} and the next lemma.

\begin{lemma}\label{lem:kce}
Let $k\geq2$. There are a superlow $k$-c.e.\ set $Y$ and a superlow c.e.\ set $L$ with the following properties.
\begin{enumerate}[label=\textup{(\arabic*)}]
\item $Y\not\leq_T L$.
\item No $(k-1)$-c.e.\ set is Turing equivalent to $Y$.
\item Whenever $Y$ computes a selector for a uniformly co-c.e.\ sequence of sets, so does $L$.
\end{enumerate}
\end{lemma}

\begin{proof}[Proof of Theorem~\ref{thm:ndr-finite-ershov}]
Let $Y$ and $L$ be as in Lemma~\ref{lem:kce}. By~(2) the degree of $Y$ is properly $k$-c.e., and it is superlow. By~(1), (3) and Lemma~\ref{lem:transfer} with $X=L$, $\dT(Y)$ is not a degree of decidable categoricity; the lemma does not require $L\leq_T Y$. For $k=2$, $\dT(Y)$ is d.c.e., so $\dT(Y)\in\NDR$ by Lemma~\ref{lem:transfer}.
\end{proof}

\subsubsection{Requirements and notation}

Fix $k\geq2$. We build $Y$ by a computable construction in which each number $x$ changes, that is, enters or leaves $Y$, at most $k$ times. Let $c_s(x)$ be the number of changes of $x$ made so far; during a stage it counts the changes made up to the current point. Since $Y_0=\emptyset$, $x\in Y_s$ if and only if $c_s(x)$ is odd. We assume that the pairing function of Section~\ref{sec:notation} satisfies $\langle x,j\rangle\geq x$ for all $x,j$, as the Cantor pairing function does, and let
\[
L=\{\langle x,j\rangle:\ 2\leq j\leq k\ \text{and}\ c_s(x)\geq j\ \text{for some } s\}.
\]
So $L$ is c.e.; it records the second and later changes of each number, but not the first.

Fix a uniformly computable family of approximations $(V^a_s)_{s\in\omega}$, $a\in\omega$, such that $V^a_0=\emptyset$, each $V^a_s(y)$ changes at most $k-1$ times, and every $(k-1)$-c.e.\ set is $V^a=\lim_sV^a_s$ for some $a$. Such a family is obtained as follows. For $a,y,s\in\omega$ let $t\leq s$ be largest such that $\varphi_a(\langle y,0\rangle),\dots,\varphi_a(\langle y,t\rangle)$ all converge within $s$ steps, take values in $\{0,1\}$, begin with the value $0$ and change at most $k-1$ times, and let $V^a_s(y)=\varphi_a(\langle y,t\rangle)$, or $V^a_s(y)=0$ if there is no such $t$. The search for $t$ is bounded, so $V^a_s(y)$ is computable from $a$, $y$ and $s$ even when $\varphi_a$ is partial. The largest such $t$ does not decrease as $s$ increases, and the values $\varphi_a(\langle y,0\rangle),\dots,\varphi_a(\langle y,t\rangle)$ begin with $0$ and change at most $k-1$ times; so $V^a_s(y)$ changes at most $k-1$ times. Every $(k-1)$-c.e.\ set has a computable approximation $(A_t)_{t\in\omega}$ that begins with $0$ and changes at most $k-1$ times on each number, so it is $V^a$ for every $a$ with $\varphi_a(\langle y,t\rangle)=A_t(y)$ for all $y$ and $t$, since then the largest such $t$ tends to infinity with $s$. As in Section~\ref{sec:dce}, $P^j_n=\{v:\langle n,v\rangle\notin W_j\}$, and $v$ is \emph{forbidden} for $(j,n)$ at stage $s$ if $\langle n,v\rangle\in W_{j,s}$. Computations at stage $s$ are run for at most $s$ steps, we write $\Phi^Z(x)[s]$ for such a computation with oracle $Z$, and we only use computations whose use is below $s$. The requirements are
\[
\begin{array}{ll}
P_e: & Y\neq\Phi_e^{L},\\[2pt]
R_{\langle a,b,c\rangle}: & Y\neq\Phi_b^{V^a}\ \text{or}\ V^a\neq\Phi_c^{Y},\\[2pt]
H_e: & \text{if }\Phi_e^{Y\oplus L}(e)\text{ converges then a computation for it is eventually preserved},\\[2pt]
N_{i,j}: & \text{if }\Phi^Y_i\text{ is a selector for }(P^j_n)_{n\in\omega},\text{ then }L\text{ computes a selector for }(P^j_n)_{n\in\omega},
\end{array}
\]
for all $a,b,c,e,i,j\in\omega$, arranged in a computable priority list $Q_0,Q_1,\dots$, in which each requirement occurs once.

A \emph{record} of $N_{i,j}$ made at stage $s$ is a quadruple $(n,v,\sigma,\gamma)$, where $\Phi_i^{Y_s}(n)[s]=v$ with use $u$, $\sigma=Y_s\pref u$, and $\gamma(x)=c_s(x)$ for $x<u$. The record is \emph{usable} at a later point if for every $x<u$ the current count $c(x)$ satisfies
\[
c(x)=\gamma(x)\ \text{ if }\gamma(x)>0,\qquad c(x)\leq1\ \text{ if }\gamma(x)=0.
\]

\subsubsection{Informal description}

A strategy for $N_{i,j}$ in isolation follows the restoration method of Section~\ref{sec:dce}. It records the computations $\Phi^{Y_s}_i(n)=v$ it observes, with the oracle string $\sigma$ and the number of changes that each $x<|\sigma|$ has made. If $v$ becomes forbidden for $(j,n)$, it \emph{restores} $Y$ to $\sigma$ and preserves the computation by restraint; then $\Phi^Y_i$ is not a selector. Changes are limited, so a restoration changes a number only if it has made exactly one change since the record, from $0$ to $1$. Hence the strategy restores only with a usable record: every $x<|\sigma|$ with a positive recorded count has not changed since the record, and every $x$ with recorded count $0$ has changed at most once since, from $0$ to $1$. The restoration changes the latter back to $0$, which is their second change. If the strategy never restores, $L$ computes a selector. For each $n$ it searches for a record that stays usable forever, and outputs its value. Whether a record stays usable forever is a finite question about $L$: $L$ shows whether a number with recorded count $j>0$ ever makes its $(j+1)$-st change, and whether a number with recorded count $0$ ever makes its second change. The value of such a record is never forbidden, since otherwise the strategy would restore. The true computation of $\Phi^Y_i(n)$ is eventually recorded with the final counts, so the search ends.

Since a first change is not recorded in $L$, a strategy for $P_e$ can diagonalize with a single change. It picks a witness $x$, waits for $\Phi_e^L(x)=0$, puts $x$ into $Y$, and restrains $L$ below the use. If first changes were recorded in $L$ as well, $L$ would compute the number of changes of each number, and hence $Y$; and this action could destroy the computation it relies on. A strategy for $H_e$ preserves a convergent computation $\Phi^{Y\oplus L}_e(e)$ once it is seen. This gives superlowness.

A strategy for $R_{\langle a,b,c\rangle}$, with $V=V^a$, $\Phi=\Phi_b$ and $\Psi=\Phi_c$, picks a witness $x$. It waits for a stage at which $\Phi^{V_s}(x)=0$ with some use $u$ and $\Psi^{Y_s}\pref u=V_s\pref u$, and lets $\eta=V_s\pref u$. It preserves $Y$ below the uses of these $\Psi$-computations, except at $x$, and puts $x$ into $Y$. Then it waits for $\Phi^{V_s}(x)=1$ and $\Psi^{Y_s}\pref u=V_s\pref u$ again. Now $V_s\pref u\neq\eta$, since $\Phi^\eta(x)=0$; let $y<u$ be a number with $V_s(y)\neq\eta(y)$. The strategy now has two computations of $\Psi^Y(y)$ with different outputs, one for each value of $Y(x)$, and it preserves both uses except at $x$. From now on, if $\Psi^Y=V$, each change of $Y(x)$ forces a change of $V(y)$. The strategy changes $Y(x)$, waits until $V_s(y)$ follows, and changes $Y(x)$ again. After $k$ changes of $Y(x)$, $V_s(y)$ has changed at least $k-1$ times and would have to change once more, which a $(k-1)$-c.e.\ approximation cannot do. Each wait ends if $Y=\Phi^V$ and $V=\Psi^Y$, so one of the two reductions fails.

The strategies are combined by finite injury. Every action initializes all weaker strategies, and every witness is fresh when it is chosen. A restoration changes only numbers that made their first change after the record was made. Such a number belongs to a weaker strategy, since an action of a stronger strategy would have initialized the restoring strategy and cancelled its records. It was chosen after every restraint of a stronger strategy that is still in force, so it lies above all of them. Since $\langle x,j\rangle\geq x$, so do its codes in $L$. A witness that has made its first change is not changed by a weaker restoration: records made earlier by weaker strategies were cancelled when it changed, and records made later show a positive count for it. So restorations injure only weaker strategies, and each strategy acts at most $k$ times between initializations.

\subsubsection{Construction}

The $P$-, $H$- and $N$-requirements act at most once and the $R$-requirements at most $k$ times between initializations. When a requirement acts, all weaker requirements are initialized. To \emph{initialize} a requirement means to cancel its witness and all its other parameters, records and restraint, to reset its bit to $0$ if it is some $H_e$, and to make it unfinished. A restraint held by a requirement is respected by all weaker requirements. A number is \emph{fresh} at stage $s$ if it is larger than $s$ and than every number chosen as a witness before. To \emph{change} $x$ means to put $x$ into $Y$ if $x\notin Y_s$ and to remove it otherwise, and to enumerate $\langle x,c_s(x)\rangle$ into $L$ if the new count $c_s(x)$ is at least $2$. The sets $Y_s$ and $L_s$, the counts and the records are updated as soon as a requirement acts.

At stage $s\geq1$ visit $Q_0,\dots,Q_{s-1}$ in this order. Let $Q_r$ be visited.
\begin{itemize}
\item $Q_r=P_e$. If it has no witness, give it a fresh witness $x$. If $P_e$ has not acted since its last initialization and $\Phi_e^{L_s}(x)[s]=0$ with use $u<s$, change $x$ and act. Its restraint: no number below $u$ may change, and $x$ may not change.
\item $Q_r=R_{\langle a,b,c\rangle}$. Write $V_s=V^a_s$, $\Phi=\Phi_b$ and $\Psi=\Phi_c$. If it has no witness, give it a fresh witness $x$. Let $m=c_s(x)$.
\begin{itemize}
\item If $m=0$, $\Phi^{V_s}(x)[s]=0$ with use $u<s$, and $\Psi^{Y_s}(z)[s]=V_s(z)$ with use below $s$ for every $z<u$, let $\eta=V_s\pref u$, let $w$ be the largest of these uses ($w=0$ if $u=0$), change $x$ and act. Its restraint: no number below $w$ other than $x$ may change.
\item If $m=1$, $\Phi^{V_s}(x)[s]=1$ and $\Psi^{Y_s}(z)[s]=V_s(z)$ with use below $s$ for every $z<u$, let $y$ be the least $z<u$ with $V_s(z)\neq\eta(z)$, let $w'$ be the use of $\Psi^{Y_s}(y)[s]$, change $x$ and act. Such $z$ exists: $\Phi^{\eta}(x)$ converges to $0$ within $s$ steps with use $u$, so $V_s\pref u\neq\eta$. Its restraint: no number below $\max(w,w')$ other than $x$ may change.
\item If $2\leq m<k$, and $V_s(y)=\eta(y)$ with $m$ even or $V_s(y)=1-\eta(y)$ with $m$ odd, change $x$ and act. Its restraint is unchanged.
\item If $m=k$, do nothing.
\end{itemize}
\item $Q_r=H_e$. If its bit is $0$ and $\Phi_e^{Y_s\oplus L_s}(e)[s]$ converges with use $u<s$, set its bit to $1$ and act. Its restraint: no number below $u$ may change.
\item $Q_r=N_{i,j}$, unfinished. For each $n<s$ such that $\Phi_i^{Y_s}(n)[s]$ converges, with use below $s$, make the record of this computation, unless $N_{i,j}$ already has this record, with the same counts. Then look for the earliest record $(n,v,\sigma,\gamma)$ such that $v$ is forbidden for $(j,n)$ at stage $s$ and the record is usable. If there is one, \emph{restore}: change every $x<|\sigma|$ with $\gamma(x)=0$ and $c_s(x)=1$; then act and become finished. Its restraint: no number below $|\sigma|$ may change.
\end{itemize}

\subsubsection{Verification}

The bound of a restraint is the number below which it forbids changes ($u$, $w$, $\max(w,w')$ or $|\sigma|$); it is less than the stage at which the restraint is imposed. A witness held by a requirement is changed by that requirement only while it holds it, and only by its own actions.

\begin{lemma}\label{lem:k-restore}
Let $N_{i,j}$ restore at stage $s$ using a record $(n,v,\sigma,\gamma)$. Every number $x$ it changes has $\gamma(x)=0$ and $c_s(x)=1$ before the restoration, made its first change after the record was made, and was then the witness of a requirement weaker than $N_{i,j}$. Moreover $x$ is larger than the bound of every restraint held at stage $s$ by a requirement stronger than $N_{i,j}$. Afterwards $Y\pref|\sigma|=\sigma$.
\end{lemma}
\begin{proof}
The first statement holds by the definition of a restoration. A number of count $0$ is changed only by the requirement holding it as its witness, since restorations change only numbers of count $1$. So $x$ made its first change after the record was made, in an action of a requirement $Q$ that held $x$ as its witness. If $Q$ were stronger than $N_{i,j}$, this action would have initialized $N_{i,j}$ and cancelled the record. So $Q$ is weaker.

Let $Q'$ be stronger than $N_{i,j}$ and hold a restraint at stage $s$. The restraint was imposed by an action of $Q'$ before the record was made, since a later action of $Q'$ would have initialized $N_{i,j}$. If this action came after $x$ was chosen, it initialized $Q$, which is weaker than $Q'$, and $Q$ did not hold $x$ afterwards. So $x$ was chosen after the restraint was imposed. Being fresh, $x$ is larger than the stage of that action, and hence larger than the bound of the restraint.

Finally let $x<|\sigma|$. Since the record is usable, $c_s(x)=\gamma(x)$ if $\gamma(x)>0$, and $c_s(x)\leq1$ if $\gamma(x)=0$. After the restoration $c_s(x)$ and $\gamma(x)$ have the same parity in both cases, so $Y_s(x)=\sigma(x)$.
\end{proof}

\begin{lemma}\label{lem:k-changes}
Each number changes at most $k$ times, so $Y$ is $k$-c.e.\ and $L$ is c.e. Let $x$ be the witness of a requirement $Q$. After the first change of $x$, no restoration of a requirement weaker than $Q$ changes $x$.
\end{lemma}
\begin{proof}
A $P$-requirement changes its witness at most once and an $R$-requirement at most $k$ times, and an initialized requirement never changes its former witness again. A restoration changes a number from count $1$ to count $2$. By Lemma~\ref{lem:k-restore}, the requirement holding this number at its first change is weaker than the restoring requirement, so the restoration initializes it, and it does not change the number again. No later restoration changes it either, since its count is $2$. So each number changes at most $\max(k,2)=k$ times.

For the last statement let $N$ be weaker than $Q$. The records made by $N$ before the first change of $x$ were cancelled by the action of $Q$ that made this change. A record made later with $x$ below its use has $\gamma(x)\geq1$, and restorations change only numbers $z$ with $\gamma(z)=0$.
\end{proof}

\begin{lemma}\label{lem:k-finite}
The requirement $Q_r$ is initialized at most $(k+1)^r$ times, counting the initial state, and acts at most $k(k+1)^r$ times.
\end{lemma}
\begin{proof}
A requirement acts at most $k$ times between initializations, and it is initialized only by actions of stronger requirements. So the number $I_r$ of initializations of $Q_r$ satisfies $I_r\leq1+\sum_{r'<r}kI_{r'}$. By induction $I_r\leq1+\sum_{r'<r}k(k+1)^{r'}=(k+1)^r$.
\end{proof}

\begin{lemma}\label{lem:k-respect}
While a requirement $Q$ holds a restraint, a change forbidden by it is made only by an action of a requirement stronger than $Q$, and this action initializes $Q$.
\end{lemma}
\begin{proof}
Let the restraint be imposed by an action of $Q$, with bound $u$. Every witness chosen after this action is fresh, hence larger than $u$. A requirement weaker than $Q$ that held a witness before the action was initialized by it, and does not change its former witness again. By Lemma~\ref{lem:k-restore}, a restoration of a requirement weaker than $Q$ changes only numbers larger than $u$. So weaker requirements change no number below $u$. The witness that a $P$-requirement protects has made its first change, so by Lemma~\ref{lem:k-changes} no weaker restoration changes it. Finally $Q$ itself changes only its own witness, and only an $R$-requirement does so after imposing a restraint, which exempts its witness.
\end{proof}

\begin{lemma}\label{lem:k-low}
$Y\oplus L$ is superlow. Hence $Y$ and $L$ are superlow.
\end{lemma}
\begin{proof}
Let $g(e,s)$ be the bit of $H_e$ at the end of stage $s$. If $H_e=Q_r$, its bit changes from $0$ to $1$ only when it acts and from $1$ to $0$ only when it is initialized, so $g(e,\cdot)$ changes at most $2(k+1)^r$ times by Lemma~\ref{lem:k-finite}. Consider $H_e$ after its last initialization. If $\Phi_e^{Y\oplus L}(e)$ converges with use $u$, then $Y_s\pref u=Y\pref u$ and $L_s\pref u=L\pref u$ from some stage on, since $Y$ is $k$-c.e.\ and $L$ is c.e. At a later stage $H_e$ sees the computation and acts, unless its bit is already $1$. Once its bit is $1$, no number below its use $u'$ changes, by Lemma~\ref{lem:k-respect} and because stronger requirements no longer act. A code $\langle x,j\rangle<u'$ has $x<u'$, so $Y\pref u'$ and $L\pref u'$ do not change, the computation that $H_e$ saw is preserved, and $\Phi_e^{Y\oplus L}(e)$ converges. Hence $\lim_sg(e,s)=(Y\oplus L)'(e)$ with a computably bounded number of changes, and $(Y\oplus L)'\leq_{\mathrm{tt}}\emptyset'$~\cite[Proposition~1.4.4]{nies}.
\end{proof}

\begin{lemma}\label{lem:k-P}
Every $P_e$ is met.
\end{lemma}
\begin{proof}
Let $x$ be the witness of $P_e$ after its last initialization. Suppose $P_e$ acts at stage $s$, with use $u$. By Lemma~\ref{lem:k-respect}, and since stronger requirements no longer act, neither $x$ nor any number below $u$ changes afterwards. Codes in $L$ below $u$ belong to numbers below $u$, and the action itself made the first change of $x$, which adds nothing to $L$. So $L\pref u=L_s\pref u$, and $\Phi_e^L(x)=0\neq1=Y(x)$. Suppose instead $P_e$ never acts after its last initialization. Then $x$ never changes, since it has count $0$ and restorations change only numbers of count $1$; so $Y(x)=0$. If $\Phi_e^L(x)=0$, then, as $L$ is c.e., $\Phi_e^{L_s}(x)[s]=0$ with use below $s$ at all large stages $s$, and $P_e$ would act. So $\Phi_e^L(x)\neq0=Y(x)$.
\end{proof}

\begin{lemma}\label{lem:k-R}
Every $R_{\langle a,b,c\rangle}$ is met.
\end{lemma}
\begin{proof}
Write $R=R_{\langle a,b,c\rangle}$, $V=V^a$, $\Phi=\Phi_b$ and $\Psi=\Phi_c$, and suppose that $Y=\Phi^V$ and $V=\Psi^Y$. Let $x$ be the witness of $R$ after its last initialization. Then $x$ is changed only by $R$. Indeed, a restoration of a stronger requirement would initialize $R$; before its first change $x$ has count $0$, which restorations do not change; and after it, weaker restorations do not change $x$ by Lemma~\ref{lem:k-changes}. By Lemma~\ref{lem:k-respect}, the restraints of $R$ are kept from then on. We show that the count $c(x)$ reaches $k$, and derive a contradiction.

Suppose $c_s(x)=0$ for all large $s$. Then $Y(x)=0$, so $\Phi^V(x)=0$ with some use $u_0$, and $\Psi^Y(z)=V(z)$ for $z<u_0$. At every large stage $s$, $V_s\pref u_0=V\pref u_0$, $Y_s$ agrees with $Y$ below the uses of $\Psi^Y(z)$ for $z<u_0$, and these computations converge within $s$ steps. So the condition for $m=0$ holds and $R$ acts, a contradiction. Let $s_1$ be the stage of the first change, with parameters $u$, $\eta$ and $w$. Suppose $c_s(x)=1$ for all large $s$. Then $Y(x)=1$, so $\Phi^V(x)=1$, and $\Psi^Y\pref u=V\pref u$. As before, the condition for $m=1$ holds at every large stage, and $R$ acts, a contradiction. Let $s_2$ be the stage of the second change, with parameters $y$ and $w'$.

Let $p(m)=\eta(y)$ for even $m$ and $p(m)=1-\eta(y)$ for odd $m$. At stage $s_1$, before $x$ changed, $\Psi^{Y_{s_1}}(y)[s_1]=\eta(y)$ with use at most $w$, and $Y_{s_1}(x)=0$. At stage $s_2$, before $x$ changed, $\Psi^{Y_{s_2}}(y)[s_2]=V_{s_2}(y)=1-\eta(y)$ with use $w'$, and $Y_{s_2}(x)=1$. After $s_1$ no number below $w$ other than $x$ changes, and after $s_2$ no number below $\max(w,w')$ other than $x$ changes. So from stage $s_2$ on, $\Psi^Y(y)$ is computed by the first computation when $Y(x)=0$ and by the second when $Y(x)=1$; that is, $\Psi^Y(y)=p(c(x))$. Since the count of $x$ eventually stops changing, $V(y)=\Psi^Y(y)=p(m^*)$ for its final value $m^*$. If $2\leq m^*<k$, then $V_s(y)=p(m^*)$ at all large stages, the condition for $m=m^*$ holds, and $R$ acts, a contradiction. So $m^*=k$.

Let $s_m$ be the stage of the $m$-th change of $x$, for $1\leq m\leq k$. Then $V_{s_m}(y)=p(m-1)$: for $m=1$ since $V_{s_1}\pref u=\eta$, for $m=2$ as shown, and for $m\geq3$ by the condition for $m-1$. Since $p(m-2)\neq p(m-1)$, $V_s(y)$ changes in each of the intervals $(s_{m-1},s_m]$ for $2\leq m\leq k$. After $s_k$, $V(y)=p(k)\neq p(k-1)=V_{s_k}(y)$, so $V_s(y)$ changes once more. This gives at least $k$ changes of $V_s(y)$, contrary to the choice of $(V^a_s)_{s\in\omega}$.
\end{proof}

\begin{lemma}\label{lem:k-N}
Every $N_{i,j}$ is met.
\end{lemma}
\begin{proof}
Suppose $\Phi^Y_i$ is a selector for $(P^j_n)_n$, and let $s_*$ be the stage of the last initialization of $N_{i,j}$ ($s_*=0$ if there is none). Within stage $s_*$ the initializing action comes before the visit to $N_{i,j}$, since stronger requirements are visited first; so the records of $N_{i,j}$ made at stage $s_*$ or later are never cancelled. Suppose $N_{i,j}$ restores at stage $s_*$ or later, with a record $(n,v,\sigma,\gamma)$. Then $Y\pref|\sigma|=\sigma$ afterwards by Lemma~\ref{lem:k-restore}. No number below $|\sigma|$ changes again, by Lemma~\ref{lem:k-respect} and because stronger requirements no longer act. So $\Phi^Y_i(n)=v$ with $v$ forbidden. This is impossible, so $N_{i,j}$ never restores after its last initialization.

Counts only increase. So a record $(n,v,\sigma,\gamma)$ is usable at every later point if and only if, for each $x<|\sigma|$: $\gamma(x)=k$; or $0<\gamma(x)<k$ and $\langle x,\gamma(x)+1\rangle\notin L$; or $\gamma(x)=0$ and $\langle x,2\rangle\notin L$. Thus $L$ decides whether a given record is usable at every later point. Using $s_*$ as finite information, $L$ computes the following function $f$: for each $n$, search through the records of $N_{i,j}$ made at stage $s_*$ or later for the earliest record $(n,v,\sigma,\gamma)$ that is usable at every later point, and let $f(n)=v$.

The search ends. Let $u$ be the use of $\Phi^Y_i(n)$, and let $s\geq s_*$ be a stage larger than $n$, than the index $r$ with $N_{i,j}=Q_r$ and than $u$ such that no number below $u$ changes at stage $s$ or later and $\Phi^Y_i(n)$ converges within $s$ steps. Then $\Phi^{Y_s}_i(n)[s]=\Phi^Y_i(n)$ with use $u$ when $N_{i,j}$ is visited at stage $s$, and at the end of this visit $N_{i,j}$ has the record $(n,\Phi^Y_i(n),Y\pref u,\gamma)$ in which $\gamma(x)$ is the final count of $x$, and this record is usable at every later point. Let $(n,v,\sigma,\gamma)$ be the record found by the search. If $v$ were forbidden for $(j,n)$, then at every sufficiently late stage this record would be usable with a forbidden value, and $N_{i,j}$ would restore. So $f(n)\in P^j_n$, and $f\leq_T L$ is a selector.
\end{proof}

\begin{proof}[Proof of Lemma~\ref{lem:kce}]
By Lemmas~\ref{lem:k-changes} and~\ref{lem:k-low}, $Y$ is a superlow $k$-c.e.\ set and $L$ is a superlow c.e.\ set. Part~(1) is Lemma~\ref{lem:k-P}. Part~(2) is Lemma~\ref{lem:k-R}, since every $(k-1)$-c.e.\ set is some $V^a$. Part~(3) is Lemma~\ref{lem:k-N}.
\end{proof}

\subsection{Two degrees in \texorpdfstring{$\NDR$}{NDR} with a c.e.\ join}\label{sec:ndr-join}

The degrees $\mathbf y_S$ of Lemma~\ref{lem:selectors}(3), for nonempty computable $S$, belong to $\NDR$ by Theorem~\ref{thm:ndr}, since they are d.c.e., $\mathbf y_S\leq\mathbf d$ and $\mathbf y_S\not\leq\mathbf x$, and so do their joins, since $\mathbf y_S\vee\mathbf y_{S'}=\mathbf y_{S\cup S'}$. Nevertheless $\NDR$ is not closed under joins.

\begin{theorem}\label{thm:ndr-not-join-closed}
There are incomparable superlow properly d.c.e.\ degrees in $\NDR$ whose join is a superlow c.e.\ degree. Hence $\NDR$ is not closed under joins.
\end{theorem}

For c.e.\ sets $E_0,F_0,E_1,F_1$ with $F_0\subseteq E_0$ and $F_1\subseteq E_1$ let, for $i\in\{0,1\}$,
\[
A_i=E_i\setminus F_i,\qquad Y_i=A_i\oplus(E_{1-i}\oplus F_{1-i}),\qquad L_i=F_i\oplus(E_{1-i}\oplus F_{1-i}),
\]
and let $E=(E_0\oplus F_0)\oplus(E_1\oplus F_1)$.
Each $Y_i$ is d.c.e., and $L_i$ and $E$ are c.e. The sets $E_1,F_1$ are computable from $Y_0$ and $E_0,F_0$ from $Y_1$, and $A_i=E_i\setminus F_i$; so $Y_0\oplus Y_1\equiv_TE$.

\begin{lemma}\label{lem:join}
There are c.e.\ sets $E_0,F_0,E_1,F_1$ with $F_0\subseteq E_0$, $F_1\subseteq E_1$ and $E$ superlow such that for $i\in\{0,1\}$:
\begin{enumerate}[label=\textup{(\arabic*)}]
\item $Y_i\not\leq_T L_i$;
\item whenever $Y_i$ computes a selector for a uniformly co-c.e.\ sequence of sets, so does $L_i$.
\end{enumerate}
\end{lemma}

\begin{proof}[Proof of Theorem~\ref{thm:ndr-not-join-closed}]
Let the sets be as in Lemma~\ref{lem:join}, and let $\mathbf y_i=\dT(Y_i)$. Then $\mathbf y_0\vee\mathbf y_1=\dT(E)$ is a superlow c.e.\ degree. The sets $Y_i$ and $L_i$ are computable from $E$, so they are superlow. By~(1), (2) and Lemma~\ref{lem:transfer} with $X=L_i$, $\mathbf y_i\in\NDR$, since $Y_i$ is d.c.e. If $Y_i\equiv_T W$ for a c.e.\ set $W$, then $Y_i$ computes the function $h$ defined from $W$ in the proof of Lemma~\ref{lem:selectors}(2), which is the only selector for a uniformly co-c.e.\ sequence of singletons; so $h\leq_T L_i$ by~(2), and $Y_i\leq_T W\leq_T L_i$, contrary to~(1). So $\mathbf y_i$ is not c.e., and it is properly d.c.e. If $\mathbf y_0\leq\mathbf y_1$, then $\mathbf y_1=\mathbf y_0\vee\mathbf y_1$ would be c.e.; so, by symmetry, $\mathbf y_0$ and $\mathbf y_1$ are incomparable. Finally $\mathbf y_0\vee\mathbf y_1$ is c.e., so it is a degree of decidable categoricity~\cite{gon11}, \cite[Theorem~2.3]{cdhm}, and not in $\NDR$.
\end{proof}

\subsubsection{Requirements and notation}

We build $E_0,F_0,E_1,F_1$ by a computable construction. Numbers are used as witnesses, and each witness is assigned a side $i\in\{0,1\}$ when it is chosen. A witness $x$ of side $i$ \emph{enters} when it is enumerated into $E_i$, and so into $A_i$; it is \emph{extracted} when it is enumerated into $F_i$, and so leaves $A_i$. No other numbers enter these sets. In $Y_i$ the bit $A_i(x)$ is bit $2x$, and $E_{1-i}(x)$ and $F_{1-i}(x)$ are bits $4x+1$ and $4x+3$. In $L_i$ the bit $F_i(x)$ is bit $2x$, and $E_{1-i}(x)$ and $F_{1-i}(x)$ are the same bits as in $Y_i$. In $E$ the four bits of $x$ are bits $4x,4x+1,4x+2,4x+3$. Hence:
\begin{enumerate}[label=(J\arabic*)]
\item\label{J1} The entry or the extraction of $x$ changes $Y_0$, $Y_1$, $L_0$, $L_1$ and $E$ only at bits $\geq x$.
\item\label{J2} The entry of a witness of side $i$ does not change $L_i$, and its extraction changes $Y_i$ only at bit $2x$. The odd bits of $Y_i$ and $L_i$ coincide.
\end{enumerate}
Let $P^j_n$ and forbidden values be as in Section~\ref{sec:ndr-finite-ershov}, with the same conventions on computations. The requirements are
\[
\begin{array}{ll}
P^i_e: & Y_i\neq\Phi_e^{L_i},\\[2pt]
H_e: & \text{if }\Phi_e^{E}(e)\text{ converges then a computation for it is eventually preserved},\\[2pt]
N^i_{a,j}: & \text{if }\Phi^{Y_i}_a\text{ is a selector for }(P^j_n)_{n\in\omega},\text{ then }L_i\text{ computes a selector for }(P^j_n)_{n\in\omega},
\end{array}
\]
for $i\in\{0,1\}$ and all $a,e,j\in\omega$, arranged in a computable priority list $Q_0,Q_1,\dots$ as before. A \emph{record} of $N^i_{a,j}$ made at stage $s$ is a triple $(n,v,\sigma)$, where $\Phi_a^{Y_{i,s}}(n)[s]=v$ with use $u$ and $\sigma=Y_{i,s}\pref u$. It is \emph{usable} at a later point if $Y_i$ agrees with $\sigma$ at all odd bits below $u$, and every $x$ with $2x<u$ and $\sigma(2x)=1$ is still in $A_i$.

\subsubsection{Informal description}

We want two d.c.e.\ sets $Y_0,Y_1$ whose join has c.e.\ degree, such that each $Y_i$ has the property of Lemma~\ref{lem:transfer} with respect to a low c.e.\ set $L_i$ with $Y_i\not\leq_T L_i$. Each $Y_i$ is built around a d.c.e.\ set $A_i=E_i\setminus F_i$, where $E_i$ is the c.e.\ set of numbers that have entered $A_i$ and $F_i$ the c.e.\ set of numbers that have been extracted from it. Taking $Y_i=A_i$ would not work, since $A_0\oplus A_1$ need not have c.e.\ degree. Instead $E_{1-i}$ and $F_{1-i}$ are part of $Y_i$. Then $Y_0\oplus Y_1$ computes all four c.e.\ sets, hence $A_0$ and $A_1$, and has the degree of the c.e.\ set $E$.

A strategy for $N^i_{a,j}$ in isolation records computations from $Y_i$, and restores $Y_i$ to a recorded string when the output becomes forbidden. To restore, it extracts the witnesses that entered $A_i$ after the record was made. These extractions are enumerated into $F_i$, which is part of $Y_{1-i}$ and of $L_i$ but not of $Y_i$; so they restore $Y_i$ exactly. The sets $E_{1-i},F_{1-i}$ inside $Y_i$ are c.e.\ and cannot be restored. So a record is usable only while they agree with it below its use, and while the witnesses it saw in $A_i$ are still there. If the strategy never restores, $L_i$ computes a selector by searching for a record that stays usable forever. This $L_i$ can decide, because $E_{1-i}$ and $F_{1-i}$ are part of $L_i$, and $F_i$ shows whether a witness is ever extracted.

A strategy for $P^i_e$ picks a witness $x$ of side $i$, waits for $\Phi_e^{L_i}(2x)=0$, and lets $x$ enter. The entry enumerates $x$ into $E_i$, which is not part of $L_i$, so the computation is not disturbed. If $E_i$ were part of $L_i$, then $L_i$ would compute $A_i=E_i\setminus F_i$, and hence $Y_i$. The strategy restrains the numbers below its use. A strategy for $H_e$ preserves computations from $E$ and gives superlowness.

The strategies are combined by finite injury, as in Section~\ref{sec:ndr-finite-ershov}. A restoration extracts only witnesses that entered after its record was made. They belong to weaker strategies and were chosen after every restraint of a stronger strategy that is still in force, so they lie above all of them, and so do the bits that their extraction changes.

\subsubsection{Construction}

Each requirement acts at most once between initializations, and when it acts, all weaker requirements are initialized. Initialization, restraints and fresh numbers are as in Section~\ref{sec:ndr-finite-ershov}. The sets and the records are updated as soon as a requirement acts. At stage $s\geq1$ visit $Q_0,\dots,Q_{s-1}$ in this order. Let $Q_r$ be visited.
\begin{itemize}
\item $Q_r=P^i_e$. If it has no witness, give it a fresh witness $x$ of side $i$. If $P^i_e$ has not acted since its last initialization and $\Phi_e^{L_{i,s}}(2x)[s]=0$ with use $u<s$, let $x$ enter and act. Its restraint: no number below $u$ may enter or be extracted, and $x$ may not be extracted.
\item $Q_r=H_e$. If its bit is $0$ and $\Phi_e^{E_s}(e)[s]$ converges with use $u<s$, set its bit to $1$ and act. Its restraint: no number below $u$ may enter or be extracted.
\item $Q_r=N^i_{a,j}$, unfinished. For each $n<s$ such that $\Phi_a^{Y_{i,s}}(n)[s]$ converges, with use below $s$, make the record of this computation, unless $N^i_{a,j}$ already has this record. Then look for the earliest record $(n,v,\sigma)$ such that $v$ is forbidden for $(j,n)$ at stage $s$ and the record is usable. If there is one, \emph{restore}: extract every $x$ with $2x<|\sigma|$, $\sigma(2x)=0$ and $x\in A_{i,s}$; then act and become finished. Its restraint: no number below $|\sigma|$ may enter or be extracted.
\end{itemize}

\subsubsection{Verification}

A witness enters only when its requirement acts, and it is extracted only by a restoration, which extracts only elements of $A_{i,s}$. So each witness enters at most once and is extracted at most once, after it has entered; hence $F_i\subseteq E_i$ and $A_i=E_i\setminus F_i$.

\begin{lemma}\label{lem:j-restore}
Let $N^i_{a,j}$ restore at stage $s$ using a record $(n,v,\sigma)$. Every $x$ it extracts entered after the record was made, as the witness of a requirement weaker than $N^i_{a,j}$. It is larger than the bound of every restraint held at stage $s$ by a requirement stronger than $N^i_{a,j}$. Afterwards $Y_i\pref|\sigma|=\sigma$.
\end{lemma}
\begin{proof}
Since $\sigma(2x)=0$ and $x\in A_{i,s}$, $x$ entered after the record was made. That $x$ entered as the witness of a weaker requirement, and the second statement, follow as in the proof of Lemma~\ref{lem:k-restore}, with the entry of $x$ in place of its first change. By~\ref{J2} the extractions do not change $Y_i$ at odd bits. Since the record is usable, $Y_i$ agrees with $\sigma$ at the odd bits below $|\sigma|$ and at the bits $2x$ with $\sigma(2x)=1$. After the restoration it also agrees at the bits $2x<|\sigma|$ with $\sigma(2x)=0$.
\end{proof}

\begin{lemma}\label{lem:j-finite}
The requirement $Q_r$ is initialized at most $2^r$ times, counting the initial state, and acts at most $2^r$ times. While a requirement $Q$ holds a restraint, a number that it forbids to enter or to be extracted does so only by an action of a requirement stronger than $Q$, which initializes $Q$.
\end{lemma}
\begin{proof}
The first statement is proved as Lemma~\ref{lem:s-finite}. For the second, let the restraint have bound $u$. As in the proof of Lemma~\ref{lem:k-respect}, the witnesses that weaker requirements choose after the restraint is imposed are larger than $u$. The witnesses they held before were given up at the initialization and never enter later. By Lemma~\ref{lem:j-restore}, weaker restorations extract only numbers larger than $u$. The witness $x$ protected by a $P$-requirement has entered. Records of weaker requirements made before its entry were cancelled by the action that let it enter. If $x$ has side $i'$, a record of a weaker requirement $N^{i'}_{a',j'}$ made later with $2x$ below its use has $\sigma(2x)=1$, and restorations extract only numbers $z$ with $\sigma(2z)=0$; a restoration of a requirement $N^{1-i'}_{a',j'}$ extracts only elements of $A_{1-i'}$, which does not contain $x$.
\end{proof}

\begin{lemma}\label{lem:j-low}
$E$ is superlow.
\end{lemma}
\begin{proof}
As in the proof of Lemma~\ref{lem:k-low}, with $E$ in place of $Y\oplus L$ and Lemma~\ref{lem:j-finite} in place of Lemmas~\ref{lem:k-finite} and~\ref{lem:k-respect}. Once the bit of $H_e$ is $1$ after its last initialization, no number below its use $u$ enters or is extracted, so $E\pref u$ does not change by~\ref{J1}.
\end{proof}

\begin{lemma}\label{lem:j-P}
Every $P^i_e$ is met.
\end{lemma}
\begin{proof}
Let $x$ be the witness of $P^i_e$ after its last initialization. Suppose $P^i_e$ acts at stage $s$ with use $u$. By Lemma~\ref{lem:j-finite}, and since stronger requirements no longer act, $x$ is never extracted and no number below $u$ enters or is extracted afterwards. By~\ref{J1} and~\ref{J2}, $L_i\pref u$ is changed neither by the entry of $x$ nor afterwards. So $\Phi_e^{L_i}(2x)=0\neq1=Y_i(2x)$. Suppose instead $P^i_e$ never acts after its last initialization. Then $x$ never enters, and $Y_i(2x)=0$. If $\Phi_e^{L_i}(2x)=0$, then $P^i_e$ would act at a large stage, as $L_i$ is c.e.
\end{proof}

\begin{lemma}\label{lem:j-N}
Every $N^i_{a,j}$ is met.
\end{lemma}
\begin{proof}
Suppose $\Phi^{Y_i}_a$ is a selector for $(P^j_n)_n$. As in the proof of Lemma~\ref{lem:k-N}, with Lemmas~\ref{lem:j-restore} and~\ref{lem:j-finite}, $N^i_{a,j}$ never restores after its last initialization, at stage $s_*$, and its records made at stage $s_*$ or later are never cancelled. The sets $E_{1-i}$, $F_{1-i}$ and $F_i$ only grow, and the odd bits of $Y_i$ carry $E_{1-i}\oplus F_{1-i}$, which is also the odd part of $L_i$. So a record $(n,v,\sigma)$ is usable at every later point if and only if $L_i$ agrees with $\sigma$ at the odd bits below $|\sigma|$, and $L_i(2x)=0$, that is $x\notin F_i$, for every $x$ with $2x<|\sigma|$ and $\sigma(2x)=1$. So $L_i$ decides this. Using $s_*$, $L_i$ computes $f(n)$ as the value of the earliest record $(n,v,\sigma)$ of $N^i_{a,j}$ made at stage $s_*$ or later that is usable at every later point. Let $u$ be the use of $\Phi_a^{Y_i}(n)$. At a sufficiently late stage $N^i_{a,j}$ has the record $(n,\Phi^{Y_i}_a(n),Y_i\pref u)$, which is usable at every later point, so the search ends. A record found by the search cannot have a forbidden value, since otherwise $N^i_{a,j}$ would restore. So $f\leq_TL_i$ is a selector.
\end{proof}

\begin{proof}[Proof of Lemma~\ref{lem:join}]
The sets $E_i$ and $F_i$ are c.e.\ and $F_i\subseteq E_i$. The set $E$ is superlow by Lemma~\ref{lem:j-low}. Part~(1) is Lemma~\ref{lem:j-P} and part~(2) is Lemma~\ref{lem:j-N}.
\end{proof}

\section{Bi-embeddable categoricity spectra}\label{sec:trees}

This section proves Theorem~\ref{thm:C} and Corollary~\ref{cor:D}. One direction of Theorem~\ref{thm:C}(i) is Lemma~\ref{lem:forest-upper}.

\begin{theorem}\label{thm:bi}
For every uniformly computable sequence of trees $(T_n)_{n\in\omega}$ there is a computable structure $\mathcal M$ in a finite language with
\[
\CatSpecb(\mathcal M)=\bigcap_{\{n:[T_n]\neq\emp\}}\pj{T_n}.
\]
Consequently the members of $\Bi$ are exactly the classes~\eqref{eq:forest}, and $\Cat\subseteq\Bi$.
\end{theorem}

The second sentence follows from the first and Lemma~\ref{lem:forest-upper}. To motivate the structure, recall why a categoricity spectrum given by Lemma~\ref{lem:pointed} needs only finitely many paths for each copy: the named point of a copy corresponds to a point $(F,\emp)$ with $F$ finite. Here the analogous finite datum is a translation by an integer vector of finite support. The structure has, for each $n$, a successor chain of indices; over the first index of the chain sits an unmarked infinite chain, and over every later index a marked copy of a tree $U_n$ whose paths code paths through $T_n$. The marker names all nodes of its copy, so marked copies are matched by names without any oracle. An embedding acts on the indices by translation along a vector. Shifting coordinate $n$ forward moves the unmarked chain into a marked copy of $U_n$, which requires a path through $T_n$; a sibling can shift only finitely many coordinates, and must shift coordinate $n$ when the unmarked chain over $n$ has been deleted.

\subsection{The structure}

Fix $(T_n)$, and replace each $T_n$ by $T_n\cup\{\emp\}$; this does not change $[T_n]$. Let
\[
U_n=\{(\sigma,\tau):\ \sigma\in T_n,\ \tau\in\omega^{<\omega},\ |\sigma|=|\tau|\},
\]
with parent function $\pi_n(\sigma,\tau)=(\sigma\pref(|\sigma|-1),\tau\pref(|\tau|-1))$ for $|\sigma|>0$ and $\pi_n(\emp,\emp)=(\emp,\emp)$. Every node of $U_n$ reaches the root $(\emp,\emp)$ after finitely many applications of $\pi_n$, and the paths through $U_n$ starting at the root project onto paths through $T_n$. The trees $U_n$ are uniformly computable. Let $u_{n,j}$ be the pair coded by $j$ if it belongs to $U_n$, and the root $(\emp,\emp)$ otherwise; so $j\mapsto u_{n,j}$ maps $\omega$ onto $U_n$, with repetitions.

The structure $\mathcal M$ has five disjoint sorts, given by unary relations:
\begin{itemize}
\item numbers $\omega$, with the constant $0$ and the successor function $\mathrm{s}$;
\item vectors: the functions $v\colon\omega\to\mathbb Z$ of finite support, with the functions $\mathrm{add}(v,m)=v+\one_m$ and $\mathrm{sub}(v,m)=v-\one_m$ for numbers $m$, where $\one_m$ is the unit vector at $m$;
\item indices $\iota_{n,k}$ ($n,k\in\omega$), with the function $\mathrm{s}'(\iota_{n,k})=\iota_{n,k+1}$, the function $\mathrm{num}(\iota_{n,k})=n$, and the relation $\mathrm{R}(v,\iota_{n,k})\Leftrightarrow v(n)=k$;
\item nodes: chain nodes $c_{n,k}$ ($n,k\in\omega$) and tree nodes $x_{n,k,u}$ ($n\in\omega$, $k\geq1$, $u\in U_n$), with the function $\mathrm{ind}(c_{n,k})=\iota_{n,0}$, $\mathrm{ind}(x_{n,k,u})=\iota_{n,k}$, and the parent function $\mathrm{par}(c_{n,0})=c_{n,0}$, $\mathrm{par}(c_{n,k+1})=c_{n,k}$, $\mathrm{par}(x_{n,k,u})=x_{n,k,\pi_n(u)}$;
\item markers $w_{n,k}$ ($n\in\omega$, $k\geq1$), with $\mathrm{ind}(w_{n,k})=\iota_{n,k}$ and the function $q(w_{n,k},j)=x_{n,k,u_{n,j}}$ for numbers $j$.
\end{itemize}
A function applied to arguments of the wrong sorts returns its first argument. The language is finite, and $\mathcal M$ has a computable presentation. For a structure $\mathcal N$ of this language and an index $\iota$ of $\mathcal N$, let $\mathcal N[\iota]$ be the set of nodes and markers $y$ of $\mathcal N$ with $\mathrm{ind}(y)=\iota$, and call it \emph{marked} if it contains a marker. In $\mathcal M$ the set $\mathcal M[\iota_{n,0}]$ is the unmarked chain $\{c_{n,k}\}_k$, and $\mathcal M[\iota_{n,k}]$ for $k\geq1$ is a marked copy of $U_n$.

\subsection{Siblings of \texorpdfstring{$\mathcal M$}{M}}

Let $\mathcal B$ be a computable structure bi-embeddable with $\mathcal M$, and fix embeddings $\mu\colon\mathcal M\to\mathcal B$ and $\kappa\colon\mathcal B\to\mathcal M$. They preserve the sorts in both directions, and $\mathcal B$ also returns the first argument on arguments of the wrong sorts, because $\kappa$ is injective and $\mathcal M$ does so.

We treat the sorts in turn, beginning with the numbers. The embedding $\kappa$ maps $\mathrm s^k(0^{\mathcal B})$ to $k$. Every number of $\mathcal B$ has some image $k$ under $\kappa$, and so, by injectivity, it is $\mathrm s^k(0^{\mathcal B})$. So the numbers of $\mathcal B$ are its standard numerals, and they are identified with $\omega$ computably.

Next, the image under $\kappa$ of the vectors of $\mathcal B$ is nonempty and closed under adding and subtracting unit vectors, so it is the set of all vectors. Fix a vector $o$ of $\mathcal B$, and for each vector $w$ of $\mathcal B$ let $\chi(w)=\kappa(w)-\kappa(o)$, a vector of finite support. Since $\kappa$ is injective, fixes the numbers and commutes with $\mathrm{add}$ and $\mathrm{sub}$, $w$ is obtained from $o$ by applying $\mathrm{add}$ and $\mathrm{sub}$ according to $\chi(w)$, and $\chi$ is a bijection onto the vectors of finite support. Both $\chi$ and $\chi^{-1}$ are computable, by search. Let $\beta=\kappa(o)$ and $\alpha=\chi(\mu(0_{\mathcal M}))$, where $0_{\mathcal M}$ is the zero vector. Then $\kappa(w)=\chi(w)+\beta$ and $\chi(\mu(v))=v+\alpha$ for all vectors; $\alpha$ and $\beta$ have finite support.

Finally, consider the indices. Let $\iota$ be an index of $\mathcal B$ with $\mathrm{num}(\iota)=n$, and let $\kappa(\iota)=\iota_{n,k}$. Some vector $w$ of $\mathcal B$ has $\kappa(w)(n)=k$, and $\mathrm R(w,\iota)$ holds because $\kappa$ reflects $\mathrm R$. For every $w$ with $\mathrm R(w,\iota)$ we have $\chi(w)(n)+\beta(n)=k$. So the \emph{position} $\mathrm{pos}(\iota)=\chi(w)(n)$, for any such $w$, is well defined and computable, and $\kappa(\iota)=\iota_{n,\mathrm{pos}(\iota)+\beta(n)}$. Positions of distinct indices over $n$ are distinct, since $\kappa$ is injective; $\mathrm s'(\iota)$ has position $\mathrm{pos}(\iota)+1$; and $\mathrm{pos}(\iota)\geq-\beta(n)$. Hence the positions of the indices over $n$ form a final segment $\{o_n,o_n+1,\dots\}$ of $\mathbb Z$. The index $\mu(\iota_{n,0})$ has position $\alpha(n)$, so
\[
-\beta(n)\leq o_n\leq\alpha(n),
\]
and $o_n=0$ outside the supports of $\alpha$ and $\beta$. Let $\iota^{\mathcal B}_{n,m}$ be the index over $n$ with position $o_n+m$, and let
\[
a_n=\alpha(n)-o_n\geq0,\qquad b_n=o_n+\beta(n)\geq0,\qquad s_n=a_n+b_n=\alpha(n)+\beta(n).
\]
Then $\mu(\iota_{n,k})=\iota^{\mathcal B}_{n,k+a_n}$ and $\kappa(\iota^{\mathcal B}_{n,m})=\iota_{n,m+b_n}$. So $\mu$ maps $\mathcal M[\iota_{n,k}]$ into $\mathcal B[\iota^{\mathcal B}_{n,k+a_n}]$, and $\kappa$ maps $\mathcal B[\iota^{\mathcal B}_{n,m}]$ into $\mathcal M[\iota_{n,m+b_n}]$.

\begin{lemma}\label{lem:sibling-sets}
\begin{enumerate}[label=\textup{(\roman*)}]
\item If $\mathcal B[\iota^{\mathcal B}_{n,m}]$ contains a marker $w$, then $w$ is its only marker, $m+b_n\geq1$, every node of $\mathcal B[\iota^{\mathcal B}_{n,m}]$ is $q(w,j)$ for some $j$, and $q(w,j)\mapsto x_{n,k,u_{n,j}}$, $w\mapsto w_{n,k}$ is an isomorphism of $\mathcal B[\iota^{\mathcal B}_{n,m}]$ onto $\mathcal M[\iota_{n,k}]$, for every $k\geq1$, computable uniformly in $w$ and $k$.
\item Every node $y$ of $\mathcal B$ reaches, after finitely many applications of $\mathrm{par}$, a node $r$ with $\mathrm{par}(r)=r$; the nodes $y,\mathrm{par}(y),\dots,r$ all lie in $\mathcal B[\mathrm{ind}(y)]$, and each set $\mathcal B[\iota]$ contains at most one node fixed by $\mathrm{par}$.
\item If $s_n=0$, then $\mathcal B[\iota^{\mathcal B}_{n,0}]$ is an unmarked chain $r=y_0,y_1,\dots$ with $\mathrm{par}(y_{k+1})=y_k$, and $\mathcal B[\iota^{\mathcal B}_{n,m}]$ is marked for every $m\geq1$.
\item If $s_n>0$, then $[T_n]\neq\emp$, and $\mathcal B[\iota^{\mathcal B}_{n,m}]$ is marked for every $m>a_n$.
\end{enumerate}
\end{lemma}
\begin{proof}
(i) $\kappa(w)$ is a marker in $\mathcal M[\iota_{n,m+b_n}]$, so $m+b_n\geq1$ and $\kappa(w)=w_{n,m+b_n}$. Then $\kappa(q(w,j))=q(w_{n,m+b_n},j)=x_{n,m+b_n,u_{n,j}}$ runs over all nodes of $\mathcal M[\iota_{n,m+b_n}]$. For a node $y$ of $\mathcal B[\iota^{\mathcal B}_{n,m}]$, $\kappa(y)$ is one of these, so $y=q(w,j)$ for some $j$ by injectivity; for the same reason $w$ is the only marker. By injectivity of $\kappa$, $q(w,j)=q(w,j')$ if and only if $u_{n,j}=u_{n,j'}$, and $\mathrm{par}(q(w,j))=q(w,j')$ if and only if $u_{n,j'}=\pi_n(u_{n,j})$. This gives the isomorphism; to compute it on a given node, search for $j$.

(ii) In $\mathcal M$, $\mathrm{ind}(\mathrm{par}(z))=\mathrm{ind}(z)$ for every node $z$; since $\kappa$ is injective and commutes with $\mathrm{ind}$ and $\mathrm{par}$, the same holds in $\mathcal B$, so the nodes $y,\mathrm{par}(y),\dots$ all lie in $\mathcal B[\mathrm{ind}(y)]$. Next, $\kappa(y)$ reaches the root of the set $\mathcal M[\iota]$ that contains it after some number $k$ of steps, and $\kappa$ commutes with $\mathrm{par}$, so $r=\mathrm{par}^k(y)$ satisfies $\kappa(\mathrm{par}(r))=\mathrm{par}(\kappa(r))=\kappa(r)$, hence $\mathrm{par}(r)=r$. Two such nodes in one set $\mathcal B[\iota]$ are mapped to the unique root of $\mathcal M[\kappa(\iota)]$.

(iii) If $s_n=0$ then $a_n=b_n=0$. The set $\mathcal B[\iota^{\mathcal B}_{n,0}]$ is mapped by $\kappa$ into the chain over $\iota_{n,0}$, so it contains no marker. The self-embedding $\kappa\circ\mu$ of $\mathcal M$ maps this chain into itself, injectively and preserving $\mathrm{par}$. It maps $c_{n,0}$ to a node fixed by $\mathrm{par}$, that is, to $c_{n,0}$; and, by induction on $k\geq1$, it maps $c_{n,k}$ to a node other than $c_{n,0}$ whose parent is $c_{n,k-1}$, that is, to $c_{n,k}$. So $\kappa$ maps $\mathcal B[\iota^{\mathcal B}_{n,0}]$ onto the chain, and the nodes $y_k=\kappa^{-1}(c_{n,k})$ form $\mathcal B[\iota^{\mathcal B}_{n,0}]$, with $\mathrm{par}(y_{k+1})=y_k$ and $y_0$ fixed by $\mathrm{par}$. For $m\geq1$ the set $\mathcal B[\iota^{\mathcal B}_{n,m}]$ contains the marker $\mu(w_{n,m})$.

(iv) The self-embedding $\kappa\circ\mu$ of $\mathcal M$ maps the chain over $\iota_{n,0}$ into $\mathcal M[\iota_{n,s_n}]$, a copy of $U_n$, preserving $\mathrm{par}$ and injectively, and maps the chain's root to a node fixed by $\mathrm{par}$, the root of $U_n$. So the images of $c_{n,0},c_{n,1},\dots$ form a path through $U_n$ starting at the root, whose first coordinates form a path through $T_n$. For $m>a_n$ the set $\mathcal B[\iota^{\mathcal B}_{n,m}]$ contains the marker $\mu(w_{n,m-a_n})$.
\end{proof}

\subsection{Proof of Theorem~\ref{thm:bi}}

\begin{proof}[Proof of Theorem~\ref{thm:bi}]
First let $\mathbf a$ compute a path through every $T_n$ with $[T_n]\neq\emp$, and let $\mathcal B$, $\mu$, $\kappa$ be as above. Let $E=\{n:s_n>0\}$, a finite set, and for $n\in E$ fix an $\mathbf a$-computable path $p_n\in[T_n]$, which exists by Lemma~\ref{lem:sibling-sets}(iv). We use as finite information the fixed vector $o$ of $\mathcal B$, the vectors $\alpha,\beta$, the numbers $o_n,a_n,b_n$ for $n$ in their supports, and, for $n\in E$, the set of $m\leq a_n$ for which $\mathcal B[\iota^{\mathcal B}_{n,m}]$ is marked. Put $k_n=a_n+1$ and $\ell_n=1$ for $n\in E$, and $k_n=\ell_n=0$ otherwise. We define maps $\mu'\colon\mathcal M\to\mathcal B$ and $\kappa'\colon\mathcal B\to\mathcal M$.
\begin{itemize}
\item On numbers both maps are the identification of numerals.
\item On vectors: $\chi(\mu'(v))=v+\gamma$ with $\gamma(n)=o_n+k_n$, and $\kappa'(w)=\chi(w)+\eta$ with $\eta(n)=\ell_n-o_n$. Both $\gamma$ and $\eta$ have finite support.
\item On indices: $\mu'(\iota_{n,k})=\iota^{\mathcal B}_{n,k+k_n}$ and $\kappa'(\iota^{\mathcal B}_{n,m})=\iota_{n,m+\ell_n}$.
\item On the sets $\mathcal M[\iota]$ and $\mathcal B[\iota]$ for indices $\iota$ over $n\notin E$: the isomorphisms of Lemma~\ref{lem:sibling-sets}(i) and~(iii), the chain over $\iota_{n,0}$ going to the chain of~(iii) by depth.
\item On the sets $\mathcal M[\iota]$ and $\mathcal B[\iota]$ for indices $\iota$ over $n\in E$. $\mu'$ maps each marked set $\mathcal M[\iota_{n,k}]$ by names onto $\mathcal B[\iota^{\mathcal B}_{n,k+k_n}]$, which is marked because $k+k_n>a_n$. It maps the chain node $c_{n,k}$ to the node of $\mathcal B[\iota^{\mathcal B}_{n,k_n}]$ named by $(p_n\pref k,0^k)$, that is, to $q(w,j)$ for the marker $w$ of $\mathcal B[\iota^{\mathcal B}_{n,k_n}]$ and any $j$ with $u_{n,j}=(p_n\pref k,0^k)$. $\kappa'$ maps each marked set $\mathcal B[\iota^{\mathcal B}_{n,m}]$ by names onto $\mathcal M[\iota_{n,m+1}]$. For an unmarked set $\mathcal B[\iota^{\mathcal B}_{n,m}]$, necessarily $m\leq a_n$, let $y$ be a node, let $r=y_0,y_1,\dots,y_k=y$ be its ancestors from the root (Lemma~\ref{lem:sibling-sets}(ii)), and map $y$ to $x_{n,m+1,(p_n\pref k,(y_1,\dots,y_k))}$, where $y_1,\dots,y_k\in\omega$ are elements of the domain of $\mathcal B$.
\end{itemize}
Both maps are computable from $\mathbf a$ and the finite information. They are injective: on the unmarked sets $\mathcal B[\iota]$ distinct nodes have distinct ancestor sequences, and on the chains distinct depths give distinct strings. They preserve the sorts. They commute with $\mathrm{add}$, $\mathrm{sub}$, $\mathrm{s}$, $\mathrm{s}'$, $\mathrm{num}$, $\mathrm{ind}$, $\mathrm{par}$ and $q$: the vector maps are translations; the index maps shift positions consistently with the vector maps; on nodes and markers, the maps send each set $\mathcal M[\iota]$ into $\mathcal B[\mu'(\iota)]$ and each set $\mathcal B[\iota]$ into $\mathcal M[\kappa'(\iota)]$, and preserve parents, since the parent of the node named by $(\sigma\concat a,\tau\concat b)$ is named by $(\sigma,\tau)$; and markers go to markers with $q$ preserved by names. They preserve and reflect $\mathrm R$, since $\mathrm R(v,\iota_{n,k})\Leftrightarrow v(n)=k\Leftrightarrow v(n)+\gamma(n)=k+k_n+o_n$, and similarly for $\kappa'$. So they are embeddings, and $\mathbf a\in\CatSpecb(\mathcal M)$.

Conversely, let $[T_n]\neq\emp$, and let $\mathcal M_n$ be $\mathcal M$ with the chain nodes $c_{n,k}$ removed; it is a computable structure closed under the functions, and the inclusion is an embedding of $\mathcal M_n$ into $\mathcal M$. Fix $p\in[T_n]$. The map that adds $\one_n$ to vectors, sends $\iota_{n,k}$ to $\iota_{n,k+1}$, $x_{n,k,u}$ to $x_{n,k+1,u}$, $w_{n,k}$ to $w_{n,k+1}$, $c_{n,k}$ to $x_{n,1,(p\pref k,0^k)}$, and is the identity elsewhere, is an embedding of $\mathcal M$ into $\mathcal M_n$. So $\mathcal M_n\approx\mathcal M$. Let $\nu$ be any embedding of $\mathcal M$ into $\mathcal M_n$. Since $\nu$ fixes the numbers and commutes with $\mathrm{num}$, and $\mathcal M_n$ has the same indices as $\mathcal M$, $\nu$ maps $\iota_{n,0}$ to $\iota_{n,m}$ for some $m\geq0$. The set $\mathcal M_n[\iota_{n,0}]$ is empty, so $m\geq1$, and $\nu$ maps the chain over $\iota_{n,0}$ injectively and preserving $\mathrm{par}$ into the copy of $U_n$ over $\iota_{n,m}$, starting at its root. The images of the chain nodes form a path through $U_n$, and $\nu$ computes its projection, a path through $T_n$. Hence every degree in $\CatSpecb(\mathcal M)$ is in $\pj{T_n}$.
\end{proof}

\subsection{Consequences}

\begin{corollary}\label{cor:strongbi}
The strong degrees of bi-embeddable categoricity are exactly the treeable degrees.
\end{corollary}
\begin{proof}
Strong degrees are treeable by Lemma~\ref{lem:strong-treeable}. Conversely let $T_0$ be computable with $\pj{T_0}=\uparrow\mathbf d$, and let $T_n=\emp$ for $n\geq1$. Theorem~\ref{thm:bi} gives $\mathcal M$ with $\CatSpecb(\mathcal M)=\uparrow\mathbf d$. In the proof of the lower bound, every embedding of $\mathcal M$ into $\mathcal M_0$ computes a path through $T_0$, hence $\mathbf d$. So the pair $\mathcal M,\mathcal M_0$ witnesses that $\mathbf d$ is a strong degree of bi-embeddable categoricity.
\end{proof}

\begin{corollary}\label{cor:deltabi}
Every $\Delta^0_2$ degree is a strong degree of bi-embeddable categoricity. If $(G_i)_{i\in\omega}$ is a uniformly $\Delta^0_2$ sequence of sets, then $\bigcup_i\uparrow\dT(G_i)$ is a bi-embeddable categoricity spectrum.
\end{corollary}
\begin{proof}
Let $(G_{i,s})_s$ be uniformly computable approximations with $G_i=\lim_sG_{i,s}$. Let $S_i$ be the set of prefixes of the strings $G_{i,s}\pref s$, $s\in\omega$. A string that is not a prefix of $G_i$ is a prefix of $G_{i,s}\pref s$ for only finitely many $s$, so it has extensions in $S_i$ of bounded length; hence $G_i$ is the only path through $S_i$. Let $S_i^*$ be the set of strings $\xi$ such that, writing $\xi(k)=\langle\rho(k),t_k\rangle$ for $k<|\xi|$, each $t_k$ is the least $s$ such that $\rho\pref(k+1)$ is a prefix of $G_{i,s}\pref s$. Membership in $S_i^*$ is decided by checking finitely many stages, so $S_i^*$ is a computable tree, uniformly in $i$, and the string $\rho$ of each of its members belongs to $S_i$. A function $\xi$ is a path through $S_i^*$ if and only if $\rho\in[S_i]$ and each $t_k$ is the first time described. So the only path codes $\rho=G_i$ together with these times, which $G_i$ computes by search; hence $\pj{S_i^*}=\uparrow\dT(G_i)$. Let $S$ be the tree consisting of $\emp$ and the strings $\langle i\rangle\concat\nu$ with $\nu\in S_i^*$. Then $\pj{S}=\bigcup_i\uparrow\dT(G_i)$. Apply Theorem~\ref{thm:bi} to the sequence $S,\emp,\emp,\dots$; for a single set, apply Corollary~\ref{cor:strongbi} to $S_0^*$.
\end{proof}

\begin{corollary}\label{cor:cone-bi}
For every $S\in\Bi$ the class $S\cap\uparrow\z''$ belongs to $\Cat$. Hence $\{S\cap\uparrow\z'':S\in\Cat\}=\{S\cap\uparrow\z'':S\in\Bi\}$.
\end{corollary}
\begin{proof}
By Lemma~\ref{lem:forest-upper}, $S$ has the form~\eqref{eq:forest}, and Lemma~\ref{lem:pointed} gives a computable structure whose categoricity spectrum is $S\cap\uparrow\z''$. The second statement follows, using $\Cat\subseteq\Bi$ for one inclusion.
\end{proof}

\begin{proof}[Proof of Theorem~\ref{thm:C} and Corollary~\ref{cor:D}]
Theorem~\ref{thm:C}(i) is Lemma~\ref{lem:forest-upper} together with Theorem~\ref{thm:bi}; (ii) follows from (i), since every categoricity spectrum has the form~\eqref{eq:forest} by Lemma~\ref{lem:forest-upper}, together with Corollary~\ref{cor:cone-bi}; (iii) is Corollaries~\ref{cor:strongbi} and~\ref{cor:deltabi}. For Corollary~\ref{cor:D}: $\uparrow\mathbf d_i\in\Cat\subseteq\Bi$, so $\mathbf d_i$ is a degree of bi-embeddable categoricity; it is not treeable (Lemma~\ref{lem:nontree}), so it is not a strong degree of bi-embeddable categoricity (Lemma~\ref{lem:strong-treeable}).
\end{proof}
\section{Decidable categoricity and the jump}\label{sec:jump-transfer}

This section proves the results on decidable categoricity above $\z'''$ stated in Section~\ref{sec:intro-ndr}. For a set $X$ and an $X$-computable structure $\mathcal M$, let $\CatSpec^X(\mathcal M)$ be the set of degrees that compute an isomorphism from $\mathcal M$ onto each $X$-computable copy of $\mathcal M$. Only the copies are restricted; the degrees range over all Turing degrees, and $\CatSpec^{\emptyset}=\CatSpec$. As in Section~\ref{sec:prelim}, functions and constants may be replaced by their graphs and by singleton relations without changing $\CatSpec^X(\mathcal M)$.

\subsection{Lowering the diagram by one jump}

Fix $X\subseteq\omega$ and an infinite $X'$-computable structure $\mathcal M$ with domain $\omega$, in a relational language with relation symbols $R_i$ of arities $r_i$, for $i$ in a computable set $I\subseteq\omega$. By the Limit Lemma there is an $X$-computable function $r$ such that $\lim_sr(i,\bar a,s)$ is the truth value of $R_i(\bar a)$ in $\mathcal M$, for all $i\in I$ and $\bar a\in\omega^{r_i}$; we call such $r$ an \emph{approximation} of $\mathcal M$.

Let $\mathcal L^*$ be the language with unary relation symbols $U$, $B_{i,b}$, $J_n$ and $\mathrm{len}_k$, and $(r_i+1)$-ary relation symbols $\mathrm{att}_{i,b}$, for $i\in I$, $b\in\{0,1\}$, $n\in\omega$ and $k\geq1$. In an $\mathcal L^*$-structure, an element $y$ of $B_{i,b}$ is \emph{attached} to $\bar x$ if $\mathrm{att}_{i,b}(y,\bar x)$ holds, and the \emph{length} of $y$ is $\ell(y)=\sup\{k:\mathrm{len}_k(y)\}\in\omega\cup\{\infty\}$, where $\sup\emp=0$.

For an approximation $r$ of $\mathcal M$ and $\varepsilon\in\{0,1\}$, the $\mathcal L^*$-structure $\mathcal C^\varepsilon(\mathcal M,r)$ has the following elements, identified with $\omega$ by a fixed computable bijection:
\begin{itemize}
\item $u_a$ for $a\in\omega$, which form $U$;
\item for $i\in I$, $b\in\{0,1\}$ and $\bar a=(a_1,\dots,a_{r_i})\in\omega^{r_i}$, elements $p^{i,b}_{\bar a,\lambda,j}$ for $\lambda,j\in\omega$ and $q^{i,b}_{\bar a,t}$ for $t\in\omega$; they form $B_{i,b}$, and each of them is attached to $(u_{a_1},\dots,u_{a_{r_i}})$ and to nothing else;
\item for $n\in\omega$, elements $p^n_{\lambda,j}$ for $\lambda,j\in\omega$, together with one element $q^n_*$ if $\varepsilon=0$, and elements $q^n_t$ for $t\in\omega$ if $\varepsilon=1$; they form $J_n$.
\end{itemize}
The relations $\mathrm{len}_k$ hold exactly as follows:
\[
\begin{array}{ll}
\mathrm{len}_k(p^{i,b}_{\bar a,\lambda,j}),\ \mathrm{len}_k(p^n_{\lambda,j}) & \text{iff } k\leq\lambda;\\[2pt]
\mathrm{len}_k(q^{i,b}_{\bar a,t}) & \text{iff } r(i,\bar a,s)=b \text{ for all } s \text{ with } t\leq s<t+k;\\[2pt]
\mathrm{len}_k(q^n_*) & \text{for all } k;\\[2pt]
\mathrm{len}_k(q^n_0) & \text{iff } \Phi^X_n(n) \text{ does not halt in fewer than } k \text{ steps};\\[2pt]
\mathrm{len}_k(q^n_{t+1}) & \text{iff } \Phi^X_n(n) \text{ halts at step } t.
\end{array}
\]
So $\mathcal C^\varepsilon(\mathcal M,r)$ is $X$-computable. For an $\mathcal L^*$-structure $\mathcal D$ let $\mathcal M[\mathcal D]$ be the structure with domain $U^{\mathcal D}$ in which $R_i(\bar x)$ holds if some element of $B_{i,1}^{\mathcal D}$ attached to $\bar x$ has infinite length. Consider the following properties of $\mathcal D$.
\begin{enumerate}[label=(C\arabic*)]
\item\label{C1} $U^{\mathcal D}$, the sets $B_{i,b}^{\mathcal D}$ and the sets $J_n^{\mathcal D}$ partition the domain. Every element of $B^{\mathcal D}_{i,b}$ is attached to exactly one $r_i$-tuple, which consists of elements of $U^{\mathcal D}$, and $\mathrm{att}_{i,b}$ holds of no other tuples. No element of $U^{\mathcal D}$ satisfies $\mathrm{len}_1$. For every element $y$ and every $k\geq1$, $\mathrm{len}_{k+1}(y)$ implies $\mathrm{len}_k(y)$.
\item\label{C2} For all $i$, $b$ and $\bar x\in(U^{\mathcal D})^{r_i}$, the elements of $B^{\mathcal D}_{i,b}$ attached to $\bar x$ include infinitely many elements of each finite length. They include infinitely many elements of infinite length if the truth value of $R_i(\bar x)$ in $\mathcal M[\mathcal D]$ is $b$, and none otherwise.
\item\label{C3} Each $J_n^{\mathcal D}$ has infinitely many elements of each finite length and exactly one element of infinite length.
\end{enumerate}
These properties are preserved under isomorphism. The structure $\mathcal C=\mathcal C^\varepsilon(\mathcal M,r)$ has them (each condition in the table defining $\mathrm{len}_k$ remains true when $k$ decreases, and the table gives no length to the elements $u_a$), and $a\mapsto u_a$ is an isomorphism from $\mathcal M$ onto $\mathcal M[\mathcal C]$. Indeed, the length of $q^{i,b}_{\bar a,t}$ is the number of consecutive values $r(i,\bar a,s)=b$ starting at $s=t$. If $\lim_sr(i,\bar a,s)=b$, then $q^{i,b}_{\bar a,t}$ has infinite length for all large $t$; otherwise every $q^{i,b}_{\bar a,t}$ has finite length. In $J_n$, for $\varepsilon=0$ the element $q^n_*$ has infinite length. For $\varepsilon=1$, if $\Phi^X_n(n)$ halts at step $t$, then $q^n_0$ has length $t$, $q^n_{t+1}$ has infinite length, and the other $q^n_{t'+1}$ have length $0$; otherwise $q^n_0$ has infinite length and every $q^n_{t'+1}$ has length $0$. The elements $p$ supply the finite lengths.

\begin{lemma}\label{lem:code-iso}
Let $\mathcal D$ and $\mathcal D'$ be $X$-computable $\mathcal L^*$-structures with properties \ref{C1}--\ref{C3}.
\begin{enumerate}[label=\textup{(\roman*)}]
\item The atomic diagram of $\mathcal M[\mathcal D]$ is $X'$-computable, and $U^{\mathcal D}$ is $X$-computable.
\item Every isomorphism from $\mathcal D$ onto $\mathcal D'$ restricts to an isomorphism from $\mathcal M[\mathcal D]$ onto $\mathcal M[\mathcal D']$.
\item Every isomorphism $h$ from $\mathcal M[\mathcal D]$ onto $\mathcal M[\mathcal D']$ extends to an isomorphism $g$ from $\mathcal D$ onto $\mathcal D'$ with $g\leq_T h\oplus X'$.
\item If $\mathcal D=\mathcal C^0(\mathcal M_0,r_0)$ and $\mathcal D'=\mathcal C^1(\mathcal M_1,r_1)$, then $X'\leq_T g$ for every isomorphism $g$ from $\mathcal D$ onto $\mathcal D'$.
\end{enumerate}
\end{lemma}
\begin{proof}
(i) $U^{\mathcal D}$ is $X$-computable since $\mathcal D$ is. By~\ref{C1}, $\mathrm{len}_k(y)$ holds if and only if $1\leq k\leq\ell(y)$. So an element $y$ has infinite length if and only if $\mathrm{len}_k(y)$ holds for all $k$, a $\Pi^0_1(X)$ condition, which $X'$ decides. By~\ref{C2}, for every $\bar x$ exactly one of $B^{\mathcal D}_{i,0}$ and $B^{\mathcal D}_{i,1}$ has elements of infinite length attached to $\bar x$. So $X'$ decides $R_i(\bar x)$ by searching for such an element in either set.

(ii) An isomorphism preserves $U$, the sets $B_{i,b}$, attachment and lengths, and $\mathcal M[\cdot]$ is defined from these.

(iii) The length of an element is computable from $X'$: decide whether it is infinite, and if not, it is the least $k$ such that $\mathrm{len}_{k+1}(y)$ fails, as shown in~(i). Let $g(x)=h(x)$ for $x\in U^{\mathcal D}$; by~\ref{C1} no element of $U^{\mathcal D}\cup U^{\mathcal D'}$ has positive length, so $g$ preserves all $\mathrm{len}_k$ on $U^{\mathcal D}$. Let $y\in B^{\mathcal D}_{i,b}$ be attached to $\bar x$ and have length $\lambda$. If $y$ is the $m$-th element of $B^{\mathcal D}_{i,b}$ attached to $\bar x$ with length $\lambda$, in the order of $\omega$, let $g(y)$ be the $m$-th element of $B^{\mathcal D'}_{i,b}$ attached to $h(\bar x)$ with length $\lambda$. For $y\in J^{\mathcal D}_n$ of length $\lambda$ define $g(y)$ in the same way from $J^{\mathcal D}_n$ and $J^{\mathcal D'}_n$. The truth value of $R_i(\bar x)$ in $\mathcal M[\mathcal D]$ is that of $R_i(h(\bar x))$ in $\mathcal M[\mathcal D']$. So by~\ref{C2} and~\ref{C3} the two sets being matched always have the same size: infinite, or both empty, or both of size one. Since every tuple of $U^{\mathcal D'}$ has the form $h(\bar x)$, $g$ is a bijection by~\ref{C1}. It preserves all relations of $\mathcal L^*$ (the relations $\mathrm{len}_k$ because, by~\ref{C1}, elements of equal length satisfy the same relations $\mathrm{len}_k$), and $g\leq_T h\oplus X'$.

(iv) The isomorphism $g$ maps $q^n_*$, the element of $J_n^{\mathcal D}$ of infinite length, to the element of $J_n^{\mathcal D'}$ of infinite length. That element is $q^n_0$ if and only if $\Phi^X_n(n)$ does not halt. So $n\in X'$ if and only if $g(q^n_*)\neq q^n_0$.
\end{proof}

By~(iii), applied to an arbitrary isomorphism from $\mathcal M[\mathcal C^0(\mathcal M,r)]$ onto $\mathcal M[\mathcal C^\varepsilon(\mathcal M_0,r_0)]$, $\mathcal C^{\varepsilon}(\mathcal M_0,r_0)$ is a copy of $\mathcal C^0(\mathcal M,r)$ for every $X'$-computable copy $\mathcal M_0$ of $\mathcal M$, every approximation $r_0$ of $\mathcal M_0$ and every $\varepsilon\in\{0,1\}$. Conversely, every copy of $\mathcal C^0(\mathcal M,r)$ has properties \ref{C1}--\ref{C3}.

\begin{lemma}\label{lem:code-dec}
The elementary diagram of $\mathcal C=\mathcal C^\varepsilon(\mathcal M,r)$ is $X$-computable.
\end{lemma}
\begin{proof}
Fix a finite set $\tau$ of symbols of $\mathcal L^*$. Let $I_\tau$ be the set of $i$ such that $B_{i,b}$ or $\mathrm{att}_{i,b}$ is in $\tau$ for some $b$, let $N_\tau=\{n:J_n\in\tau\}$, and let $K$ be the largest $k$ with $\mathrm{len}_k\in\tau$ ($K=0$ if there is none). For an element $y$ let $\lambda(y)=\min(\ell(y),K)$. A finite set $F$ of elements is \emph{closed} if it contains the entries of the tuple to which $y$ is attached, for every $y\in F$ in some $B_{i,b}$ with $i\in I_\tau$. A bijection $p$ between finite closed sets is \emph{admissible} if, for every $y$ in its domain, $\lambda(p(y))=\lambda(y)$ and $p(y)$ lies in the same one of the sets $U$, $B_{i,b}$ with $i\in I_\tau$, and $J_n$ with $n\in N_\tau$ as $y$, or in none of them if $y$ lies in none, and $p(y)$ is attached to $p(\bar x)$ whenever $y\in B_{i,b}$, $i\in I_\tau$, is attached to $\bar x$. By~\ref{C1}, and since $\mathrm{len}_k(y)$ holds if and only if $\lambda(y)\geq k$ for $k\leq K$, an admissible map preserves all atomic $\tau$-formulas.

\smallskip\noindent\textit{Claim.} For every admissible $p\colon F\to F'$ and every element $y$ there is an admissible $p_1\supseteq p$ whose domain contains $y$; and likewise with $y$ in the range.

\smallskip
By symmetry we treat the domain. Let $y\notin F$. The set $U$ is infinite since $\mathcal M$ is. If $y\in U$, extend $p$ by mapping $y$ to an element of $U\setminus F'$. Let $y\in B_{i,b}$ with $i\in I_\tau$, attached to $\bar x$. First map the distinct entries of $\bar x$ outside $F$ to distinct elements of $U\setminus F'$. Then map $y$ to an element of $B_{i,b}\setminus F'$ attached to the image of $\bar x$ with $\lambda$-value $\lambda(y)$; it exists by~\ref{C2}, since there are infinitely many elements of each finite length attached to every tuple. If $y\in J_n$ with $n\in N_\tau$, map it to an element of $J_n\setminus F'$ with $\lambda$-value $\lambda(y)$, by~\ref{C3}. Otherwise map $y$ to an element of $J_m\setminus F'$ with $\lambda$-value $\lambda(y)$, for some $m\notin N_\tau$. In each case the extension is admissible. This proves the claim.

\smallskip
So the admissible maps form a back-and-forth system, and an induction on formulas shows that $\mathcal C\models\varphi(\bar c)$ if and only if $\mathcal C\models\varphi(p(\bar c))$, for every $\tau$-formula $\varphi$, every admissible $p$ and every tuple $\bar c$ from its domain. For a closed set $F$ listed as $f_1,\dots,f_m$, the \emph{data} of the list are the values $\lambda(f_l)$, which of the sets $U$, $B_{i,b}$ with $i\in I_\tau$, and $J_n$ with $n\in N_\tau$ contains each $f_l$, the pairs $l,l'$ with $f_l=f_{l'}$, and, for each $f_l$ in some $B_{i,b}$ with $i\in I_\tau$, the indices of the entries of the tuple to which it is attached. Two lists have the same data if and only if $f_l\mapsto f'_l$ is admissible. So the truth of $\varphi(\bar c)$ depends only on the data of a list of a closed set that starts with $\bar c$. These data are computable from $\bar c$ and $X$: attachment is computable from the indexing, and $\lambda$ from $\mathrm{len}_1,\dots,\mathrm{len}_K$.

We decide $\varphi(\bar c)$ by recursion on $\varphi$. Atomic formulas are read off the data, and Boolean combinations are immediate. For $\exists v\,\psi(\bar w,v)$, the possible data for $\bar c d$ with $d\in\mathcal C$ are finitely many, and they can be listed computably from the data for $\bar c$. The element $d$ can be an element of the list; a new element of $U$; a new element of some $B_{i,b}$ with $i\in I_\tau$, attached to a tuple whose entries are listed elements of $U$ or new elements of $U$ in a given pattern of equalities; a new element of some $J_n$ with $n\in N_\tau$; or a new element in none of these sets. In the last three cases it has a given $\lambda$-value. Each possibility is realized in $\mathcal C$, by the proof of the claim. In each case we pass to a closed list that starts with $\bar cd$: the list $\bar c$, $d$, followed by the other entries of the old list and, if $d$ lies in some $B_{i,b}$ with $i\in I_\tau$, the entries of its tuple that are not yet listed, with the equalities among all these entries recorded. Any closed list that starts with $\bar cd$ may be used, since the data of each such list determine the truth of $\psi(\bar c,d)$. So $\mathcal C\models\exists v\,\psi(\bar c,v)$ if and only if $\psi$ holds for one of these possibilities, which is decided by recursion.
\end{proof}

\begin{lemma}\label{lem:jump-decidable-code}
Let $X\subseteq\omega$ and let $\mathcal M$ be an $X'$-computable structure. There is a structure $\mathcal C$ with $X$-computable elementary diagram such that
\[
\CatSpec^X(\mathcal C)=\CatSpec^{X'}(\mathcal M)\cap\uparrow\dT(X').
\]
If $X=\emptyset$, then also $\CatSpecd(\mathcal C)=\CatSpec^{\emptyset'}(\mathcal M)\cap\uparrow\z'$. Moreover, for any two $X'$-computable copies $\mathcal M_0,\mathcal M_1$ of $\mathcal M$ there are copies $\mathcal C_0,\mathcal C_1$ of $\mathcal C$ with $X$-computable elementary diagrams such that every isomorphism from $\mathcal C_0$ onto $\mathcal C_1$ computes $X'$ and an isomorphism from $\mathcal M_0$ onto $\mathcal M_1$.
\end{lemma}
\begin{proof}
If $\mathcal M$ is finite, then every isomorphism between copies of $\mathcal M$ is finite, hence computable, so $\CatSpec^{X'}(\mathcal M)$ is the set of all degrees. In this case the lemma for an infinite set without relations in place of $\mathcal M$ gives the lemma for $\mathcal M$; for the last statement, the copies $\mathcal C_0,\mathcal C_1$ given for the infinite set without relations work, since every isomorphism between copies of $\mathcal M$ is computable. So we may assume that $\mathcal M$ is infinite, that it has domain $\omega$, and that its language is relational. Let $r$ be an approximation of $\mathcal M$ and $\mathcal C=\mathcal C^0(\mathcal M,r)$. By Lemma~\ref{lem:code-dec}, $\mathcal C$ has an $X$-computable elementary diagram.

Let $\mathbf a\in\CatSpec^{X'}(\mathcal M)$ with $\mathbf a\geq\dT(X')$, and let $\mathcal C'$ be an $X$-computable copy of $\mathcal C$. By Lemma~\ref{lem:code-iso}(i), $\mathcal M[\mathcal C']$ has an $X'$-computable atomic diagram on the $X$-computable set $U^{\mathcal C'}$, and by~(ii) it is a copy of $\mathcal M[\mathcal C]$, hence of $\mathcal M$. Transferring it to $\omega$ along the increasing enumeration of $U^{\mathcal C'}$ gives an $X'$-computable copy of $\mathcal M$. So $\mathbf a$ computes an isomorphism from $\mathcal M$ onto this copy, and hence an isomorphism $h$ from $\mathcal M[\mathcal C]$ onto $\mathcal M[\mathcal C']$. By Lemma~\ref{lem:code-iso}(iii), $h\oplus X'$, which $\mathbf a$ computes, computes an isomorphism from $\mathcal C$ onto $\mathcal C'$. So $\mathbf a\in\CatSpec^X(\mathcal C)$.

Conversely let $\mathbf a\in\CatSpec^X(\mathcal C)$. The structure $\mathcal C^1(\mathcal M,r)$ is an $X$-computable copy of $\mathcal C$, so $\mathbf a$ computes an isomorphism from $\mathcal C$ onto it, and $\mathbf a\geq\dT(X')$ by Lemma~\ref{lem:code-iso}(iv). Let $\mathcal M'$ be an $X'$-computable copy of $\mathcal M$ and $r'$ an approximation of $\mathcal M'$. Then $\mathcal C^0(\mathcal M',r')$ is an $X$-computable copy of $\mathcal C$. An $\mathbf a$-computable isomorphism from $\mathcal C$ onto it restricts to an isomorphism from $\mathcal M[\mathcal C]$ onto $\mathcal M[\mathcal C^0(\mathcal M',r')]$, which, composed with $a\mapsto u_a$ and its counterpart for $\mathcal M'$, is an $\mathbf a$-computable isomorphism from $\mathcal M$ onto $\mathcal M'$. So $\mathbf a\in\CatSpec^{X'}(\mathcal M)$.

If $X=\emptyset$, every decidable copy of $\mathcal C$ is computable, so $\CatSpec(\mathcal C)\subseteq\CatSpecd(\mathcal C)$. The copies $\mathcal C^1(\mathcal M,r)$ and $\mathcal C^0(\mathcal M',r')$ used for the converse are decidable by Lemma~\ref{lem:code-dec}, so the converse also gives $\CatSpecd(\mathcal C)\subseteq\CatSpec^{\emptyset'}(\mathcal M)\cap\uparrow\z'$.

Finally, given $\mathcal M_0$ and $\mathcal M_1$, choose approximations $r_0,r_1$ and let $\mathcal C_0=\mathcal C^0(\mathcal M_0,r_0)$ and $\mathcal C_1=\mathcal C^1(\mathcal M_1,r_1)$. They are copies of $\mathcal C$ with $X$-computable elementary diagrams by Lemma~\ref{lem:code-dec}. By Lemma~\ref{lem:code-iso}(ii) and~(iv), every isomorphism $g$ from $\mathcal C_0$ onto $\mathcal C_1$ computes $X'$, and its restriction to $U^{\mathcal C_0}$, composed with the maps $a\mapsto u_a$, is an isomorphism from $\mathcal M_0$ onto $\mathcal M_1$ computable from $g$.
\end{proof}

\begin{corollary}\label{cor:iterated-decidable-code}
Let $m\geq1$ and $Z=\emptyset^{(m)}$. For every $Z$-computable structure $\mathcal M$ there is a decidable structure $\mathcal D$ with
\[
\CatSpecd(\mathcal D)=\CatSpec(\mathcal D)=\CatSpec^Z(\mathcal M)\cap\uparrow\z^{(m)}.
\]
Moreover, for any two $Z$-computable copies $\mathcal M_0,\mathcal M_1$ of $\mathcal M$ there are decidable copies $\mathcal D_0,\mathcal D_1$ of $\mathcal D$ such that every isomorphism from $\mathcal D_0$ onto $\mathcal D_1$ computes $Z$ and an isomorphism from $\mathcal M_0$ onto $\mathcal M_1$.
\end{corollary}
\begin{proof}
By induction on $m$. For $m=1$ this is Lemma~\ref{lem:jump-decidable-code} with $X=\emptyset$. Let $m>1$. Lemma~\ref{lem:jump-decidable-code} with $X=\emptyset^{(m-1)}$ gives a $\emptyset^{(m-1)}$-computable structure $\mathcal C$ with $\CatSpec^{\emptyset^{(m-1)}}(\mathcal C)=\CatSpec^Z(\mathcal M)\cap\uparrow\z^{(m)}$. The induction hypothesis for $m-1$ and $\mathcal C$ gives a decidable $\mathcal D$ with $\CatSpecd(\mathcal D)=\CatSpec(\mathcal D)=\CatSpec^Z(\mathcal M)\cap\uparrow\z^{(m)}\cap\uparrow\z^{(m-1)}$, and the last intersection is redundant. For the second statement, Lemma~\ref{lem:jump-decidable-code} gives $\emptyset^{(m-1)}$-computable copies $\mathcal C_0,\mathcal C_1$ of $\mathcal C$ such that every isomorphism between them computes $Z$ and an isomorphism from $\mathcal M_0$ onto $\mathcal M_1$. The induction hypothesis gives decidable copies $\mathcal D_0,\mathcal D_1$ of $\mathcal D$ such that every isomorphism between them computes an isomorphism from $\mathcal C_0$ onto $\mathcal C_1$, and hence $Z$ and an isomorphism from $\mathcal M_0$ onto $\mathcal M_1$.
\end{proof}

\subsection{The cone above the third jump}

We use the coding structure of Sections~\ref{sec:coding} and~\ref{sec:coding-construction} relative to an oracle.

\begin{lemma}\label{lem:pointed-rel}
Let $Z\subseteq\omega$ and let $(T_n)_{n\in\omega}$ be a uniformly $Z$-computable sequence of trees. There is a $Z$-computable structure $\mathcal A$ such that for every degree $\mathbf a\geq\dT(Z)$,
\[
\mathbf a\in\CatSpec^Z(\mathcal A)\iff\mathbf a\in\uparrow\dT(Z'')\cap\bigcap_{\{n:[T_n]\neq\emp\}}\pj{T_n}.
\]
Moreover, if $[T_0]\neq\emp$, there is a $Z$-computable copy $\mathcal A'$ of $\mathcal A$ such that $f\oplus Z$ computes $Z''$ and a path through $T_0$ for every isomorphism $f$ from $\mathcal A$ onto $\mathcal A'$.
\end{lemma}
\begin{proof}
We run the construction of Section~\ref{sec:coding-construction} relative to $Z$, for a $Z$-computable tree $T$ with $\emp\in T$. The requirements $M_e$ now range over the partial $Z$-computable structures $\mathcal B^Z_e$, whose atomic diagrams are given by the $e$-th partial $Z$-computable function, and $\mathcal B^Z_{e,s}\models\xi$, respectively $\mathcal B^Z_{e,s}\models\neg\xi$, means that this computation halts within $s$ steps with the value $1$, respectively $0$, for $\xi$. The strategies for $R_i$ use $W^Z_{r(i)}$, where $r$ is a computable function such that, for every $Z$, $i\in Z''$ if and only if $W^Z_{r(i)}$ is finite; the proof of~\cite[Theorem~4.3.2]{soare}, applied to a fixed $\Sigma^0_2$ definition of $Z''$ relative to $Z$, gives such an $r$. Membership in $T$ is decided with the oracle $Z$, so the list $(\mathcal R_\ell)_{\ell\in\omega}$ and the tree of strategies are $Z$-computable, and every $Z$-computable copy of $\mathcal S$ is $\mathcal B^Z_e$ for some $e$. Apart from this, the construction is that of Section~\ref{sec:coding-construction} with $Z$ as a total oracle; no approximation to $Z$ is used, so every value computed for $\mathcal B^Z_e$ within $s$ steps is correct. The construction is then computable from $Z$, and the resulting structure $\mathcal S$ is $Z$-computable. The proofs of Claims~\ref{cl:path}--\ref{cl:iso} use only the rules for outcomes, choices and declarations, which are the same; the fact that a value computed for $\mathcal B^Z_e$ within $s$ steps is correct; the totality of the atomic diagram of a structure; and, in Claim~\ref{cl:iso}, finitely many non-uniform data. None of this depends on the oracle. So the proofs go through, with these changes: in Claim~\ref{cl:path} the true path is computable from $Z''$, since whether a strategy takes an outcome infinitely often is a $\Pi^0_2$ question relative to $Z$; in the paragraph after Claim~\ref{cl:path}, and so in Claim~\ref{cl:parity}, the true outcome of a strategy for $R_i$ on the true path is $\infty$ if and only if $i\notin Z''$; and the computations in Claims~\ref{cl:choices}, \ref{cl:aut} and~\ref{cl:iso} that consult $\mathcal S$, $T$ or the construction use the oracle $Z$. This gives a $Z$-computable structure $\mathcal S$, a tree $Q$ and a bijection $h\colon T\to Q$ with properties~\ref{S2} and~\ref{S3} of Section~\ref{sec:coding}, $h$ preserving length and the prefix relation, and the following relativized forms of~\ref{S1} and~\ref{S4}--\ref{S6}.
\begin{enumerate}[label=(S\arabic*$^Z$)]
\item Every $Z$-computable copy of $\mathcal S$ has a $Z$-computable isomorphism onto $\mathcal S$.
\setcounter{enumi}{3}
\item $h$ and its inverse are computable from $Z''$.
\item For every finite $F\subseteq\omega$, every automorphism $\theta$ of $\mathcal S$ with $\theta((\emp,\emp))=(F,\emp)$ computes, together with $Z$, a sequence $(q_j)_{j\in F}$ of paths $q_j\in[Q]$ with $q_j(0)=j$; and every such sequence computes, together with $Z$, such an automorphism. In particular such a $\theta$ exists if and only if $[Q]$ has a path through $\langle j\rangle$ for every $j\in F$.
\item For $\sigma\in Q$ and $i<|\sigma|$, $\sigma(i)$ is even if and only if $i\notin Z''$. So every path through $Q$ computes $Z''$.
\end{enumerate}
Let $T$ be the tree built from $(T_n)_{n\in\omega}$ in the proof of Lemma~\ref{lem:pointed}; it is $Z$-computable. Let $\mathcal S$, $Q$ and $h$ be as above for this $T$, let $j_k$ be the number with $h(\langle k\rangle)=\langle j_k\rangle$, and let $\mathcal A=(\mathcal S,c)$ with $c$ naming $(\emp,\emp)$. The Claim in the proof of Lemma~\ref{lem:pointed} holds by~(S5$^Z$). In particular, for $k=0$ and for $k=n+1$ with $[T_n]\neq\emp$, the structure $\mathcal A_k=(\mathcal S,(\{j_k\},\emp))$ is a $Z$-computable copy of $\mathcal A$.

Let $\mathbf a\geq\dT(Z'')$ compute a path through every $T_n$ with $[T_n]\neq\emp$, and let $\mathcal A'=(\mathcal S',c')$ be a $Z$-computable copy of $\mathcal A$. By~(S1$^Z$) there is a $Z$-computable isomorphism $\psi$ from $\mathcal S'$ onto $\mathcal S$, and $\psi(c')=(F,\emp)$ with $F$ as in the Claim. As in the proof of Lemma~\ref{lem:pointed}, using~(S4$^Z$), $\mathbf a$ computes paths $q_j\in[Q]$ with $q_j(0)=j$ for $j\in F$. By~(S5$^Z$) these paths and $Z$ compute an automorphism $\beta$ of $\mathcal S$ with $\beta((\emp,\emp))=(F,\emp)$, and $\beta^{-1}\circ\psi$ is an $\mathbf a$-computable isomorphism from $\mathcal A'$ onto $\mathcal A$.

Let $\mathbf a\geq\dT(Z)$ be in $\CatSpec^Z(\mathcal A)$, and let $k$ be as above. An $\mathbf a$-computable isomorphism $f$ from $\mathcal A$ onto $\mathcal A_k$ is an automorphism of $\mathcal S$ with $f((\emp,\emp))=(\{j_k\},\emp)$. By~(S5$^Z$), $f\oplus Z$ computes a path $q\in[Q]$ with $q(0)=j_k$, which computes $Z''$ by~(S6$^Z$). By~(S4$^Z$), $h^{-1}(q)$ is computable from $q\oplus Z''$, and it is a path through $T$ above $\langle k\rangle$. With $k=0$ this gives $\mathbf a\geq\dT(Z'')$. With $k=n+1$ and $[T_n]\neq\emp$ it gives an $\mathbf a$-computable path through $T_n$. The same argument with $k=1$ gives the last statement, with $\mathcal A'=\mathcal A_1$.
\end{proof}

\begin{theorem}\label{thm:dec-exact-third}
For every uniformly $\emptyset'$-computable sequence of trees $(T_n)_{n\in\omega}$ there is a decidable structure $\mathcal D$ with
\[
\CatSpecd(\mathcal D)=\CatSpec(\mathcal D)=\uparrow\z'''\cap\bigcap_{\{n:[T_n]\neq\emp\}}\pj{T_n}.
\]
Consequently $S\cap\uparrow\z'''\in\Dec$ for every $S\in\Cat\cup\Bi$.
\end{theorem}
\begin{proof}
Lemma~\ref{lem:pointed-rel} with $Z=\emptyset'$ gives a $\emptyset'$-computable structure $\mathcal A$. By Corollary~\ref{cor:iterated-decidable-code} with $m=1$ there is a decidable $\mathcal D$ with $\CatSpecd(\mathcal D)=\CatSpec(\mathcal D)=\CatSpec^{\emptyset'}(\mathcal A)\cap\uparrow\z'$. By Lemma~\ref{lem:pointed-rel}, a degree $\mathbf a\geq\z'$ belongs to $\CatSpec^{\emptyset'}(\mathcal A)$ if and only if it belongs to $\uparrow\z'''\cap\bigcap_{\{n:[T_n]\neq\emp\}}\pj{T_n}$. Since $\uparrow\z'''\subseteq\uparrow\z'$, this gives the displayed equality. By Lemma~\ref{lem:forest-upper}, every $S\in\Cat\cup\Bi$ has the form~\eqref{eq:forest} for a uniformly computable, and hence uniformly $\emptyset'$-computable, sequence of trees.
\end{proof}

\begin{corollary}\label{cor:above-third-consequences}
\begin{enumerate}[label=\textup{(\roman*)}]
\item Every degree of categoricity $\mathbf d\geq\z'''$ is a degree of decidable categoricity.
\item For $\mathbf d\geq\z'''$ the following are equivalent: $\mathbf d$ is a strong degree of decidable categoricity; $\mathbf d$ is a strong degree of categoricity; $\mathbf d$ is treeable.
\end{enumerate}
\end{corollary}
\begin{proof}
(i) If $\CatSpec(\mathcal A)=\uparrow\mathbf d$ with $\mathbf d\geq\z'''$, then $\uparrow\mathbf d=\CatSpec(\mathcal A)\cap\uparrow\z'''\in\Dec$ by Theorem~\ref{thm:dec-exact-third}.

(ii) A strong degree of decidable categoricity is treeable by Lemma~\ref{lem:strong-treeable}. For $\mathbf d\geq\z''$, being treeable is equivalent to being a strong degree of categoricity, by Corollary~\ref{cor:abovejump}. Now let $\mathbf d\geq\z'''$ be treeable. Let $T_0$ be a computable tree with $\pj{T_0}=\uparrow\mathbf d$, and let $T_n=\emp$ for $n\geq1$. Lemma~\ref{lem:pointed-rel} with $Z=\emptyset'$ gives $\mathcal A$ and a $\emptyset'$-computable copy $\mathcal A'$ such that $f\oplus\emptyset'$ computes a path through $T_0$, and hence $\mathbf d$, for every isomorphism $f$ from $\mathcal A$ onto $\mathcal A'$. As in the proof of Theorem~\ref{thm:dec-exact-third}, Corollary~\ref{cor:iterated-decidable-code} with $m=1$ gives a decidable $\mathcal D$ with $\CatSpecd(\mathcal D)=\uparrow\z'''\cap\uparrow\mathbf d=\uparrow\mathbf d$, and, for the copies $\mathcal A,\mathcal A'$, decidable copies $\mathcal D_0,\mathcal D_1$ of $\mathcal D$. Every isomorphism from $\mathcal D_0$ onto $\mathcal D_1$ computes $\emptyset'$ and an isomorphism $f$ from $\mathcal A$ onto $\mathcal A'$, hence $\mathbf d$. So $\mathbf d$ is the strong degree of decidable categoricity of $\mathcal D$.
\end{proof}

Part~(i) confirms the conjecture recorded with Problem~24 of~\cite{tianyuan}, with $\alpha=3$. For example, every degree c.e.\ in and above $\z^{(\lambda)}$, for a computable limit ordinal $\lambda$, is a degree of categoricity by~\cite[Theorem~1.3]{cdhm}, and hence a degree of decidable categoricity.

\subsection{Strong degrees between consecutive jumps}

\begin{theorem}\label{thm:strong-dec-intervals}
For every $m\geq3$, every degree $\mathbf d$ with $\z^{(m)}\leq\mathbf d\leq\z^{(m+1)}$ is a strong degree of decidable categoricity.
\end{theorem}
\begin{proof}
The degree $\z^{(m)}$ contains a function that is the only path through some computable tree~\cite[Lemma~5]{cr}, and hence so does every degree between $\z^{(m)}$ and $\z^{(m+1)}$~\cite[Lemma~6]{cr}; both facts are folklore. For the second, recall that a degree contains a function that is the only path through some computable tree if and only if it contains a $\Pi^0_2$ singleton~\cite[before Lemma~5]{cr}. If $D$ is a $\Pi^0_2$ singleton and $D\leq_T C\leq_T D'$, fix a $\{0,1\}$-valued Turing functional $\Psi$ with $C(y)=\lim_t\Psi^D(y,t)$ for all $y$. Then $C\oplus D$ is the only set $Y$ whose odd part satisfies the $\Pi^0_2$ definition of $D$ and such that for every $y$ there are infinitely many $t$ with $\Psi^{Y_{\mathrm{odd}}}(y,t)=Y(2y)$. This is a $\Pi^0_2$ condition, and when the odd part of $Y$ is $D$ it says that $Y(2y)=C(y)$ for all $y$, since $\Psi^D(y,t)$ differs from $C(y)$ for only finitely many $t$. Since $D\leq_T C$, the set $C\oplus D$ belongs to $\dT(C)$. So $\mathbf d$ is treeable. Since $\mathbf d\geq\z'''$, Corollary~\ref{cor:above-third-consequences}(ii) shows that $\mathbf d$ is a strong degree of decidable categoricity.
\end{proof}

For $m=0$ the statement fails by Theorem~\ref{thm:ndr}.

\section*{Acknowledgements}

The authors acknowledge the use of OpenAI's ChatGPT (GPT-6.3 Astra) in the preparation of this manuscript. Specifically, the model generated the initial proofs of the main results and assisted in drafting the exposition. The authors also acknowledge the use of Anthropic's Claude (Claude Opus 5.5), which rewrote the manuscript over several revisions. The authors take full responsibility for the accuracy and integrity of the final paper.

\medskip

School of Physical and Mathematical Sciences, Nanyang Technological University, Singapore

\medskip

nikolay.bazhenov@ntu.edu.sg

\medskip

kmng@ntu.edu.sg

\end{document}